\documentclass[12pt,a4paper]{amsart}
\usepackage[T1]{fontenc}
\usepackage[utf8]{inputenc}
\usepackage[english]{babel}
\usepackage{lmodern,amssymb,mathtools,mathrsfs,enumitem}
\usepackage[expansion=false]{microtype}
\usepackage[a4paper,margin=1in,headsep=8mm]{geometry}
\usepackage[hidelinks,bookmarksnumbered]{hyperref}
\allowdisplaybreaks[2]
\numberwithin{equation}{section}
\newtheorem{theorem}{Theorem}[section]
\newtheorem{proposition}[theorem]{Proposition}
\newtheorem{lemma}[theorem]{Lemma}

\theoremstyle{definition}

\theoremstyle{remark}

\title[Fractional Allen--Cahn layers near a minimal graph]{Fractional Allen--Cahn layers near the\\ Bombieri--De~Giorgi--Giusti graph}
\author[H. Chan]{Hardy Chan}
\address{Departement Mathematik und Informatik, Universit\"at Basel, Spiegelgasse 1, 4051 Basel, Switzerland}
\email{hardy.chan@unibas.ch}

\author[M. del Pino]{Manuel del Pino}
\address{Manuel del Pino, Department of Mathematical Sciences, University of Bath, Bath BA2 7AY, United Kingdom}
\email{mdp59@bath.ac.uk}

\author[J.C. Wei]{Juncheng Wei}
\address{Juncheng Wei, Department of Mathematics, Chinese University of Hong Kong, Shatin, New Territories, Hong Kong}
\email{wei@math.cuhk.edu.hk}

\date{}
\begin{document}
\begin{abstract}
For each fixed \begin{math} 1/2 < s < 1 \end{math} we construct a bounded solution of
\begin{math} \left\lparen - \Delta \right\rparen^{s} u + u^{3} - u = 0 \end{math} in
\begin{math} \mathbb{R}^{9} \end{math} which is strictly increasing in the last variable and
is not one-dimensional. We place the layer along a normal perturbation of a large dilation of
the minimal graph of Bombieri, De Giorgi and Giusti. For a prescribed height we solve the
exterior equation and substitute its solution in the interior problem. The remaining
orthogonality condition determines the height. We choose the phase so that the Jacobi operator
enters the height equation also at the scale of the layer. In the original coordinates the
normal displacement divided by \begin{math} \varepsilon^{2 s - 1} \end{math} converges locally
in \begin{math} C^{1} \end{math} to a solution of a Jacobi equation on the entire minimal
graph.
\end{abstract}
\maketitle
\tableofcontents

\section{Introduction}
We consider the problem of finding a bounded solution of
\begin{equation}
    \label{fractional} \left\lparen - \Delta \right\rparen^{s} u + u^{3} - u = 0 \quad\hbox{in
        } \mathbb{R}^{n}, \qquad \frac{\partial u}{\partial x_{n}} > 0,
\end{equation}
which is not a function of one variable. We take \begin{math} 1/2 < s < 1 \end{math} and
normalize the fractional Laplacian to have Fourier symbol \begin{math} \left\lvert \xi
\right\rvert^{2 s} \end{math}. We want in addition that
\begin{equation}
    \label{ends} \lim_{x_{n} \to - \infty} u \left\lparen x^{\prime}, x_{n} \right\rparen = -
        1, \qquad \lim_{x_{n} \to + \infty} u \left\lparen x^{\prime}, x_{n} \right\rparen = 1
        \quad\hbox{for all }x^{\prime} \in \mathbb{R}^{n - 1}.
\end{equation}
We will find such a solution for \begin{math} n = 9 \end{math}. Its level sets are entire
graphs. After rescaling, the zero set converges on compact sets to the minimal graph of
Bombieri, De Giorgi and Giusti \cite{BDG}. The displacement of the transition region from this
minimal graph will be described to first order.

The interest of the dimension in this result goes back to a conjecture of De Giorgi \cite{DG}
for the equation
\begin{equation}
    \label{classical} - \Delta u + u^{3} - u = 0 \quad\hbox{in } \mathbb{R}^{n} .
\end{equation}
For an increasing solution the zero set is locally a graph and \eqref{ends} makes this graph
entire. Suppose for a moment that we replace \begin{math} u \left\lparen x \right\rparen
\end{math} by \begin{math} u \left\lparen x/ \varepsilon \right\rparen \end{math}. The new
equation has the small factor \begin{math} \varepsilon^{2} \end{math} in front of the
Laplacian. If a smooth surface separates the two phases in the limit, the formal equation for
this surface is precisely that of zero mean curvature. Is it then true that a bounded solution
of \eqref{classical}, increasing in one direction, has planar level sets at least in the
dimensions in which an entire minimal graph is necessarily a plane?

Ghoussoub and Gui \cite{GG} and Ambrosio and Cabr\'e \cite{AC} proved this in dimensions two
and three, respectively. Savin \cite{Savin09} proved the result up to dimension eight under
\eqref{ends}. We recall that the limits in this hypothesis are pointwise in \begin{math}
x^{\prime} \end{math}. One way of dispensing with the hypothesis is to classify the stable
solutions in one dimension less. Indeed the translates in the direction of monotonicity have
stable limits independent of that variable. For results along these lines in dimensions three
and four see \cite{StableC,StableL}. A proof of the conjecture up to dimension eight without
the hypothesis on the limits has recently been proposed in \cite{DG8} for \eqref{classical}.

The distinction between dimensions eight and nine has a particularly simple geometric
description. The cone
\begin{equation*}
    \left\lbrace \,x^{\prime} = \left\lparen x_{+}, x_{-} \right\rparen \in \mathbb{R}^{4}
        \times \mathbb{R}^{4}: \left\lvert x_{+} \right\rvert = \left\lvert x_{-} \right\rvert
        \, \right\rbrace
\end{equation*}
is area minimizing in \begin{math} \mathbb{R}^{8} \end{math}. Its presence is compatible with
rigidity for entire minimal graphs in this dimension. In \begin{math} \mathbb{R}^{9}
\end{math} one can construct an entire nonplanar minimal graph having this cone as its section
at height zero \cite{Simons,BDG}. In \cite{DPKW} a counterexample to the conjecture in
dimension nine was constructed by placing the heteroclinic of \eqref{classical} along a large
dilation of that graph. For the relation with the construction of minimizers in dimension
eight we refer to \cite{JM,LWW}. The construction of transition layers near a prescribed
hypersurface is also studied in \cite{PR}. A related problem in which the location of the
boundary has to be found is the overdetermined problem of Serrin considered in \cite{DPW}.

\subsection{The fractional problem}
Let \begin{math} w \end{math} be the solution of
\begin{equation}
    \label{profile} \left\lparen - \partial_{zz} \right\rparen^{s} w + w^{3} - w = 0, \quad
        w^{\prime} > 0, \quad w \left\lparen 0 \right\rparen = 0, \quad w \left\lparen \pm
        \infty \right\rparen = \pm1 .
\end{equation}
For the existence, uniqueness and properties of this layer we refer to \cite{CSM,CaS1,CaS2}.
The function \begin{math} w \left\lparen e \cdot x + b \right\rparen \end{math} solves
\eqref{fractional}--\eqref{ends} whenever \begin{math} \left\lvert e \right\rvert = 1
\end{math} and \begin{math} e_{n} > 0 \end{math}. In our range of \begin{math} s \end{math}
these are all the solutions of this problem for \begin{math} n \leq 8 \end{math}, by Savin
\cite[Theorem 1.3]{SavinFrac}. The result for \begin{math} s = \frac{1}{2} \end{math} is
proved in \cite{SavinCritical}. For results without the limits in low dimensions see
\cite{CC1,CC2,DFV,FS,DGPV}. For instance, for the half-Laplacian the result for monotone
solutions holds through dimension four \cite{FS}.

A useful observation in comparing these results is that an increasing solution is stable.
Indeed \begin{math} v = \partial_{x_{n}} u \end{math} is positive and satisfies \begin{math}
\left\lparen - \Delta \right\rparen^{s} v + \left\lparen 3 u^{2} - 1 \right\rparen v = 0
\end{math}. Testing with \begin{math} \frac{\zeta^{2}}{v} \end{math} gives
\begin{equation*}
    \int_{\mathbb{R}^{n}} \left\lvert \left\lparen - \Delta \right\rparen^{s/2} \zeta
        \right\rvert^{2} + \int_{\mathbb{R}^{n}} \left\lparen 3 u^{2} - 1 \right\rparen
        \zeta^{2} \geq 0, \qquad \zeta \in C^{\infty}_{c} \left\lparen \mathbb{R}^{n}
        \right\rparen .
\end{equation*}
For sums of fractional Laplacians see \cite{CSer}. For energy estimates for stable solutions
see \cite{CC2,GuiLi,CCS}. Gui, Jin, Li, Xie, Yang and Zhao \cite{GuiSix} have obtained bounds
of order \begin{math} R^{n - 1} \end{math} for the energy and the total variation on balls of
radius \begin{math} R \geq 1 \end{math} for solutions of finite Morse index when \begin{math}
1/2 < s < 1 \end{math}. For the stability of the saddle solution in high dimensions we refer
to \cite{FN}. The question here is whether the transition can occur along an entire graph with
both limits prescribed.

The factor in front of \begin{math} \left\lparen - \Delta \right\rparen^{s} \end{math} after
the above change of variables is now \begin{math} \varepsilon^{2 s} \end{math}. The
variational limit obtained by Savin and Valdinoci \cite{SV} singles out the classical
perimeter for \begin{math} s \geq \frac{1}{2} \end{math}, with a logarithmic normalization at
equality. For \begin{math} s < \frac{1}{2} \end{math} a nonlocal perimeter appears instead.
See \cite{PSV,CRS,DDPW} for the corresponding variational and geometric problems. In
interpreting the results for \begin{math} s \end{math} close to one it is important to specify
the exponent. The operator in \cite{DSV} is written \begin{math} \left\lparen - \Delta
\right\rparen^{\sigma/2} \end{math}. The result there for \begin{math} \sigma < 1 \end{math}
close to one concerns \begin{math} s \end{math} close to \begin{math} \frac{1}{2} \end{math}
from below in \eqref{fractional}. For the geometry of nonlocal minimal surfaces as the
perimeter exponent approaches one see \cite{CV,CDSV,DSTV}. In particular \cite[Corollary
1.3]{DSTV} gives flatness of entire globally minimizing graphs in \begin{math} \mathbb{R}^{8}
\end{math} for this perimeter and exponent close to one. In \cite{DPWfrac} nonaffine entire
graphs in dimension nine with zero fractional mean curvature were constructed in this latter
regime.

A construction on a deformed catenoid for the fractional Allen--Cahn equation was given by
Chan, Liu and Wei \cite{CLW}. The first version of that paper also announced a counterexample
in dimension nine. Here we give the construction on the entire minimal graph, for each fixed
\begin{math} s \end{math} in the open interval \begin{math} \left\lparen \frac{1}{2}, 1
\right\rparen \end{math}, and determine the equation for the first normal displacement.

\subsection{Location of the transition}
Consider a point on a minimal surface at which the surface can be represented, in a ball of
radius \begin{math} D \gg 1 \end{math}, as a graph over the tangent plane with second
derivatives of size \begin{math} O \left\lparen D^{-1} \right\rparen \end{math}. At this point
replacing the planar layer by the layer along the surface introduces an error. To first order
in the second derivatives of the graph the error is a multiple of the trace of the second
fundamental form and therefore vanishes. The part of the integral defining \begin{math}
\left\lparen - \Delta \right\rparen^{s} \end{math} over distances larger than \begin{math} D
\end{math} is of order at most \begin{math} D^{-2 s} \end{math}. There is no similar trace
cancellation for this part. How far should we move the surface in order to remove this error?

The variation of mean curvature under a normal displacement \begin{math} h \end{math} is the
Jacobi operator applied to \begin{math} h \end{math}. On the scale \begin{math} D \end{math}
this gives a quantity of the order of \begin{math} D^{-2} h \end{math}. The balance suggests
that
\begin{equation*}
    h = O \left\lparen D^{2 - 2 s} \right\rparen, \qquad \frac{h}{D} = O \left\lparen D^{1 - 2
        s} \right\rparen .
\end{equation*}
Thus we have to allow a displacement much larger than the width of the layer. In particular it
would be inconvenient to make a Taylor expansion of \begin{math} w \left\lparen z - h
\right\rparen \end{math} about \begin{math} w \left\lparen z \right\rparen \end{math}. We use
normal distance to the displaced surface itself. A further difficulty comes from the vertical
derivative. The angle of the normal with the vertical tends to \begin{math} \frac{\pi}{2}
\end{math} at infinity. Even a small uniform error in the normal would obscure the sign of
this derivative. This accounts for the two different estimates in our result.

\subsection{Statement of the result}

Let \begin{math} F \end{math} be the solution of the minimal surface equation of \cite{BDG},
with the normalization in \cite{DPKW}. Let
\begin{equation*}
    \Gamma = \left\lbrace \left\lparen p^{\prime}, F \left\lparen p^{\prime} \right\rparen
        \right\rparen :p^{\prime} \in \mathbb{R}^{8} \right\rbrace, \qquad
        \Gamma_{\varepsilon} = \varepsilon^{-1} \Gamma .
\end{equation*}
On \begin{math} \Gamma_{\varepsilon} \end{math} let \begin{math} \nu \end{math} denote the
upward unit normal. Our convention for the second fundamental form, the mean curvature and the
Jacobi operator is
\begin{equation*}
    A = - \nabla \nu, \qquad H = - \Delta d, \qquad J = \Delta_{\Gamma_{\varepsilon}} +
        \left\lvert A \right\rvert^{2}
\end{equation*}
where \begin{math} d \end{math} is signed distance, positive above the graph, and \begin{math}
\Delta d \end{math} is evaluated at \begin{math} d = 0 \end{math}. Thus \begin{math} Jh(p)
\end{math} is the 
erivative at \begin{math} \lambda = 0 \end{math} of the mean curvature at
\begin{math} p + \lambda h \left\lparen p \right\rparen \nu \left\lparen p \right\rparen
\end{math}, pulled back to \begin{math} \Gamma_{\varepsilon} \end{math}. In the physical
variable \begin{math} X = \left\lparen X^{\prime}, X_{9} \right\rparen \end{math} we put
\begin{equation}
    \label{weights} D \left\lparen X \right\rparen = \left\lparen \varepsilon^{-2} +
        \left\lvert X^{\prime} \right\rvert^{2} \right\rparen^{1/2}, \qquad R = \varepsilon D,
        \quad \omega = R^{-2}, \quad a = \nu \cdot e_{9}, \quad V = e_{9} - a \nu .
\end{equation}
We use the same weights in space and on the surface. In particular for \begin{math} p \in
\Gamma_{\varepsilon} \end{math} we have
\begin{equation*}
    a \left\lparen p \right\rparen = \frac{1}{\sqrt{1 + \left\lvert \nabla F \left\lparen
        \varepsilon p^{\prime} \right\rparen \right\rvert^{2}}} \asymp \frac{1}{1 +
        \varepsilon^{2} \left\lvert p^{\prime} \right\rvert^{2}} = \omega \left\lparen p
        \right\rparen
\end{equation*}
by Section~\ref{geometry}. Write \begin{math} X^{\prime} = \left\lparen X_{+}, X_{-}
\right\rparen \end{math} with \begin{math} X_{\pm} \in \mathbb{R}^{4} \end{math}. Our heights
are invariant under rotations of either block and odd under
\begin{equation*}
    \left\lparen X_{+}, X_{-}, X_{9} \right\rparen \longmapsto \left\lparen X_{-}, X_{+}, -
        X_{9} \right\rparen .
\end{equation*}
In particular the height vanishes for \begin{math} \left\lvert X_{+} \right\rvert =
\left\lvert X_{-} \right\rvert \end{math}.

The symbol \begin{math} \left\lvert u \right\rvert_{k, \alpha;p} \end{math} denotes the
\begin{math} C^{k, \alpha} \end{math} norm, including the supremum, in a tangent chart of
radius \begin{math} cD \left\lparen p \right\rparen \end{math} scaled to a fixed ball. For
example in projection coordinates \begin{math} \mathcal{Y}_{p} \end{math} centered at
\begin{math} p \end{math},
\begin{equation*}
    \left\lvert u \right\rvert_{k, \alpha;p} = \bigl\lVert u \circ \mathcal{Y}_{p}
        \left\lparen D \left\lparen p \right\rparen \, \cdot \right\rparen \bigr\rVert_{C^{k,
        \alpha} \lparen B_{c} \rparen} .
\end{equation*}
Weights in these norms are evaluated at \begin{math} p \end{math}. Their values throughout the
chart are comparable. We use concentric charts of two fixed sizes in the interior estimates.
The resulting global norms are equivalent by bounded overlap and the coordinate bounds in
Section~\ref{geometry}.

\begin{theorem}\label{main}
Fix \begin{math} 1/2 < s < 1 \end{math} and set \begin{math} \gamma = 2 s - 1, \ \alpha =
\gamma/4 \end{math}. For sufficiently small \begin{math} \varepsilon > 0 \end{math} the
construction below gives a solution of
\begin{equation}
    \label{eq} \mathcal{S} \left\lparen u \right\rparen = \left\lparen - \Delta
        \right\rparen^{s} u + u^{3} - u = 0 \quad\text{in } \mathbb{R}^{9}, \qquad
        \partial_{9} u > 0 .
\end{equation}
Let \begin{math} w \end{math} denote the odd increasing one-dimensional layer with limits
\begin{math} \pm1 \end{math}. There is a normal graph
\begin{equation*}
    f \left\lparen p \right\rparen = p + h \left\lparen p \right\rparen \nu \left\lparen p
        \right\rparen, \quad p \in \Gamma_{\varepsilon}, \qquad h, Vh \in C^{2,
        \alpha}_{\mathrm{loc}} \left\lparen \Gamma_{\varepsilon} \right\rparen .
\end{equation*}
If \begin{math} n \end{math} is its upward normal, then for every fixed \begin{math} L
\end{math},
\begin{equation*}
    u \left\lparen f \left\lparen p \right\rparen + zn \left\lparen p \right\rparen
        \right\rparen = w \left\lparen z \right\rparen + o \left\lparen 1 \right\rparen \qquad
        \left\lparen \left\lvert z \right\rvert \leq L \right\rparen
\end{equation*}
uniformly with one physical derivative. The limits on every vertical line are \begin{math}
\pm1 \end{math} at the two ends. We have
\begin{align}
    D^{-1} \left\lvert h \right\rvert_{1, \alpha;p} + \omega^{-1} \left\lvert Vh
        \right\rvert_{1, \alpha;p} & \leq C D^{-\gamma},
    \label{claim}\\
    D^{-1} \left\lvert h \right\rvert_{2, \alpha;p} + \omega^{-1} \left\lvert Vh
        \right\rvert_{2, \alpha;p} & \leq C D^{-\gamma + \alpha}.
    \label{claim2}
\end{align}
In particular the rescaled zero sets converge locally to \begin{math} \Gamma \end{math}, and
the solutions are not one-dimensional.
\end{theorem}

For \begin{math} n > 9 \end{math} the same conclusion concerning one-dimensional symmetry
follows by letting the solution be constant in the additional variables. In the coordinates of
the original graph put
\begin{equation*}
    k_{\varepsilon} \left\lparen x \right\rparen = \varepsilon h \left\lparen x/ \varepsilon
        \right\rparen, \qquad x \in \Gamma .
\end{equation*}
Estimate \eqref{claim} gives \begin{math} k_{\varepsilon} = O \left\lparen \varepsilon^{2 s -
1} \right\rparen \end{math} on compact sets. We shall also prove that \begin{math}
\varepsilon^{1 - 2 s} k_{\varepsilon} \end{math} has a limit \begin{math} k_{1} \end{math} and
give a formula for \begin{math} J_{\Gamma} k_{1} \end{math}. This formula involves an integral
over both sides of the entire graph, see Proposition~\ref{first}. It explains why one has to
look at the two scales, the width of the layer and the radius of curvature, even to determine
the first correction at a single point.

\section{Scheme of the construction}\label{scheme}
We describe the problems that will be solved in the course of the proof of Theorem~\ref{main}.
We follow the construction near a minimal graph in \cite{DPKW,DPW} and use an inner--outer
gluing procedure. For this procedure in two different evolution problems we refer to
\cite{HMF,Euler}. The parameter here is a function on a noncompact hypersurface. We first keep
this function fixed.

\subsection{A first approximation}
In the notation of the theorem let \begin{math} \Gamma_{\varepsilon, h} \end{math} be the
image of \begin{math} f \end{math}. If \begin{math} d \end{math} is the signed distance to this
surface, we take (for $0<\kappa\ll 1$)
\begin{equation*}
    B \left\lparen X \right\rparen = w \left\lparen d \left\lparen X \right\rparen
        \right\rparen \quad\hbox{for } \left\lvert d \left\lparen X \right\rparen \right\rvert
        < \kappa D \left\lparen X \right\rparen .
\end{equation*}
We continue \begin{math} B \end{math} smoothly to the constants \begin{math} 1 \end{math} and
\begin{math} - 1 \end{math} on the two sides as in \eqref{layer}. Here and below smoothness of
the continuation is understood up to the regularity of the distance. For a plane we can use
\begin{math} w \left\lparen d \right\rparen \end{math} everywhere. In fact integration in the
eight variables parallel to the plane gives
\begin{equation}
    \label{collapse} c_{9, s} \int_{\mathbb{R}^{8}} \frac{dv}{\left\lparen \left\lvert v
        \right\rvert^{2} + t^{2} \right\rparen^{\lparen 9 + 2 s \rparen /2}} = \frac{c_{1,
        s}}{\left\lvert t \right\rvert^{1 + 2 s}}, \qquad t \neq 0,
\end{equation}
where \begin{math} c_{j, s} \end{math} is given in \eqref{coef} below. This follows by the
change \begin{math} v = \left\lvert t \right\rvert \tilde{v} \end{math} and the beta integral.
Consequently, if \begin{math} X = f \left\lparen p \right\rparen + zn \left\lparen p
\right\rparen \end{math}, the function
\begin{equation*}
    Y \longmapsto w \bigl\lparen z + \left\lparen Y - X \right\rparen \cdot n \left\lparen p
        \right\rparen \bigr\rparen
\end{equation*}
is an exact solution with the same value as \begin{math} B \end{math} at \begin{math} X
\end{math}. Subtraction of this solution gives, in the central part of the tube,
\begin{equation}
    \label{planedifference} \mathcal{S} \left\lparen B \right\rparen \left\lparen X
        \right\rparen = c_{9, s} \int_{\mathbb{R}^{9}} \frac{w \left\lparen z + \lparen Y - X
        \rparen \cdot n \lparen p \rparen \right\rparen - B \lparen Y \rparen}{\left\lvert Y -
        X \right\rvert^{9 + 2 s}}\,dY .
\end{equation}
There is a second order zero at \begin{math} Y = X \end{math}. At large distances the
subtraction has to be kept even if \begin{math} X \end{math} is on the surface.

Let us first take \begin{math} z \end{math} bounded. Write \begin{math} Y - X = \left\lparen
v, t \right\rparen \end{math} in an orthonormal frame with last vector \begin{math} n
\left\lparen p \right\rparen \end{math}. If \begin{math} A_{h} \end{math} is the second
fundamental form at the foot of the normal, the first terms of the expansion of \begin{math} d
\left\lparen Y \right\rparen \end{math} in the curvature are
\begin{equation*}
    z + t - \frac{1}{2} \sum_{\mu, \nu = 1}^{8} \left\lparen A_{h} \right\rparen_{\mu \nu}
        v_{\mu} v_{\nu} .
\end{equation*}
Substitution in \eqref{planedifference} and integration in the angular variables give
\begin{math} Q \left\lparen z \right\rparen H_{h} \left\lparen p \right\rparen \end{math},
where \begin{math} H_{h} = \operatorname{tr}A_{h} \end{math}. Since the mean curvature
vanishes on the original surface, the linear part in \begin{math} h \end{math} is \begin{math}
Q \left\lparen z \right\rparen Jh \left\lparen p \right\rparen \end{math}. The sign can be
checked on the graph of a function over a plane. If the graph bends upwards then the signed
distance to it decreases at the neighboring points, and the difference in
\eqref{planedifference} is positive. We make the expansion with estimates in
Section~\ref{error}. In particular we allow \begin{math} z \end{math} to be as large as a
small multiple of \begin{math} D \end{math}.

\subsection{The inner and outer corrections}
Write
\begin{equation*}
    u = B + \phi + \phi_{\mathrm{out}}, \quad \Phi = \phi + \phi_{\mathrm{out}}, \quad E =
        \mathcal{S} \left\lparen B \right\rparen, \qquad N \left\lparen \Phi \right\rparen = 3
        B \Phi^{2} + \Phi^{3}.
\end{equation*}
Since \begin{math} 3 B^{2} - 1 \end{math} is close to \begin{math} 2 \end{math} away from the
surface, it is convenient to put \begin{math} H_{0} = \left\lparen - \Delta \right\rparen^{s}
+ 2 \end{math} and \begin{math} W = 3 \left\lparen 1 - B^{2} \right\rparen \end{math}. The
equation we have to solve is
\begin{equation*}
    H_{0} \Phi = W \Phi - E - N \left\lparen \Phi \right\rparen .
\end{equation*}
Choose a function \begin{math} \eta \end{math} equal to one for \begin{math} \left\lvert d
\right\rvert < L \end{math} and zero for \begin{math} \left\lvert d \right\rvert > 2 L
\end{math}, where \begin{math} 1 \ll L \ll \varepsilon^{-1} \end{math}. Given \begin{math}
\phi \end{math}, we solve on \begin{math} \mathbb{R}^{9} \end{math}
\begin{equation}
    \label{schemeout} H_{0} \phi_{\mathrm{out}} = \left\lparen 1 - \eta \right\rparen
        \left\lbrace W \left\lparen \phi + \phi_{\mathrm{out}} \right\rparen - E - N
        \left\lparen \phi + \phi_{\mathrm{out}} \right\rparen \right\rbrace .
\end{equation}
The smallness of \begin{math} \left\lparen 1 - \eta \right\rparen W \end{math} permits us to
do this by a contraction. Let us write \begin{math} \phi_{\mathrm{out}} \left\lparen \phi
\right\rparen \end{math} for the resulting function, suppressing its dependence on
\begin{math} h \end{math}. In the second equation we insert this function and ask that
\begin{equation}
    \label{schemein} H_{0} \phi = \eta \left\lbrace W \left\lparen \phi + \phi_{\mathrm{out}}
        \left\lparen \phi \right\rparen \right\rparen - E - N \left\lparen \phi +
        \phi_{\mathrm{out}} \left\lparen \phi \right\rparen \right\rparen \right\rbrace + Ic .
\end{equation}
Here \begin{math} c \end{math} is a function of \begin{math} p \end{math} and \begin{math} Ic
\end{math} is supported in \begin{math} \left\lvert d \right\rvert < 1 \end{math}. Adding
\eqref{schemeout} and \eqref{schemein} gives the original equation up to precisely
\begin{math} Ic \end{math}. In particular the value of the outer solution in \begin{math}
\left\lvert d \right\rvert < 1 \end{math} enters the equation which determines \begin{math} c
\end{math}. Both functions in this decomposition have tails. We shall obtain \begin{math} \phi
\end{math} by applying the inverse of \begin{math} H_{0} \end{math} to a source supported in
the strip. Multiplication of the solution by \begin{math} \eta \end{math} after this operation
would introduce a further integral in \eqref{schemein}.

\subsection{The orthogonality condition}
Set \begin{math} q = w^{\prime} \end{math}. With the Fourier symbol \begin{math} \left\lvert
\xi \right\rvert^{2 s} \end{math}, put
\begin{align}
    c_{j, s} & = \frac{4^{s} \Gamma \lparen j/2 + s \rparen}{\pi^{j/2} \left\lvert \Gamma
        \lparen - s \rparen \right\rvert}, \nonumber\\
    Q \left\lparen z \right\rparen & = \frac{c_{9, s}}{2} \int_{\mathbb{R}^{8} \times
        \mathbb{R}} \frac{v_{1}^{2} q \lparen z + t \rparen}{\left\lparen \left\lvert v
        \right\rvert^{2} + t^{2} \right\rparen^{\lparen 9 + 2 s \rparen /2}}\,dv\,dt, & A_{s}
        & = \int_{\mathbb{R}} Qq > 0 .
    \label{coef}
\end{align}
Use a smooth compactly supported even cutoff times \begin{math} q \end{math}, denoted by
\begin{math} \psi \end{math}, with support in \begin{math} \left\lparen - 1, 1 \right\rparen
\end{math} and normalized by \begin{math} \int \psi q = 1 \end{math}. Write
\begin{equation}
    \label{PI}
    \begin{aligned} X \left\lparen p, z \right\rparen & = f \left\lparen p \right\rparen + zn
        \left\lparen p \right\rparen, & P u \left\lparen p \right\rparen & = \int \psi
        \left\lparen z \right\rparen u \left\lparen X \left\lparen p, z \right\rparen
        \right\rparen \,dz, \\
    I b \left\lparen X \left\lparen p, z \right\rparen \right\rparen & = \psi \left\lparen z
        \right\rparen b \left\lparen p \right\rparen, & \Pi & = IP .
    \end{aligned}
\end{equation}
We extend \begin{math} I b \end{math} by zero. The integration in \begin{math} P \end{math} is
with respect to \begin{math} dz \end{math}, independently of \begin{math} h \end{math}. There
are two different pairings to keep in mind,
\begin{equation*}
    P \left\lparen I b \right\rparen = b \int_{\mathbb{R}} \psi^{2}, \qquad \int q
        \left\lparen z \right\rparen \left\lparen I b \right\rparen \left\lparen X
        \left\lparen p, z \right\rparen \right\rparen \,dz = b \left\lparen p \right\rparen .
\end{equation*}
We use \begin{math} \Pi \end{math} in the linear operator, and the second identity when we
project the error in Section~\ref{solve}.

Let \begin{math} B \end{math} be the completed layer and \begin{math} E = \mathcal{S}
\left\lparen B \right\rparen \end{math}. Given \begin{math} h \end{math}, we solve the
exterior equation and substitute its solution in the interior equation as above, choosing
\begin{math} c = A_{s} Jh - P \Phi \end{math}. Thus the equation for the sum \begin{math} \Phi
\end{math} of the two corrections is
\begin{equation}
    \label{proj} \bigl\lparen \left\lparen - \Delta \right\rparen^{s} + 3 B^{2} - 1 + \Pi
        \bigr\rparen \Phi = - E - 3 B \Phi^{2} - \Phi^{3} + I A_{s} Jh.
\end{equation}
Hence
\begin{equation}
    \label{reduced} \mathcal{S} \left\lparen B + \Phi \right\rparen = I c, \qquad c = A_{s} Jh
        - P \Phi .
\end{equation}
In particular the equation to solve is
\begin{equation}
    \boxed{\quad J h = A_{s}^{-1} P \Phi \lparen h \rparen . \quad}
    \label{height}
\end{equation}
To describe the phase, take \begin{math} q_{*} = q \end{math} on the support of \begin{math}
\psi \end{math} and cut it off smoothly outside a slightly larger strip. Then
\begin{equation*}
    \Phi = q_{*} b + \phi^{\perp}, \quad P \phi^{\perp} = 0, \quad b = P \Phi, \qquad \int q
        \left\lparen z \right\rparen \mathcal{S} \left\lparen B + \Phi \right\rparen
        \left\lparen X \left\lparen p, z \right\rparen \right\rparen \,dz = c \left\lparen p
        \right\rparen,
\end{equation*}
where the last integral is taken over the normal tube. For a trial height \begin{math} h
\end{math} we have to allow \begin{math} b \end{math} to vary. In fact, prescribing
\begin{math} P \Phi = 0 \end{math} in \eqref{proj} would leave \begin{math} c = A_{s} Jh
\end{math}. Once we have solved \eqref{height}, we find instead
\begin{equation*}
    P \bigl\lbrack \Phi - q_{*} A_{s} Jh \bigr\rbrack = 0 .
\end{equation*}
In this way the correction to the layer \begin{math} B + q_{*} A_{s} Jh \end{math} is
orthogonal to \begin{math} \psi \end{math} on each fiber. We never need to compute
\begin{math} \left\lparen - \Delta \right\rparen^{s} \left\lparen q_{*} Jh \right\rparen
\end{math} separately.

It is useful to express the equation on the original graph. If \begin{math} x \in \Gamma
\end{math},
\begin{equation*}
    k \left\lparen x \right\rparen = \varepsilon h \left\lparen x/ \varepsilon \right\rparen,
        \qquad \left\lparen Jh \right\rparen \left\lparen x/ \varepsilon \right\rparen =
        \varepsilon J_{\Gamma} k \left\lparen x \right\rparen .
\end{equation*}
In these variables \eqref{claim} becomes
\begin{equation}
    \label{macro} \left\lvert k \right\rvert_{1, \alpha;x} \leq C \varepsilon^{2 s - 1}
        \rho^{2 - 2 s}, \qquad \left\lvert Vk \right\rvert_{1, \alpha;x} \leq C \varepsilon^{2
        s - 1} \rho^{-1 - 2 s}, \quad \rho = \left\lparen 1 + \left\lvert x^{\prime}
        \right\rvert^{2} \right\rparen^{1/2},
\end{equation}
where \begin{math} V \end{math} acts on \begin{math} \Gamma \end{math}. In proving
monotonicity we shall need the extra decay of \begin{math} Vk \end{math} even where
\begin{math} k \end{math} itself grows.

Let us explain the choice of \begin{math} A_{s} \end{math}. The part of \begin{math} E
\end{math} linear in the local curvature is \begin{math} Q \left\lparen z \right\rparen Jh
\left\lparen p \right\rparen \end{math}. If we keep \begin{math} Jh \left\lparen p
\right\rparen \end{math} fixed in \eqref{proj}, the corresponding right hand side is
\begin{equation*}
    \bigl\lbrack A_{s} \psi \left\lparen z \right\rparen - Q \left\lparen z \right\rparen
        \bigr\rbrack Jh \left\lparen p \right\rparen, \qquad \int_{\mathbb{R}} q \left\lparen
        z \right\rparen \bigl\lbrack A_{s} \psi \left\lparen z \right\rparen - Q \left\lparen
        z \right\rparen \bigr\rbrack \,dz = 0 .
\end{equation*}
As a consequence the solution of this one-dimensional problem has zero \begin{math} \psi
\end{math}-moment. This cancellation accounts for slowly varying curvature. Variations on the
scale of the width of the layer require the whole interior equation of Section~\ref{physical}.

We can already see where the restriction \begin{math} s > \frac{1}{2} \end{math} enters.
Integrating first in the normal variable on a shell of radius \begin{math} l \geq 1 \end{math}
in \eqref{coef} and using \begin{math} \int q = 2 \end{math}, we get the bound
\begin{equation*}
    C l^{8} l^{2} l^{-9 - 2 s} = C l^{1 - 2 s}.
\end{equation*}
At \begin{math} s = \frac{1}{2} \end{math} the sum of these bounds grows logarithmically with
the outer radius. For \begin{math} s > \frac{1}{2} \end{math} we may allow a factor
\begin{math} l^{\alpha} \end{math} from a H\"older difference and still have
\begin{equation*}
    \sum_{j = 0}^{\infty} 2^{j \lparen 1 - 2 s + \alpha \rparen} < \infty .
\end{equation*}

\subsection{Three assertions used in the proof}
We give the three estimates in the order in which we use them. Let \begin{math} \delta = 2 s -
1 - \alpha \end{math} and \begin{math} B_{*} \geq 1 \end{math}. We restrict the height by
\begin{equation*}
    m = B_{*} D^{-\delta}, \qquad \sup_{p} \frac{\left\lvert h \right\rvert_{2, \alpha;p}}{mD}
        + \sup_{p} \frac{\left\lvert Vh \right\rvert_{2, \alpha;p}}{m \omega} \leq 1 .
\end{equation*}
We denote the expression on the left by \begin{math} \left\lVert h \right\rVert_{\mathcal{X}}
\end{math}. In the next two assertions \begin{math} B_{*} \varepsilon^{\delta - \alpha}
\end{math} is sufficiently small. All heights have the symmetries specified before
Theorem~\ref{main}. If \begin{math} U \end{math} is defined in the tube, write \begin{math}
\dot{U} \left\lparen X \left\lparen p, z \right\rparen \right\rparen = V \left\lbrack U
\left\lparen X \left\lparen \cdot, z \right\rparen \right\rparen \right\rbrack \left\lparen p
\right\rparen \end{math}. We extend this derivative to the whole space as in
\eqref{transport}.

\begin{proposition}\label{stepone}
For any such height the error of the approximation in \begin{math} \left\lvert z \right\rvert
\leq \kappa D/2 \end{math} satisfies
\begin{align*}
    \left\lvert E \left\lparen X \left\lparen p, z \right\rparen \right\rparen - Q
        \left\lparen z \right\rparen Jh \left\lparen p \right\rparen \right\rvert & \leq C
        B_{*} D^{-2 s}, \\
    \left\lvert \dot{E} \left\lparen X \left\lparen p, z \right\rparen \right\rparen - Q
        \left\lparen z \right\rparen V \left\lparen Jh \right\rparen \left\lparen p
        \right\rparen \right\rvert & \leq C B_{*} \omega D^{-1 - 2 s}.
\end{align*}
In the complement the same bounds hold for \begin{math} \left\lvert E \right\rvert \end{math}
and \begin{math} \left\lvert \dot{E} \right\rvert \end{math} alone with \begin{math} B_{*}
\end{math} replaced by one.
\end{proposition}

This is Proposition~\ref{err} below. The extra factor \begin{math} \omega \end{math} in the
second inequality is important. It comes from translating both the observation point and the
surface. Translating just the observation point would differentiate the profile in the
integral.

\begin{proposition}\label{steptwo}
For a given \begin{math} h \end{math} the system \eqref{schemeout}, \eqref{schemein} with the
phase \begin{math} c + P \Phi = A_{s} Jh \end{math} has a small solution. With \begin{math}
\Phi = \Phi \left\lparen h \right\rparen \end{math} denoting its sum, we have
\begin{align*}
    \left\lvert \Phi \right\rvert + \left\lvert \nabla \Phi \right\rvert & \leq C m D^{-1}, \\
    \left\lvert \dot{\Phi} \right\rvert + \left\lvert \nabla \dot{\Phi} \right\rvert & \leq C
        m \omega D^{-2}, \\
    \left\lvert P \Phi \right\rvert & \leq C B_{*} D^{-2 s}.
\end{align*}
At fixed \begin{math} \varepsilon, B_{*} \end{math}, local \begin{math} C^{2} \end{math}
convergence of \begin{math} h, Vh \end{math} in this ball implies local \begin{math} C^{1}
\end{math} convergence of \begin{math} \Phi \end{math} and \begin{math} P \Phi \end{math}.
\end{proposition}

The first two estimates are proved in Section~\ref{solve}. To see the gain of \begin{math}
D^{-\alpha} \end{math} in the last one, keep the value of \begin{math} Jh \end{math} fixed at
a point and replace the surface by the tangent plane. The part of the correction proportional
to this value is \begin{math} \Psi \left\lparen z \right\rparen Jh \end{math}, where
\begin{equation*}
    \left\lparen \left\lparen - \partial_{zz} \right\rparen^{s} + 3 w^{2} - 1 \right\rparen
        \Psi + \psi \int_{\mathbb{R}} \psi \Psi = A_{s} \psi - Q .
\end{equation*}
Multiplication by \begin{math} q \end{math} and integration give \begin{math} \int \psi \Psi =
0 \end{math}. How much do we lose by making these two replacements? This is estimated in
Lemma~\ref{freeze}. The continuity assertion is proved in Section~\ref{degree}, in the
construction of the compact map.

\begin{proposition}\label{stepthree}
For some fixed \begin{math} B_{*} \end{math} and every sufficiently small \begin{math}
\varepsilon \end{math}, the equations
\begin{equation}
    \label{schemeheight} A_{s} Jh = \tau \chi \left\lparen R/K \right\rparen P \Phi
        \left\lparen h \right\rparen, \qquad 0 \leq \tau \leq 1, \quad K \geq 2,
\end{equation}
have no solution on \begin{math} \left\lVert h \right\rVert_{\mathcal{X}} = 1 \end{math}. Here
\begin{math} \chi \end{math} is the cutoff in \eqref{layer}. At \begin{math} \tau = 1
\end{math} there is a solution in the ball for every \begin{math} K \end{math}. A sequence of
these solutions as \begin{math} K \to \infty \end{math} converges locally, together with
\begin{math} Vh \end{math}, in \begin{math} C^{2} \end{math} to a solution of \eqref{height}
satisfying \eqref{claim} and \eqref{claim2}.
\end{proposition}

Even on a compact part of the original graph the supremum bound for \begin{math} P \Phi
\end{math} does not suffice in the last step. Indeed a variation of size \begin{math} B_{*}
D^{-2 s} \end{math} between two points at distance one in physical coordinates can contribute
\begin{equation*}
    D^{\alpha} B_{*} D^{-2 s} = B_{*} D^{-1 - \delta} = \frac{m}{D}
\end{equation*}
to the scaled H\"older norm. This is precisely the size allowed for \begin{math} Jh \end{math}
in our ball.

Suppose such oscillations persist. In coordinates \begin{math} \left\lparen y, z \right\rparen
\end{math} on the limiting plane let \begin{math} b, \varphi \end{math} be the limits of
\begin{math} Jh, \Phi \end{math} divided by \begin{math} B_{*} D^{-2 s} \end{math} at the
observation point. Subtracting a Taylor polynomial from the height and restoring its trace
gives a function \begin{math} k \end{math} with \begin{math} \Delta_{y} k = b \end{math}. If
\begin{equation*}
    L = \left\lparen - \Delta \right\rparen^{s} + 3 w^{2} - 1, \qquad c_{0} \left\lparen y
        \right\rparen = \int_{\mathbb{R}} \psi \left\lparen z \right\rparen \varphi
        \left\lparen y, z \right\rparen \,dz,
\end{equation*}
the other two equations become
\begin{equation*}
    L \left\lparen \varphi - qk \right\rparen = \psi \left\lparen A_{s} b - c_{0}
        \right\rparen, \qquad A_{s} b = \lambda_{*} c_{0}, \qquad 0 \leq \lambda_{*} \leq 1 .
\end{equation*}
The parameter \begin{math} \lambda_{*} \end{math} is the limit of the multiplier in
\eqref{schemeheight}. For a tangential frequency \begin{math} \xi \neq 0 \end{math},
elimination of \begin{math} k \end{math} gives the scalar multiplier
\begin{equation*}
    1 + \frac{\lambda_{*}}{A_{s} \left\lvert \xi \right\rvert^{2}} + \left\lparen 1 -
        \lambda_{*} \right\rparen \langle \psi, \left\lparen \left\lparen \left\lvert \xi
        \right\rvert^{2} - \partial_{zz} \right\rparen^{s} + 3 w^{2} - 1 \right\rparen^{-1}
        \psi \rangle .
\end{equation*}
It is positive throughout the deformation. At zero frequency the calculation with \begin{math}
\Psi \end{math} applies. Section~\ref{physical} justifies this argument also for the
differentiated equation. Two estimates for the Jacobi operator in Section~\ref{geometry} then
give the boundary exclusion. We solve \eqref{schemeheight} by degree and pass to the limit in
Section~\ref{degree}.

\subsection{How the assertions imply the theorem}
Choose the limiting \begin{math} h \end{math} of Proposition~\ref{stepthree} and solve the two
equations in Proposition~\ref{steptwo}. By \eqref{reduced} we have \begin{math} c = 0
\end{math}. Thus \begin{math} u = B + \Phi \end{math} satisfies \eqref{eq} as far as the
equation is concerned. For monotonicity let \begin{math} T \end{math} denote the vector field
giving the dot derivative. We shall have \begin{math} \left\lvert T - e_{9} \right\rvert \leq
C \omega \end{math} and \begin{math} n \cdot e_{9} \geq c_{1} \omega \end{math}. Consequently
in each fixed strip
\begin{equation*}
    \partial_{9} u = q \left\lparen z \right\rparen n \cdot e_{9} + \dot{\Phi} + \left\lparen
        e_{9} - T \right\rparen \cdot \nabla \Phi \geq \omega \left\lparen c_{1} q
        \left\lparen z \right\rparen - C m D^{-1} \right\rparen .
\end{equation*}
This is positive. Outside a sufficiently large fixed strip the coefficient \begin{math} 3
u^{2} - 1 \end{math} in the equation of \begin{math} \partial_{9} u \end{math} is positive. In
Section~\ref{mono} we complete the maximum principle argument, verify \eqref{ends} and show
that the zero set cannot be a plane. Section~\ref{leading} concerns the equation for
\begin{math} k_{1} \end{math}.

\section{Two estimates on the minimal graph}\label{geometry}
Two different classes of functions arise when we solve the equation for \begin{math} h
\end{math}. In coordinates on \begin{math} \Gamma \end{math} the right hand side is allowed to
be of order \begin{math} \rho^{-1 - d} \end{math}, for some \begin{math} 0 < d < 1 \end{math}.
If we applied the inverse of a second order operator just counting powers of the radius, we
would obtain a function of size \begin{math} \rho^{1 - d} \end{math}, with gradient of size
\begin{math} \rho^{-d} \end{math}. In the vertical direction we will need two more powers. We
explain how the geometry makes it possible to separate this derivative from the others.

\subsection{Charts at infinity and the vertical Jacobi field}

In this section we use the undilated graph. Write
\begin{equation*}
    x = \left\lparen x^{\prime}, t \right\rparen, \qquad t = F \left\lparen x^{\prime}
        \right\rparen, \qquad r = \left\lvert x^{\prime} \right\rvert, \qquad \rho =
        \left\lparen 1 + r^{2} \right\rparen^{1/2}.
\end{equation*}
We recall the estimate of \cite{DPKW}, Lemma 3.1 and Theorem 3.2, equation (3.62) of the arXiv
version. Interchanging the blocks if necessary we have, for \begin{math} t > 0 \end{math},
\begin{equation}
    \label{Fzero} F_{0} = r^{3} g \left\lparen \vartheta \right\rparen, \qquad 0 \leq F -
        F_{0} \leq C r^{-\sigma} \quad \left\lparen r \gg 1 \right\rparen, \qquad \sigma > 0 .
\end{equation}
Here \begin{math} \vartheta \end{math} is the angle in the plane of the radii \begin{math}
\left\lvert x_{+} \right\rvert, \left\lvert x_{-} \right\rvert \end{math}. The function
\begin{math} g \end{math} vanishes simply on the diagonal, is positive on the open sector and
has an even expansion at the axis. In particular
\begin{equation*}
    \left\lvert \nabla F_{0} \right\rvert^{2} = r^{4} \bigl\lparen 9 g^{2} + \left\lparen
        g^{\prime} \right\rparen^{2} \bigr\rparen \asymp r^{4} .
\end{equation*}
The regular parts of the level sets of \begin{math} F_{0} \end{math} are minimal hypersurfaces
of \begin{math} \mathbb{R}^{8} \end{math}.

We shall need estimates for derivatives although \eqref{Fzero} gives only the values of
\begin{math} F \end{math}. Take a point of radius \begin{math} r_{0} \gg 1 \end{math} and
height \begin{math} t_{0} \end{math}. Introduce the variables
\begin{equation*}
    y^{\prime} = \frac{x^{\prime}}{r_{0}}, \qquad y_{9} = \frac{x_{9} - t_{0}}{r_{0}}.
\end{equation*}
By homogeneity, on each compact horizontal annulus the equation of the rescaled graph takes
the form
\begin{equation}
    \label{scaledend} F_{0} \left\lparen y^{\prime} \right\rparen = t_{0}/r_{0}^{3} +
        y_{9}/r_{0}^{2} + O \left\lparen r_{0}^{-3 - \sigma} \right\rparen
\end{equation}
Take a sequence with \begin{math} r_{0} \to \infty \end{math} and, passing to a subsequence,
\begin{math} \frac{t_{0}}{r_{0}^{3}} \to c \end{math}. In a fixed bounded vertical interval we
have
\begin{equation*}
    \left\lvert F_{0} \left\lparen y^{\prime} \right\rparen - t_{0}/r_{0}^{3} \right\rvert
        \leq C r_{0}^{-2}.
\end{equation*}
For example, on a patch \begin{math} U \end{math} where \begin{math} \left\lvert \partial_{1}
F_{0} \right\rvert \geq c_{*} > 0 \end{math} we have
\begin{equation*}
    \left\lvert \left\lbrace y \in U: \left\lvert F_{0} \left\lparen y^{\prime} \right\rparen
        - \frac{t_{0}}{r_{0}^{3}} \right\rvert \leq C r_{0}^{-2} \right\rbrace \right\rvert
        \leq C_{U} r_{0}^{-2}.
\end{equation*}
Indeed we integrate first in \begin{math} y_{1} \end{math}. Finitely many such patches cover
the part of the annulus under consideration. It follows that the two phases converge locally
in measure to the two sides of
\begin{equation*}
    \left\lbrace F_{0} = c \right\rbrace \times \mathbb{R} .
\end{equation*}
For \begin{math} c = 0 \end{math} we are working away from the vertex.

The vertical calibration gives local area minimization. Let \begin{math} E_{j} \end{math}
denote the epigraphs in the new variables and \begin{math} E \end{math} the limiting set. We
recall the argument that excludes multiplicity in this convergence. Take concentric balls
\begin{math} B_{r} \Subset B_{r + \eta} \end{math} in a patch. By integration in the radius we
may choose \begin{math} r < r_{j} < r + \eta \end{math} such that
\begin{equation*}
    \mathcal{H}^{8} \bigl\lparen \left\lparen E_{j} \mathbin{\triangle} E \right\rparen \cap
        \partial B_{r_{j}} \bigr\rparen \leq \frac{2}{\eta} \bigl\lvert \left\lparen E_{j}
        \mathbin{\triangle} E \right\rparen \cap B_{r + \eta} \bigr\rvert = o \left\lparen 1
        \right\rparen .
\end{equation*}
We choose these spheres also among those on which the traces exist. Replacing \begin{math}
E_{j} \end{math} by \begin{math} E \end{math} inside \begin{math} B_{r_{j}} \end{math} and
using minimality gives
\begin{equation*}
    P \left\lparen E_{j}, B_{r} \right\rparen \leq P \left\lparen E, B_{r + \eta}
        \right\rparen + o \left\lparen 1 \right\rparen,
\end{equation*}
where \begin{math} P \end{math} denotes perimeter. Let \begin{math} \eta \end{math} decrease
to zero. At each radius with \begin{math} \left\lvert D \mathbf{1}_{E} \right\rvert
\left\lparen \partial B_{r} \right\rparen = 0 \end{math}, lower semicontinuity gives
\begin{math} P \left\lparen E_{j}, B_{r} \right\rparen \to P \left\lparen E, B_{r}
\right\rparen \end{math}. Interior regularity for minimizing boundaries \cite{Giusti} now
gives a single graph over the tangent plane on a smaller ball. The minimal surface equation
gives estimates of all orders. The argument applies to every such sequence of points,
including points approaching the axes. Returning to the original variables we get, for each
fixed \begin{math} j \end{math},
\begin{equation*}
    \left\lvert \nabla^{j} A \right\rvert \leq C_{j} \rho^{-1 - j}.
\end{equation*}
We also obtain a normal tube of width \begin{math} c_{1} \rho \end{math}. Indeed, if
\begin{math} c_{1} \end{math} is small, two candidate footpoints must lie in the same graph
chart.

For example, if \begin{math} \mathcal{Y}_{p} \end{math} denotes projection coordinates in the
tangent plane, with \begin{math} \mathcal{Y}_{p} \left\lparen 0 \right\rparen = p \end{math},
the norm used in \eqref{claim2} is equivalent, in physical variables, to
\begin{equation*}
    \sum_{j = 0}^{2} D \left\lparen p \right\rparen^{j} \sup_{B_{cD \lparen p \rparen}}
        \left\lvert \partial^{j} \left\lparen u \circ \mathcal{Y}_{p} \right\rparen
        \right\rvert + D \left\lparen p \right\rparen^{2 + \alpha} \left\lbrack \partial^{2}
        \left\lparen u \circ \mathcal{Y}_{p} \right\rparen \right\rbrack_{\alpha;B_{cD \lparen
        p \rparen}}.
\end{equation*}
Here \begin{math} \mathcal{Y}_{p} \end{math} maps the tangent ball to the surface. For
instance if \begin{math} U \left\lparen y \right\rparen = u \left\lparen \mathcal{Y}_{p}
\left\lparen D \left\lparen p \right\rparen y \right\rparen \right\rparen \end{math}, then
\begin{equation*}
    \partial_{ij} U \left\lparen y \right\rparen = D \left\lparen p
        \right\rparen^{2}\,\partial_{ij} \left\lparen u \circ \mathcal{Y}_{p} \right\rparen
        \left\lparen D \left\lparen p \right\rparen y \right\rparen .
\end{equation*}
This scaling of the tangential derivatives applies also inside a strip of fixed normal width.
On the undilated graph we use \begin{math} \rho \end{math} in place of \begin{math} D
\end{math}.

Next we compute the limit of the vertical Jacobi field. In the scaled variables we may solve
for a horizontal coordinate, say \begin{math} y_{1} = G \left\lparen y^{\prime \prime}, y_{9}
\right\rparen \end{math} with \begin{math} \partial_{1} F_{0} > 0 \end{math} in the patch.
Then
\begin{equation*}
    \partial_{9} G > 0, \qquad a = \frac{\partial_{9} G}{\sqrt{1 + \left\lvert \nabla G
        \right\rvert^{2}}} .
\end{equation*}
Subtract \eqref{scaledend} at heights \begin{math} u < v \end{math}, with \begin{math}
y^{\prime \prime} \end{math} fixed. The mean value theorem gives
\begin{equation*}
    r_{0}^{2} \left\lbrack G \left\lparen y^{\prime \prime}, v \right\rparen - G \left\lparen
        y^{\prime \prime}, u \right\rparen \right\rbrack \ \longrightarrow \ \left\lparen v -
        u \right\rparen /\partial_{1} F_{0}
\end{equation*}
with the derivative evaluated on the limiting level. The expression on the left is precisely
\begin{equation*}
    \int_{u}^{v} r_{0}^{2} a \sqrt{1 + \left\lvert \nabla G \right\rvert^{2}}\,dy_{9} .
\end{equation*}
For a fixed segment interior to the patch this gives positive upper and lower bounds for the
integral. The scaled metric and curvature are bounded. Applying Harnack's inequality to the
positive Jacobi field \begin{math} r_{0}^{2} a \end{math} along a chain of interior balls
through the segment gives the same bounds, with different constants, for the field on each
smaller connected patch.

Interior estimates now give smooth convergence along subsequences. Every limit satisfies the
integral identity for all \begin{math} u < v \end{math}. On the limiting cylinder we have
\begin{equation*}
    \sqrt{1 + \left\lvert \nabla G \right\rvert^{2}} = \frac{\left\lvert \nabla F_{0}
        \right\rvert}{\partial_{1} F_{0}}.
\end{equation*}
Consequently on smaller charts
\begin{equation*}
    r_{0}^{2} a \longrightarrow \frac{1}{\left\lvert \nabla F_{0} \right\rvert}
\end{equation*}
with all fixed scaled derivatives. In particular \begin{math} a \asymp \rho^{-2} \end{math}
and \begin{math} \left\lvert \nabla^{j} a \right\rvert \leq C_{j} \rho^{-2 - j} \end{math}.

\subsection{The field associated with dilations}
For any positive Jacobi field \begin{math} a \end{math} one has
\begin{equation}
    \label{quotient} J_{\Gamma} \left\lparen a v \right\rparen = a \Delta_{\Gamma} v + 2
        \nabla_{\Gamma} a \cdot \nabla_{\Gamma} v = a^{-1}\operatorname{div}_{\Gamma}
        \left\lparen a^{2} \nabla_{\Gamma} v \right\rparen .
\end{equation}
The field obtained by vertical translation is positive on the whole graph. We also want a
comparison function which vanishes when the two radii agree. Dilations preserve this set, and
differentiating the minimal graphs \begin{math} \lambda \Gamma \end{math} supplies such a
function.

A dilation gives the Jacobi field
\begin{equation*}
    Z = - x \cdot \nu = \left\lparen rF_{r} - F \right\rparen a .
\end{equation*}
We show that \begin{math} Z \asymp t \rho^{-2} \end{math} on the positive end. Consider points
of radius \begin{math} r_{0} \to \infty \end{math} with \begin{math} t_{0} > 0 \end{math} and
\begin{math} \frac{t_{0}}{r_{0}^{3}} \to c \end{math}. If \begin{math} c > 0 \end{math}, the
limits of \begin{math} \nu \end{math} and \begin{math} r_{0}^{2} a \end{math}, together with
Euler's identity for \begin{math} F_{0} \end{math}, give
\begin{equation*}
    \frac{Z}{r_{0}} \longrightarrow \frac{y^{\prime} \cdot \nabla F_{0} \lparen y^{\prime}
        \rparen - c}{\left\lvert \nabla F_{0} \lparen y^{\prime} \rparen \right\rvert} =
        \frac{2 c}{\left\lvert \nabla F_{0} \lparen y^{\prime} \rparen \right\rvert}.
\end{equation*}

Suppose now that \begin{math} \frac{t_{0}}{r_{0}^{3}} \to 0 \end{math} but \begin{math}
\frac{t_{0}}{r_{0}} \to \infty \end{math}. Write the scaled surface as a normal graph over the
cone times the line, using the horizontal normal \begin{math} - \frac{\nabla
F_{0}}{\left\lvert \nabla F_{0} \right\rvert} \end{math} of the cone. In \eqref{scaledend} the
last two terms satisfy
\begin{equation*}
    r_{0}^{-2} + r_{0}^{-3 - \sigma} = o \left\lparen t_{0}/r_{0}^{3} \right\rparen .
\end{equation*}
Thus the normal displacement divided by \begin{math} \frac{t_{0}}{r_{0}^{3}} \end{math}
converges locally uniformly to \begin{math} g_{*} = - \frac{1}{\left\lvert \nabla F_{0}
\right\rvert} \end{math}. It solves the linear equation obtained by integrating the derivative
of mean curvature between the two minimal surfaces. On smaller charts the coefficients are
uniformly smooth and the equation is uniformly elliptic. Hence the convergence holds in
\begin{math} C^{1} \end{math} there. The first variation of \begin{math} y^{\prime} \cdot
\nu^{\prime} \end{math} is \begin{math} g_{*} - y^{\prime} \cdot \nabla g_{*} = 3 g_{*}
\end{math} by homogeneity. Including the vertical component of \begin{math} - x \cdot \nu
\end{math} we get
\begin{equation*}
    \frac{Z}{t_{0}/r_{0}^{2}} \longrightarrow - 3 g_{*} - \frac{1}{\left\lvert \nabla F_{0}
        \right\rvert} = \frac{2}{\left\lvert \nabla F_{0} \right\rvert}.
\end{equation*}

It remains to consider \begin{math} 0 < t \leq Cr \end{math}, for any fixed \begin{math} C
\end{math}. On the limiting cone the limit of \begin{math} r_{0}^{2} a \end{math} is
independent of the last coordinate and homogeneous of degree \begin{math} - 2 \end{math} in
\begin{math} y^{\prime} \end{math}. Consequently in this band
\begin{equation*}
    VZ = - x^{\top} \cdot \nabla_{\Gamma} a = \left\lparen 2 + o \left\lparen 1 \right\rparen
        \right\rparen a, \qquad Vt = 1 - a^{2}, \qquad \left\lvert Vr \right\rvert \leq a .
\end{equation*}
Follow \begin{math} - V \end{math} to the diagonal where \begin{math} Z = 0 \end{math}. The
radius stays comparable to its initial value, so integrating \begin{math} VZ/Vt \end{math}
gives the desired bound. Finally
\begin{equation*}
    \operatorname{div}_{\Gamma} \left\lparen a^{2} \nabla_{\Gamma} \frac{Z}{a} \right\rparen =
        0 .
\end{equation*}
On a truncated half graph \begin{math} \frac{Z}{a} \end{math} vanishes on the diagonal and is
positive on the outer radial boundary for large radius, away from the diagonal. The strong
maximum principle gives \begin{math} Z > 0 \end{math} on the whole open half.

\subsection{The decaying solutions of the Jacobi equation}
On the conical limit the exponent in the next lemma has a simple meaning. Denote the punctured
cone by \begin{math} \mathcal{C} \end{math}. Its link is \begin{math} \mathbb{S}^{3}
\left\lparen \frac{1}{\sqrt{2}} \right\rparen \times \mathbb{S}^{3} \left\lparen
\frac{1}{\sqrt{2}} \right\rparen \end{math}. The normal \begin{math} \left\lparen x_{+}, -
x_{-} \right\rparen /r \end{math} has principal curvatures of absolute value \begin{math}
\frac{1}{r} \end{math} in the six spherical directions. The radial direction and the extra
line have curvature zero. Thus, for functions depending on \begin{math} r \end{math} alone,
\begin{equation}
    \label{indicial} J_{\mathcal{C} \times \mathbb{R}} b = b^{\prime \prime} + \frac{6}{r}
        b^{\prime} + \frac{6}{r^{2}} b, \qquad J_{\mathcal{C} \times \mathbb{R}} r^{\mu} =
        \left\lparen \mu + 2 \right\rparen \left\lparen \mu + 3 \right\rparen r^{\mu - 2}.
\end{equation}
The interval between the two roots gives a strict supersolution throughout the punctured
cylinder. On the other level cylinders we shall use the positive solution arising from
variation of the level. It has the decay of the slower of the two powers.

\begin{lemma}\label{fast}
For \begin{math} 0 < d < 1 \end{math} the Jacobi operator on \begin{math} \Gamma \end{math}
has a unique inverse in the class \begin{math} \left\lvert b \right\rvert \leq C \rho^{-2 - d}
\end{math} for data with \begin{math} \left\lvert g \right\rvert \leq C \rho^{-4 - d}
\end{math}. In particular
\begin{equation}
    \label{fastest} \sup \rho^{2 + d} \left\lvert b \right\rvert \leq C_{d} \sup \rho^{4 + d}
        \left\lvert J_{\Gamma} b \right\rvert .
\end{equation}
No parity is required. The equation for bounded measurable data is understood weakly. Scaled
interior estimates give the corresponding two derivatives for scaled H\"older data.
\end{lemma}
\begin{proof}
Let us solve \begin{math} J_{\Gamma} b = g \end{math} with zero boundary data in a smooth
bounded subdomain of \begin{math} \Gamma \end{math}. We take \begin{math} g \end{math} smooth
for the moment. Putting \begin{math} b = av \end{math} in \eqref{quotient} and integrating by
parts we get
\begin{equation*}
    - \int bJ_{\Gamma} b = \int a^{2} \left\lvert \nabla_{\Gamma} v \right\rvert^{2} .
\end{equation*}
Since \begin{math} a \end{math} is bounded away from zero on the closure of this domain, the
Dirichlet problem for \begin{math} v \end{math} is uniquely solvable. What we need is a bound
for \begin{math} b \end{math} independent of the domain.

Let \begin{math} \Omega_{j} \end{math} be a smooth exhaustion of \begin{math} \Gamma
\end{math}. If the estimate failed we could find solutions \begin{math} b_{j} \end{math} in
\begin{math} \Omega_{j} \end{math}, with \begin{math} b_{j} = 0 \end{math} on \begin{math}
\partial \Omega_{j} \end{math}, and points \begin{math} p_{j} \in \Omega_{j} \end{math} such
that
\begin{equation*}
    \sup_{\Omega_{j}} \rho^{2 + d} \left\lvert b_{j} \right\rvert = 1, \qquad
        \sup_{\Omega_{j}} \rho^{4 + d} \left\lvert g_{j} \right\rvert \longrightarrow 0,
        \qquad \rho \left\lparen p_{j} \right\rparen^{2 + d} \left\lvert b_{j} \left\lparen
        p_{j} \right\rparen \right\rvert \geq \frac{1}{2}.
\end{equation*}
Suppose first that the \begin{math} p_{j} \end{math} stay in a compact set. By interior
estimates a subsequence of the \begin{math} b_{j} \end{math} converges locally uniformly to a
nonzero solution \begin{math} b \end{math} of \begin{math} J_{\Gamma} b = 0 \end{math}. But
\begin{equation*}
    \operatorname{div}_{\Gamma} \left\lparen a^{2} \nabla_{\Gamma} \frac{b}{a} \right\rparen =
        0, \qquad \left\lvert \frac{b}{a} \right\rvert \leq C \rho^{-d}.
\end{equation*}
The maximum principle applied to both signs of \begin{math} \frac{b}{a} \end{math} gives
\begin{math} b = 0 \end{math}. We may thus assume that \begin{math} p_{j} = \left\lparen
p^{\prime}_{j}, t_{j} \right\rparen \end{math}, \begin{math} r_{j} = \left\lvert
p^{\prime}_{j} \right\rvert \to \infty \end{math}. In the coordinates of \eqref{scaledend} set
\begin{equation*}
    \widetilde{b}_{j} \left\lparen y^{\prime}, y_{9} \right\rparen = r_{j}^{2 + d} b_{j}
        \left\lparen r_{j} y^{\prime}, t_{j} + r_{j} y_{9} \right\rparen .
\end{equation*}
After passing to a subsequence we have \begin{math} \frac{t_{j}}{r_{j}^{3}} \to c \end{math}.
On compact sets away from \begin{math} y^{\prime} = 0 \end{math} the graphs converge to
\begin{math} M_{c} \times \mathbb{R} \end{math}, \begin{math} M_{c} = \left\lbrace F_{0} = c
\right\rbrace \end{math}. For \begin{math} c = 0 \end{math} we take the regular part of this
level. In these coordinates the new right hand side tends to zero. Indeed, writing
\begin{math} r = \left\lvert y^{\prime} \right\rvert \end{math} we have
\begin{equation*}
    r_{j}^{4 + d} \left\lvert g_{j} \left\lparen r_{j} y^{\prime}, t_{j} + r_{j} y_{9}
        \right\rparen \right\rvert \leq r^{-4 - d} \sup_{\Omega_{j}} \rho^{4 + d} \left\lvert
        g_{j} \right\rvert .
\end{equation*}

The rescaled Dirichlet boundaries need not stay out of these charts. Extend \begin{math}
\left\lvert \widetilde{b}_{j} \right\rvert \end{math} by zero. In local coordinates on the
limiting cylinder put
\begin{equation*}
    U \left\lparen y \right\rparen = \limsup_{\substack{j \to \infty \\
    \widetilde{y} \to y}} \left\lvert \widetilde{b}_{j} \left\lparen \widetilde{y}
        \right\rparen \right\rvert .
\end{equation*}
Passing to a subsequence so that \begin{math} \frac{p^{\prime}_{j}}{r_{j}} \to y^{\prime}_{*}
\end{math}, we have
\begin{equation*}
    J_{M_{c} \times \mathbb{R}} U \geq 0, \qquad 0 \leq U \leq r^{-2 - d}, \qquad U
        \left\lparen y^{\prime}_{*}, 0 \right\rparen \geq \frac{1}{2},
\end{equation*}

Indeed the zero extensions satisfy \begin{math} J \left\lvert b_{j} \right\rvert \geq -
\left\lvert g_{j} \right\rvert \end{math} weakly before rescaling, by convex approximation and
the sign of the outgoing derivative. For the limiting inequality take a smooth function
\begin{math} \phi \end{math} touching \begin{math} U \end{math} strictly from above at a point
\begin{math} y \end{math} with \begin{math} U \left\lparen y \right\rparen > 0 \end{math}.
Along a subsequence there are local maxima \begin{math} y_{j} \end{math} of \begin{math}
\left\lvert \widetilde{b}_{j} \right\rvert - \phi \end{math} such that
\begin{equation*}
    y_{j} \to y, \qquad \left\lvert \widetilde{b}_{j} \left\lparen y_{j} \right\rparen
        \right\rvert \to U \left\lparen y \right\rparen > 0 .
\end{equation*}
They are interior points, since the extended functions vanish at the boundary. The
differential inequality there gives in the limit
\begin{equation*}
    \Delta_{M_{c} \times \mathbb{R}} \phi \left\lparen y \right\rparen + \left\lvert A_{M_{c}}
        \right\rvert^{2} \phi \left\lparen y \right\rparen \geq 0 .
\end{equation*}
At a zero of \begin{math} U \end{math} this follows directly from \begin{math} \phi \geq U
\geq 0 \end{math} near \begin{math} y \end{math}. The bounds on \begin{math} U \end{math}
follow from the normalization. Suppose \begin{math} c \neq 0 \end{math}. Varying the level
gives a positive Jacobi field \begin{math} \left\lvert \nabla F_{0} \right\rvert^{-1}
\end{math}. On dividing by this field we obtain
\begin{equation*}
    0 \leq U \left\lparen y^{\prime}, y_{9} \right\rparen \left\lvert \nabla F_{0}
        \left\lparen y^{\prime} \right\rparen \right\rvert \leq C r^{-d}.
\end{equation*}
The radial parametrization \begin{math} r = \left\lparen c/g \left\lparen \vartheta
\right\rparen \right\rparen^{1/3} \end{math} over the corresponding sector shows that
\begin{math} M_{c} \end{math} is connected, unbounded and stays away from \begin{math} r = 0
\end{math}. Take \begin{math} \left\lparen y^{\prime}_{i}, z_{i} \right\rparen \end{math} such
that
\begin{equation*}
    U \left\lparen y^{\prime}_{i}, z_{i} \right\rparen \left\lvert \nabla F_{0} \left\lparen
        y^{\prime}_{i} \right\rparen \right\rvert \longrightarrow \sup_{M_{c} \times
        \mathbb{R}} U \left\lvert \nabla F_{0} \right\rvert > 0 .
\end{equation*}
By the decay just proved, \begin{math} y^{\prime}_{i} \end{math} remains in a compact set.
Translate \begin{math} U \end{math} in the last variable by \begin{math} z_{i} \end{math} and
take the upper limit as before. The corresponding quotient still satisfies the inequality
obtained by dividing by the positive field. It attains the same positive supremum at
\begin{math} \left\lparen \lim y^{\prime}_{i}, 0 \right\rparen \end{math} along a subsequence.
By the strong maximum principle it is constant, in contradiction with its decay. On the cone
we use \eqref{indicial}, which gives
\begin{equation*}
    J_{\mathcal{C} \times \mathbb{R}} r^{-2 - d} = - d \left\lparen 1 - d \right\rparen r^{-4
        - d} < 0 .
\end{equation*}
Let \begin{math} \left\lparen y^{\prime}_{i}, z_{i} \right\rparen \end{math} be a maximizing
sequence for \begin{math} r^{2 + d} U \end{math} and \begin{math} r_{i} = \left\lvert
y^{\prime}_{i} \right\rvert \end{math}. The functions
\begin{equation*}
    r_{i}^{2 + d} U \left\lparen r_{i} y^{\prime}, z_{i} + r_{i} y_{9} \right\rparen
\end{equation*}
satisfy the same inequality and the same bound as \begin{math} U \end{math}. Their upper limit
is touched from above at radius one and height zero by \begin{math} \left\lparen \sup r^{2 +
d} U \right\rparen r^{-2 - d} \end{math}, contradicting the strict inequality. We have proved
the estimate on the exhausting domains. Interior estimates and a diagonal selection give a
solution on \begin{math} \Gamma \end{math}. For measurable \begin{math} g \end{math}
approximate \begin{math} \rho^{4 + d} g \end{math} by smooth functions on a locally finite
covering, with a uniform supremum bound and convergence in \begin{math} L^{p}_{\mathrm{loc}}
\end{math} for some \begin{math} p > 8 \end{math}. Multiplying back by \begin{math} \rho^{-4 -
d} \end{math}, we can pass to the limit by the local \begin{math} W^{2, p} \end{math}
estimates. For a solution of \begin{math} J_{\Gamma} b = 0 \end{math} in the indicated decay
class we have \begin{math} \left\lvert b/a \right\rvert \leq C \rho^{-d} \end{math}, so the
maximum principle used at the beginning gives uniqueness and hence \eqref{fastest} for any
solution.
\end{proof}

\subsection{Heights which may grow}
The preceding inverse applies directly to the derivative in the direction \begin{math} V
\end{math}. Applying it to the full right hand side of the height equation would require three
more powers of decay than we have. We use instead a consequence of the symmetries and a bound
on \begin{math} Vb \end{math} which has the correct decay. This gives a uniqueness and
compactness statement for the height itself. Existence for this second problem will be
obtained by truncating the data.

\begin{lemma}\label{slow}
Suppose invariant odd functions \begin{math} b_{j} \end{math} satisfy
\begin{equation}
    \label{slowa} \left\lvert b_{j} \right\rvert \leq C \rho^{1 - d}, \qquad \left\lvert
        Vb_{j} \right\rvert \leq C \rho^{-2 - d}, \qquad \left\lvert J_{\Gamma} b_{j}
        \right\rvert \leq o \left\lparen 1 \right\rparen \rho^{-1 - d}
\end{equation}
with \begin{math} 0 < d < 1 \end{math}. Then \begin{math} \sup \rho^{d - 1} \left\lvert b_{j}
\right\rvert \to 0 \end{math}.
\end{lemma}
\begin{proof}
On the end we have the stronger estimate
\begin{equation}
    \label{angular} \left\lvert b_{j} \right\rvert \leq C \left\lvert t \right\rvert \,
        \rho^{-2 - d}.
\end{equation}
To see this take a point of radius \begin{math} r \end{math} with \begin{math} 0 < t \leq
c_{0} r^{3} \end{math}. Follow \begin{math} - V \end{math} towards the diagonal, using the
height as parameter. As long as the radius along this curve lies between \begin{math}
\frac{r}{2} \end{math} and \begin{math} 2 r \end{math} we have
\begin{equation*}
    Vt = 1 - a^{2} \geq \frac{1}{2}, \qquad \left\lvert \frac{d}{dt} r^{3} \right\rvert =
        \frac{3 r^{2} \left\lvert Vr \right\rvert}{Vt} \leq C .
\end{equation*}
Thus the variation of the cube of the radius is at most \begin{math} Cc_{0} r^{3} \end{math}.
For \begin{math} c_{0} \end{math} small we reach height zero before leaving the annulus. By
the sign of \begin{math} F \end{math} this point is on the diagonal, where \begin{math} b_{j}
\end{math} vanishes by invariance and oddness. Integrating \begin{math} \frac{Vb_{j}}{Vt}
\end{math} gives \eqref{angular}. Reflection takes care of negative heights. In the remaining
region \begin{math} \left\lvert t \right\rvert > c_{0} r^{3} \end{math} the first bound of
\eqref{slowa} suffices.

Suppose now that \begin{math} \rho^{d - 1} \left\lvert b_{j} \right\rvert \end{math} stays
bounded below by a positive constant at points \begin{math} p_{j} \end{math}. If the points
remain bounded we get a nonzero Jacobi field \begin{math} b \end{math} by local compactness.
On the positive end
\begin{equation*}
    \left\lvert b \right\rvert \leq C t \rho^{-2 - d} \leq C \rho^{-d} Z .
\end{equation*}
Given \begin{math} \eta > 0 \end{math}, compare \begin{math} \left\lparen \pm b - \eta Z
\right\rparen /a \end{math} with zero on the half graph cut off at a large radius. The
inequality holds on the outer boundary and both functions vanish on the diagonal. The maximum
principle and then \begin{math} \eta \to 0 \end{math} give \begin{math} b = 0 \end{math}.

If \begin{math} r_{j} = \left\lvert p^{\prime}_{j} \right\rvert \to \infty \end{math},
\eqref{angular} implies that \begin{math} \frac{\left\lvert t_{j} \right\rvert}{r_{j}^{3}}
\end{math} is bounded away from zero. The functions rescaled by \begin{math} r_{j}^{d - 1}
\end{math} converge along a subsequence to a nonzero Jacobi field on \begin{math} M_{c} \times
\mathbb{R} \end{math} with \begin{math} c \neq 0 \end{math}. As we verify just below, this
field is bounded by \begin{math} C r^{-2 - d} \end{math}. We have already ruled out such a
field in the proof of Lemma~\ref{fast}.
\end{proof}

Observe how the power three lost in the comparison above is recovered. The parameter
\begin{math} t \end{math} varies by order \begin{math} r^{3} \end{math} on the angular scale
of the end, whereas a ball of radius \begin{math} r \end{math} sees a variation of at most
order \begin{math} r \end{math}. For the rescaled functions the inequality used in the proof
is
\begin{equation*}
    r_{j}^{d - 1} \left\lvert b_{j} \left\lparen r_{j} y^{\prime}, t_{j} + r_{j} y_{9}
        \right\rparen \right\rvert \leq C \left\lvert \frac{t_{j}}{r_{j}^{3}} +
        \frac{y_{9}}{r_{j}^{2}} \right\rvert \left\lvert y^{\prime} \right\rvert^{-2 - d}.
\end{equation*}
It first excludes the level zero and then supplies decay on the other limiting cylinders. A
bound on the ordinary gradient at its natural scale would give neither conclusion.

\subsection{Differentiation in the vertical tangential direction}

In physical coordinates we shall also use, on the minimal graph,
\begin{align}
    \nabla V & = aA, \quad AV = - \nabla a, \quad \nabla_{V} A = - \nabla^{2} a - aA^{2},
        \nonumber\\
    \left\lbrack J, V \right\rbrack h & = 2 a A: \nabla^{2} h + 2\operatorname{Ric}
        \left\lparen V \right\rparen \cdot \nabla h - \left\lparen V \left\lvert A
        \right\rvert^{2} \right\rparen h .
    \label{comm}
\end{align}
Indeed \begin{math} V = \nabla_{\Gamma} t \end{math} and \begin{math} \nabla^{2} t = a A
\end{math}. Differentiating \begin{math} AV = - \nabla a \end{math} and using Codazzi in the
term containing the derivative of \begin{math} A \end{math} gives the first line. To obtain
the second one we apply the polarized Bochner identity to \begin{math} t \end{math} and
\begin{math} h \end{math}, recalling that \begin{math} \Delta_{\Gamma} t = 0 \end{math}. Thus
\begin{equation*}
    \Delta_{\Gamma} \left\lparen Vh \right\rparen - V \left\lparen \Delta_{\Gamma} h
        \right\rparen = 2 \nabla^{2} t: \nabla^{2} h + 2\operatorname{Ric} \left\lparen V
        \right\rparen \cdot \nabla h .
\end{equation*}
It remains to commute multiplication by \begin{math} \left\lvert A \right\rvert^{2} \end{math}
with \begin{math} V \end{math}. We shall also use \eqref{comm} when \begin{math} h, Vh \in
C^{2, \alpha}_{\mathrm{loc}} \end{math}. The commutator identity holds in distributions, and
the right hand side of \begin{math} V \left\lparen Jh \right\rparen = J \left\lparen Vh
\right\rparen - \left\lbrack J, V \right\rbrack h \end{math} is continuous. It is the
derivative along the flow, as also follows by differentiating the pulled back graph operator
in a moving chart. Since \begin{math} \operatorname{Ric} \left\lparen V \right\rparen = -
A^{2} V \end{math}, the three coefficients in the commutator have scaled smooth bounds
\begin{math} C \frac{\omega}{D}, \ C \frac{\omega}{D^{2}}, \ C \frac{\omega}{D^{3}}
\end{math}.

\section{The error of the layer and its tangential derivative}\label{error}
Return to \begin{math} \Gamma_{\varepsilon} \end{math}. We fix the exponents
\begin{equation}
    \label{exps} \gamma = 2 s - 1, \quad \alpha = \gamma/4, \quad \delta = \gamma - \alpha,
        \quad m = B_{*} D^{-\delta}.
\end{equation}
Here \begin{math} B_{*} \geq 1 \end{math} is a constant, eventually fixed large, and
\begin{math} B_{*} \varepsilon^{\delta - \alpha} \end{math} is small. All constants in the
estimates on trial heights below are independent of these choices. In particular \begin{math}
mD^{\alpha} \leq B_{*} \varepsilon^{\delta - \alpha} \end{math}. We use the closed unit ball
of the norm
\begin{equation}
    \label{ball} \left\lVert h \right\rVert_{\mathcal{X}} = \sup_{p} \frac{\left\lvert h
        \right\rvert_{2, \alpha;p}}{mD} + \sup_{p} \frac{\left\lvert Vh \right\rvert_{2,
        \alpha;p}}{m \omega}.
\end{equation}
Bounds are uniform on this ball. The graph of \begin{math} f \end{math} has a normal tube of
width \begin{math} cD \end{math} by the chart bounds of Section~\ref{geometry}. Write
\begin{math} d \end{math} for the global signed distance, positive on the side selected by the
upward normal. We only differentiate the distance in this tube. Fix a sufficiently small
\begin{math} \kappa > 0 \end{math} and take a smooth even cutoff \begin{math} \chi \end{math}
equal to one on \begin{math} \left\lbrack - 1, 1 \right\rbrack \end{math} and zero outside
\begin{math} \left\lbrack - 2, 2 \right\rbrack \end{math}, with values in \begin{math}
\left\lbrack 0, 1 \right\rbrack \end{math}. Define
\begin{equation}
    B \left\lparen X \right\rparen = \chi \left\lparen d/ \left\lparen \kappa D \left\lparen X
        \right\rparen \right\rparen \right\rparen w \left\lparen d \right\rparen +
        \left\lparen 1 - \chi \left\lparen d/ \left\lparen \kappa D \left\lparen X
        \right\rparen \right\rparen \right\rparen \right\rparen \operatorname{sign}d .
    \label{layer}
\end{equation}
The two sides outside the tube are given by the normal deformation of the original graph.
Indeed the displacement extends to a diffeomorphism by cutting it off in its original tube,
with derivative differing from the identity by \begin{math} O \left\lparen m \right\rparen
\end{math}. We use the estimates
\begin{equation}
    \label{qdec} 1 - \left\lvert w \left\lparen z \right\rparen \right\rvert \leq C \langle z
        \rangle^{-2 s}, \qquad \left\lvert w^{\lparen j \rparen} \left\lparen z \right\rparen
        \right\rvert \leq C_{j} \langle z \rangle^{-1 - 2 s} \quad \left\lparen j \geq 1
        \right\rparen
\end{equation}
where \begin{math} \langle z \rangle = \left\lparen 1 + z^{2} \right\rparen^{1/2} \end{math}.
For the layer and its first derivative see \cite[Theorems 2.4 and 2.7]{CaS2}. The higher
bounds follow by differentiating \begin{math} w = \left\lparen \left\lparen - \partial_{zz}
\right\rparen^{s} + 2 \right\rparen^{-1} \left\lparen 3 w - w^{3} \right\rparen \end{math},
leaving one derivative on the kernel whose tail is \begin{math} O \left\lparen \left\lvert z
\right\rvert^{-2 - 2 s} \right\rparen \end{math}, as in Section~\ref{solve}.

\subsection{The normal graph and its curvature}
We give explicitly the formulas used when \begin{math} h \end{math} is large in absolute
value. All covariant derivatives in this computation are on the reference surface. Put
\begin{math} S = I - hA \end{math}, \begin{math} b = S^{-1} \nabla h \end{math} and
\begin{math} \beta = \left\lparen 1 + \left\lvert b \right\rvert^{2} \right\rparen^{1/2}
\end{math}. In a geodesic orthonormal frame \begin{math} e_{i} \end{math} at the point in
question one has
\begin{align}
    f_{i} & = Se_{i} + h_{i} \nu, \qquad n = \beta^{-1} \left\lparen \nu - b \right\rparen,
        \nonumber\\
    \left\lparen g_{h} \right\rparen_{ij} & = \langle Se_{i}, Se_{j} \rangle + h_{i} h_{j},
        \qquad g_{h}^{-1} = S^{-1} \left\lparen I - \frac{b \otimes b}{1 + \left\lvert b
        \right\rvert^{2}} \right\rparen S^{-1}.
    \label{metric}
\end{align}
In particular the condition needed for the change of variables is smallness of \begin{math}
\left\lvert h \right\rvert \left\lvert A \right\rvert + \left\lvert \nabla h \right\rvert
\end{math}, which follows from \eqref{ball}. For the normal in \eqref{metric} to be upward
pointing one needs more. Taking the scalar product with \begin{math} e_{9} \end{math} and
using \begin{math} AV = - \nabla a \end{math} gives
\begin{equation}
    \label{verticalcomponent} \beta n \cdot e_{9} = a - Vh + h \langle S^{-1} \nabla a, \nabla
        h \rangle .
\end{equation}
In fact \begin{math} S^{-1} V = V - hS^{-1} \nabla a \end{math}. The last term in
\eqref{verticalcomponent} is \begin{math} O \left\lparen m^{2} \omega \right\rparen
\end{math}, while \begin{math} Vh = O \left\lparen m \omega \right\rparen \end{math}. This
gives a direct check on the role of the second term in the norm.

The normal and tangential components, relative to the reference surface, of the second
derivative of \begin{math} f \end{math} are
\begin{align*}
    \nu \cdot f_{ij} & = A_{ij} + h_{ij} - h \left\lparen A^{2} \right\rparen_{ij}, \\
    \left\lparen f_{ij} \right\rparen^{\top} & = - h_{i} Ae_{j} - h_{j} Ae_{i} - h
        \left\lparen \nabla_{i} A \right\rparen e_{j}.
\end{align*}
In arbitrary coordinates one subtracts the reference Christoffel symbols times \begin{math}
f_{k} \end{math} on the left. This subtraction disappears when we take the scalar product with
\begin{math} n \end{math}. Thus
\begin{equation*}
    H_{h} = \beta^{-1} g_{h}^{ij} \bigl\lbrace A_{ij} + h_{ij} - h \left\lparen A^{2}
        \right\rparen_{ij} + b \cdot \left\lbrack h_{i} Ae_{j} + h_{j} Ae_{i} + h \left\lparen
        \nabla_{i} A \right\rparen e_{j} \right\rbrack \bigr\rbrace .
\end{equation*}
To compute the linear part replace \begin{math} h \end{math} by \begin{math} \lambda h
\end{math}. At \begin{math} \lambda = 0 \end{math},
\begin{equation*}
    \left. \frac{d}{d \lambda} g_{\lambda h}^{ij} \right\rvert_{\lambda = 0} = 2 hA^{ij},
        \qquad \left. \frac{d}{d \lambda} \beta_{\lambda h} \right\rvert_{\lambda = 0} = 0,
\end{equation*}
where we have indicated the height in \begin{math} \beta \end{math} as well. Since
\begin{math} b \end{math} vanishes at \begin{math} \lambda = 0 \end{math}, the last scalar
product in braces has zero derivative there. Hence
\begin{equation*}
    \left. \frac{d}{d \lambda} H_{\lambda h} \right\rvert_{\lambda = 0} = 2 h \left\lvert A
        \right\rvert^{2} + \Delta_{\Gamma_{\varepsilon}} h - h \left\lvert A \right\rvert^{2}
        = Jh .
\end{equation*}

Consider a tangent chart \begin{math} \mathcal{Y}_{p} \end{math} as in Section~\ref{geometry}.
The estimate needed for a uniform tube is
\begin{equation*}
    \left\lVert \frac{\lparen f - \mathrm{Id} \rparen \circ \mathcal{Y}_{p} \left\lparen D
        \lparen p \rparen \, \cdot \right\rparen}{D \lparen p \rparen} \right\rVert_{C^{2,
        \alpha} \lparen B_{c} \rparen} \leq C m \left\lparen p \right\rparen .
\end{equation*}
It follows by writing \begin{math} f - \mathrm{Id} = h \nu \end{math} and using \eqref{ball}.
For the map \begin{math} X \left\lparen p, z \right\rparen = f \left\lparen p \right\rparen +
zn \left\lparen p \right\rparen \end{math} the columns of the differential are
\begin{equation*}
    X_{i} = \left\lparen I - zA_{h} \right\rparen f_{i}, \qquad X_{z} = n .
\end{equation*}
In scaled coordinates the differential and its inverse are uniformly bounded for \begin{math}
\left\lvert z \right\rvert < cD \end{math}. By decreasing the chart and \begin{math} c
\end{math} we make the differential uniformly close to its value at the center, which gives
injectivity in this chart.

Suppose \begin{math} X \left\lparen p_{1}, z_{1} \right\rparen = X \left\lparen p_{2}, z_{2}
\right\rparen \end{math} with \begin{math} \left\lvert z_{i} \right\rvert < cD \left\lparen
p_{i} \right\rparen \end{math}. Using the bound for \begin{math} h \end{math} and the
Lipschitz constant of \begin{math} D \end{math} we obtain
\begin{equation*}
    \left\lvert D \left\lparen p_{1} \right\rparen - D \left\lparen p_{2} \right\rparen
        \right\rvert \leq \left\lvert p_{1} - p_{2} \right\rvert \leq \left\lparen c + \sup m
        \right\rparen \bigl\lparen D \left\lparen p_{1} \right\rparen + D \left\lparen p_{2}
        \right\rparen \bigr\rparen .
\end{equation*}
Put \begin{math} \eta = c + \sup m \end{math}. Interchanging the points if necessary we have
\begin{equation*}
    1 \leq \frac{D \lparen p_{1} \rparen}{D \lparen p_{2} \rparen} \leq \frac{1 + \eta}{1 -
        \eta}, \qquad \left\lvert p_{1} - p_{2} \right\rvert \leq \frac{2 \eta}{1 - \eta} D
        \left\lparen p_{2} \right\rparen .
\end{equation*}
Choosing \begin{math} \eta \end{math} small places both points in one reference chart, where
injectivity has already been proved. Differentiating \begin{math} d \left\lparen X
\left\lparen p, z \right\rparen \right\rparen = z \end{math} first gives \begin{math} \nabla d
= n \end{math} and then, on the tangent space to the parallel surface,
\begin{equation*}
    \nabla^{2} d = - A_{h} \left\lparen I - zA_{h} \right\rparen^{-1}.
\end{equation*}

\subsection{Translation along the surface}
Transport \begin{math} p \end{math} by the flow of \begin{math} V \end{math} keeping
\begin{math} z \end{math} fixed. Its velocity is
\begin{align}
    T \left\lparen X \left\lparen p, z \right\rparen \right\rparen & = e_{9} + Y \left\lparen
        p \right\rparen + z \dot{n} \left\lparen p \right\rparen, & Y & = - a \nu +
        \left\lparen Vh \right\rparen \nu + h \nabla a, \qquad \dot{n} = Vn .
    \label{transport}
\end{align}
The last derivative acts on ambient components. Extend \begin{math} T - e_{9} \end{math} by
cutoff to zero beyond the tube, without changing it for \begin{math} \left\lvert d
\right\rvert \leq 4 \kappa D \end{math}. A dot on a scalar in space denotes the derivative
along \begin{math} T \end{math}. Then
\begin{align}
    \left\lvert Y + a \nu \right\rvert_{2, \alpha;p} & \leq C m \omega, \quad \left\lvert
        \dot{n} \right\rvert_{1, \alpha;p} \leq C \omega/D, \quad \left\lvert T - e_{9}
        \right\rvert + D \left\lvert \nabla T \right\rvert \leq C \omega, \nonumber\\
    \left\lvert n \cdot e_{9} - a \right\rvert & \leq C m \omega, \quad \left\lvert \dot{B}
        \right\rvert \leq C \omega D^{-1 - 2 s}, \quad \left\lvert \partial_{9} B \right\rvert
        \leq C \omega \langle d \rangle^{-1 - 2 s} \mathbf{1}_{\left\lbrace \left\lvert d
        \right\rvert \leq 2 \kappa D \right\rbrace} .
    \label{Tbounds}
\end{align}
Indeed \begin{math} Vf = e_{9} + Y \end{math} is tangent to the new surface. In a chart
transported by the flow we may commute the time and coordinate derivatives of \begin{math} f
\end{math}. Differentiation of \begin{math} n \cdot f_{i} = 0 \end{math} and \begin{math}
\left\lvert n \right\rvert^{2} = 1 \end{math} gives
\begin{equation*}
    \dot{n} \cdot f_{i} = - n \cdot Y_{i}, \qquad \dot{n} \cdot n = 0 .
\end{equation*}
Using \eqref{metric} and the estimate for \begin{math} Y + a \nu \end{math} we get the bounds
for \begin{math} \dot{n} \end{math} and then for \begin{math} T - e_{9} \end{math}. For the
vertical component we have \begin{math} n \cdot e_{9} = - n \cdot Y \end{math}, or
equivalently \eqref{verticalcomponent}. In particular \begin{math} n \cdot e_{9} > 0
\end{math} throughout the ball for small \begin{math} \varepsilon \end{math}. Finally
\begin{math} Td = 0 \end{math} in the tube where the layer varies. Only the cutoff contributes
to \begin{math} \dot{B} \end{math} and there \begin{math} \left\lvert TD \right\rvert \leq C
\omega \end{math}. For the last bound use \begin{math} \partial_{9} d = n \cdot e_{9}
\end{math} and \eqref{qdec}.

Write \begin{math} H_{h} \end{math} for the curvature of this surface pulled back by
\begin{math} f \end{math}. Put
\begin{equation}
    \label{tables}
    \begin{array}{c|c|c|c|c} i & b_{i} & E_{i} & L_{i} & N_{i} \\
    \hline 0 & Jh & E & D^{-1} & m D^{-1 - \alpha}\\
    1 & V \left\lparen Jh \right\rparen & \dot{E} & \omega D^{-2} & m \omega D^{-2 - \alpha}
    \end{array} \qquad M_{i} = m L_{i} .
\end{equation}
Thus \begin{math} N_{i} = M_{i} D^{-\alpha} = B_{*} L_{i} D^{-\gamma} \end{math} for each
index. The subscript on \begin{math} L_{i} \end{math} denotes a weight here. In particular
\begin{math} L_{0} = D^{-1} \end{math}. We shall use the bounds
\begin{align}
    \left\lvert b_{i} \right\rvert_{0, \alpha;p} & \leq C M_{i}, \nonumber\\
    \left\lvert H_{h} - Jh \right\rvert & \leq C m^{2} L_{0}, \qquad \left\lvert V
        \left\lparen H_{h} - Jh \right\rparen \right\rvert \leq C m^{2} L_{1} .
    \label{curv}
\end{align}
The first line follows from \eqref{comm}. For the second, fix the scale \begin{math} D = D
\left\lparen p \right\rparen \end{math} at the central point. In the scaled chart \begin{math}
D H_{h} \end{math} is a smooth function of the reference parametrization and of the values and
first two derivatives of \begin{math} h/D \end{math}. By \eqref{metric} and the first
variation computed above,
\begin{equation*}
    D \left\lvert H_{h} - Jh \right\rvert \leq C \bigl\lparen D^{-1} \left\lvert h
        \right\rvert_{2, \alpha;p} \bigr\rparen^{2} \leq C m^{2} .
\end{equation*}
In the chart transported by \begin{math} V \end{math} the reference velocity is \begin{math}
e_{9} - a \nu \end{math}. The translation \begin{math} e_{9} \end{math} drops out of all
spatial derivatives. Each derivative in time of a scaled reference coefficient costs
\begin{math} C \frac{\omega}{D} \end{math}, and for the scaled height it costs \begin{math} Cm
\frac{\omega}{D} \end{math} by \eqref{ball}. Differentiating the quadratic remainder therefore
gives
\begin{equation*}
    D \left\lvert V \left\lparen H_{h} - Jh \right\rparen \right\rvert \leq C \left\lparen
        \frac{\omega}{D} m^{2} + m \frac{m \omega}{D} \right\rparen \leq C m^{2}
        \frac{\omega}{D}.
\end{equation*}

\subsection{A comparison with the quadratic parametrization}\label{scomparison}
We need the error in the distance as well as its derivative under \eqref{transport}. A bound
on the derivative of the error will suffice for the initial estimates. For the limiting
equation on the scale of the layer it matters which second derivatives occur in this bound.

Fix a physical chart \begin{math} \mathcal{Y} \left\lparen y \right\rparen \end{math} of
\begin{math} \Gamma_{\varepsilon} \end{math}, given by projection on a tangent plane. Take an
observation point \begin{math} p = \mathcal{Y} \left\lparen y \right\rparen \end{math} in a
smaller chart and keep \begin{math} D = D \left\lparen p \right\rparen \end{math} fixed. All
derivatives in the variable \begin{math} y \end{math} in this subsection are in physical
units. For a function on this parameter domain let
\begin{equation*}
    R_{y}^{2} g \left\lparen \eta \right\rparen = g \left\lparen y + \eta \right\rparen - g
        \left\lparen y \right\rparen - D_{y} g \left\lparen y \right\rparen \eta -
        \tfrac{1}{2} D_{y}^{2} g \left\lparen y \right\rparen \left\lbrack \eta, \eta
        \right\rbrack .
\end{equation*}
Write
\begin{equation*}
    h_{0} = h \circ \mathcal{Y}, \qquad h_{1} = \left\lparen Vh \right\rparen \circ
        \mathcal{Y}, \qquad m_{0} = D^{-1} \left\lvert h \right\rvert_{2, \alpha;p}, \qquad
        m_{1} = \omega^{-1} \left\lvert Vh \right\rvert_{2, \alpha;p}.
\end{equation*}
The chart in the two norms can be enlarged by a fixed factor, using a finite covering. In
particular \begin{math} m_{0} + m_{1} \leq C m \end{math}.

Let \begin{math} p_{\tau} \left\lparen y \right\rparen \end{math} be the trajectory of
\begin{math} \mathcal{Y} \left\lparen y \right\rparen \end{math} under \begin{math} V
\end{math}. Choose an orthogonal matrix \begin{math} O_{\tau} \end{math} taking the last
coordinate vector into \begin{math} n \left\lparen p_{\tau} \left\lparen y \right\rparen
\right\rparen \end{math}, with
\begin{equation*}
    \partial_{\tau} O_{\tau} = \left\lparen \dot{n} \otimes n - n \otimes \dot{n}
        \right\rparen O_{\tau}
\end{equation*}
at the observation point. The matrix is constant in the increment variable. At each new
observation point the initial frame can be chosen afresh. Its time derivative is always
prescribed by this equation. At \begin{math} \tau = 0 \end{math} use any compatible
orthonormal tangent frame, and denote the matrix by \begin{math} O \end{math}. For
\begin{math} \xi = \left\lparen v, t \right\rparen \in \mathbb{R}^{8} \times \mathbb{R}
\end{math} define
\begin{equation}
    \label{movdist} U_{\tau} \left\lparen \xi \right\rparen = d \bigl\lparen f \left\lparen
        p_{\tau} \left\lparen y \right\rparen \right\rparen + O_{\tau} \left\lparen v, z + t
        \right\rparen \bigr\rparen - z - t, \qquad u_{0} = U_{0}, \quad u_{1} =
        \left.\partial_{\tau} U_{\tau} \right\rvert_{\tau = 0}.
\end{equation}
The coordinate \begin{math} z \end{math} is fixed in this differentiation. The signed distance
here is to the same surface for all \begin{math} \tau \end{math}. The frame and the point of
observation move.

\begin{lemma}\label{distancelemma}
Let \begin{math} \left\lvert z \right\rvert \leq 3 \kappa D, \ l = \left\lvert \xi
\right\rvert \leq cD \end{math} with the two constants sufficiently small. In the frame just
described let \begin{math} B_{0} \left\lparen z \right\rparen \end{math} be the tangential
matrix of \begin{math} - A_{h} \left\lparen I - zA_{h} \right\rparen^{-1} \end{math} and
\begin{math} B_{1} \left\lparen z \right\rparen \end{math} its derivative in the moving frame.
There exist parameter increments \begin{math} \eta_{\lambda} \end{math} and numbers
\begin{math} a_{\lambda} \end{math}, for \begin{math} 0 \leq \lambda \leq 1 \end{math}, common
to the two formulas below, such that
\begin{align}
    u_{i} \left\lparen \xi \right\rparen - \tfrac{1}{2} v^{\mathrm{t}} B_{i} \left\lparen z
        \right\rparen v & = - \int_{0}^{1} a_{\lambda} R_{y}^{2} h_{i} \left\lparen
        \eta_{\lambda} \right\rparen \,d \lambda + e_{i} \left\lparen \xi \right\rparen,
        \qquad i = 0, 1,
    \label{exactdist}\\
    \left\lvert e_{0} \left\lparen \xi \right\rparen \right\rvert & \leq C l^{3}/D^{2},
        \nonumber\\
    \left\lvert e_{1} \left\lparen \xi \right\rparen \right\rvert & \leq C \omega \left\lparen
        \left\lparen l/D \right\rparen^{3} + m_{0} \left\lparen l/D \right\rparen^{2 + \alpha}
        \right\rparen .
    \label{materialerr}
\end{align}
We have \begin{math} \left\lvert a_{\lambda} \right\rvert \leq 1, \ \left\lvert \eta_{\lambda}
\right\rvert \leq C \left\lvert v \right\rvert \end{math}. If the chart is centered at a
sequence of points with \begin{math} D \to \infty \end{math}, take the tangent frames of the
displaced surface to converge to the chart frames on bounded parameter sets. Then
\begin{equation}
    \label{footlimit} a_{\lambda} \to 1, \qquad \eta_{\lambda} \to v
\end{equation}
uniformly for \begin{math} y, z, \xi \end{math} bounded and all \begin{math} \lambda
\end{math}, provided \begin{math} m \to 0 \end{math}. In particular the coefficient in the
second error of \eqref{materialerr} involves \begin{math} m_{0} \end{math} alone.
\end{lemma}

\begin{proof}
In the moving frame write
\begin{equation*}
    G_{\tau} \left\lparen \eta \right\rparen = O_{\tau}^{\mathrm{t}} \left\lbrack f
        \left\lparen p_{\tau} \left\lparen y + \eta \right\rparen \right\rparen - f
        \left\lparen p_{\tau} \left\lparen y \right\rparen \right\rparen \right\rbrack, \qquad
        P_{\tau}^{2} \left\lparen \eta \right\rparen = D_{\eta} G_{\tau} \left\lparen 0
        \right\rparen \eta + \tfrac{1}{2} D_{\eta}^{2} G_{\tau} \left\lparen 0 \right\rparen
        \left\lbrack \eta, \eta \right\rbrack .
\end{equation*}
In this proof a dot on a parametrization means differentiation in \begin{math} \tau \end{math}
at zero. Put \begin{math} r_{\tau} = G_{\tau} - P_{\tau}^{2} \end{math}. The map \begin{math}
\tau \mapsto h \left\lparen p_{\tau} \left\lparen \cdot \right\rparen \right\rparen \end{math}
is differentiable into local \begin{math} C^{2} \end{math}. On a smaller chart,
\begin{equation*}
    D_{y}^{j} \left\lbrack h \left\lparen p_{\tau} \left\lparen y \right\rparen \right\rparen
        - h \left\lparen p_{0} \left\lparen y \right\rparen \right\rparen \right\rbrack =
        \int_{0}^{\tau} D_{y}^{j} \left\lbrack \left\lparen Vh \right\rparen \left\lparen
        p_{\sigma} \left\lparen y \right\rparen \right\rparen \right\rbrack \,d \sigma, \qquad
        0 \leq j \leq 2 .
\end{equation*}
Continuity of the integrand in the uniform norm suffices. We never differentiate the
composition in the norm of \begin{math} C^{2, \alpha} \end{math}. In particular the time
derivative commutes with taking the quadratic polynomial. We obtain
\begin{equation}
    \label{velpar} \dot{G} \left\lparen \eta \right\rparen = O^{\mathrm{t}} \bigl\lbrack Y
        \left\lparen \mathcal{Y} \left\lparen y + \eta \right\rparen \right\rparen - Y
        \left\lparen \mathcal{Y} \left\lparen y \right\rparen \right\rparen \bigr\rbrack -
        O^{\mathrm{t}} \dot{O} G_{0} \left\lparen \eta \right\rparen .
\end{equation}
The constant translation has disappeared. On a fixed fraction of the chart the matrices
\begin{math} D_{\eta} G_{\tau} \end{math} have uniform upper and lower bounds as maps onto
their images. At time zero
\begin{equation}
    \label{jetsG} \left\lVert D_{\eta}^{j} G_{0} \right\rVert_{\infty} \leq C D^{1 - j},
        \qquad \left\lVert D_{\eta}^{j} \dot{G} \right\rVert_{\infty} \leq C \omega D^{-j},
        \qquad j = 1, 2 .
\end{equation}
These estimates follow from \eqref{Tbounds} and \eqref{velpar}.

Set \begin{math} n_{*} = O^{\mathrm{t}} \nu \left\lparen p \right\rparen \end{math} and
\begin{math} b = \frac{\left\lvert \eta \right\rvert}{D} \end{math}. The following bounds keep
separate the remainders that use the full H\"older seminorm.
\begin{align}
    \left\lvert r_{0} - n_{*} R_{y}^{2} h_{0} \right\rvert & \leq C D b^{3},
    \label{jetGzero}\\
    \left\lvert r_{0} \right\rvert + \left\lvert \eta \right\rvert \, \left\lvert D_{\eta}
        r_{0} \right\rvert & \leq C D \left\lparen b^{3} + m_{0} b^{2 + \alpha} \right\rparen,
        \nonumber\\
    \left\lvert \dot{r} - n_{*} R_{y}^{2} h_{1} \right\rvert & \leq C \omega \left\lparen
        b^{3} + m_{0} b^{2 + \alpha} \right\rparen .
    \label{jetGone}
\end{align}
Write \begin{math} f \circ \mathcal{Y} = \mathcal{Y} + h_{0} \left\lparen \nu \circ
\mathcal{Y} \right\rparen \end{math}. The Taylor remainder for the first term is at most
\begin{math} CD b^{3} \end{math}. For the product we separate
\begin{equation*}
    h_{0} \left\lparen \nu \circ \mathcal{Y} \right\rparen = h_{0} \nu \left\lparen p
        \right\rparen + h_{0} \bigl\lparen \nu \circ \mathcal{Y} - \nu \left\lparen p
        \right\rparen \bigr\rparen .
\end{equation*}
The second factor in parentheses vanishes at \begin{math} y \end{math}. Its derivatives of
order \begin{math} j \end{math} are \begin{math} O \left\lparen D^{-j} \right\rparen
\end{math}. Thus in the last product it suffices to expand \begin{math} h_{0} \end{math} to
first order with error bounded by \begin{math} Cm_{0} D b^{2} \end{math}. Keeping the terms up
to degree two, the new remainder is at most \begin{math} Cm_{0} D b^{3} \end{math}. This
proves \eqref{jetGzero}. For its differentiated version we use
\begin{equation*}
    \left\lvert D h_{0} \left\lparen y + \eta \right\rparen - D h_{0} \left\lparen y
        \right\rparen - D^{2} h_{0} \left\lparen y \right\rparen \eta \right\rvert \leq C
        m_{0} b^{1 + \alpha}.
\end{equation*}
For the time derivative we use \eqref{velpar} and
\begin{equation*}
    Y \circ \mathcal{Y} = - \left\lparen a \nu \right\rparen \circ \mathcal{Y} + h_{1}
        \left\lparen \nu \circ \mathcal{Y} \right\rparen + h_{0} \left\lparen \nabla a
        \right\rparen \circ \mathcal{Y} .
\end{equation*}
The first term has a smooth remainder bounded by \begin{math} C \omega b^{3} \end{math}. For
the second we make the same decomposition as for \begin{math} h_{0} \end{math}, obtaining
\begin{equation*}
    \left\lvert R_{y}^{2} \bigl\lbrack h_{1} \left\lparen \nu \circ \mathcal{Y} \right\rparen
        \bigr\rbrack \left\lparen \eta \right\rparen - \nu \left\lparen p \right\rparen
        R_{y}^{2} h_{1} \left\lparen \eta \right\rparen \right\rvert \leq C \omega m_{1} b^{3}
        .
\end{equation*}
All scaled derivatives of \begin{math} \nabla a \end{math} are bounded by \begin{math} C
\frac{\omega}{D} \end{math}. Hence
\begin{equation*}
    \left\lvert R_{y}^{2} \bigl\lbrack h_{0} \left\lparen \nabla a \right\rparen \circ
        \mathcal{Y} \bigr\rbrack \left\lparen \eta \right\rparen \right\rvert \leq C \omega
        m_{0} b^{2 + \alpha}, \qquad \left\lvert O^{\mathrm{t}} \dot{O} r_{0} \right\rvert
        \leq C \frac{\omega}{D} \left\lvert r_{0} \right\rvert .
\end{equation*}
Together these inequalities give \eqref{jetGone}. In particular the factor \begin{math} m_{1}
\end{math} occurs in the error with the full cubic power of \begin{math} b \end{math}.

To compare the two signed distances, keep the point \begin{math} \left\lparen v, z + t
\right\rparen \end{math} fixed in the moving frame and vary the parametrization. For
\begin{math} 0 \leq \lambda \leq 1 \end{math} write
\begin{equation*}
    G_{\tau, \lambda} = P_{\tau}^{2} + \lambda r_{\tau}, \qquad \left\lparen v, z + t
        \right\rparen = G_{\tau, \lambda} \left\lparen \eta_{\tau, \lambda} \right\rparen +
        s_{\tau, \lambda} n_{\tau, \lambda} \left\lparen \eta_{\tau, \lambda} \right\rparen .
\end{equation*}
The normal \begin{math} n_{\tau, \lambda} \end{math} in this frame equals \begin{math} e_{9}
\end{math} at \begin{math} \eta = 0 \end{math}. There the derivatives through order two are
the same for all \begin{math} \lambda \end{math}. In particular the matrices
\begin{equation*}
    \left\lbrack D_{\eta} G_{\tau, \lambda} \left\lparen 0 \right\rparen, e_{9} \right\rbrack
\end{equation*}
have uniformly bounded inverses. The matrix at \begin{math} \left\lparen \eta, s \right\rparen
\end{math} differs from the one at zero by
\begin{equation*}
    \left\lbrack D_{\eta} G_{\tau, \lambda} \left\lparen \eta \right\rparen - D_{\eta}
        G_{\tau, \lambda} \left\lparen 0 \right\rparen + s D_{\eta} n_{\tau, \lambda}
        \left\lparen \eta \right\rparen, \ n_{\tau, \lambda} \left\lparen \eta \right\rparen -
        e_{9} \right\rbrack .
\end{equation*}
By \eqref{jetsG} this difference is bounded by \begin{math} C \left\lparen \left\lvert \eta
\right\rvert + \left\lvert s \right\rvert \right\rparen /D \end{math}. We may therefore use
one smaller tube for every \begin{math} \lambda \in \left\lbrack 0, 1 \right\rbrack \end{math}
and for all \begin{math} \tau \end{math} sufficiently close to zero. At \begin{math} \tau = 0
\end{math} we write \begin{math} \eta_{\lambda}, s_{\lambda} \end{math} for the parameters and
\begin{math} N_{\lambda} \end{math} for the normal at the footpoint. The point \begin{math}
\left\lparen 0, z + t \right\rparen \end{math} has normal coordinates \begin{math}
\left\lparen 0, z + t \right\rparen \end{math} for every \begin{math} \lambda \end{math}.
Comparing it with \begin{math} \left\lparen v, z + t \right\rparen \end{math} and using the
inverse bound we get
\begin{equation*}
    \left\lvert \eta_{\lambda} \right\rvert + \left\lvert s_{\lambda} - z - t \right\rvert
        \leq C \left\lvert v \right\rvert .
\end{equation*}

Differentiation in \begin{math} \lambda \end{math} and scalar product with the normal give the
exact identity
\begin{equation}
    \label{dotu} s_{\tau, 1} - s_{\tau, 0} = - \int_{0}^{1} n_{\tau, \lambda} \left\lparen
        \eta_{\tau, \lambda} \right\rparen \cdot r_{\tau} \left\lparen \eta_{\tau, \lambda}
        \right\rparen \,d \lambda .
\end{equation}
In fact \begin{math} D_{\eta} G_{\tau, \lambda} \partial_{\lambda} \eta_{\tau, \lambda}
\end{math} is tangent, and the total derivative of the unit normal is orthogonal to the normal
itself. Thus, even at \begin{math} s_{\tau, \lambda} = 0 \end{math}, the only two terms left
after taking the scalar product are
\begin{equation*}
    \partial_{\lambda} s_{\tau, \lambda} + n_{\tau, \lambda} \left\lparen \eta_{\tau, \lambda}
        \right\rparen \cdot r_{\tau} \left\lparen \eta_{\tau, \lambda} \right\rparen = 0 .
\end{equation*}

In the time derivative of \eqref{dotu} we have to keep the derivative of the footpoint. Put
\begin{math} b = \frac{\left\lvert \eta_{\lambda} \right\rvert}{D} \end{math}. The normal at
\begin{math} \eta = 0 \end{math} is fixed in the moving frame. This gives a factor
\begin{math} b \end{math} in both estimates
\begin{equation}
    \label{movingfoot} \left\lvert \dot{\eta}_{\lambda} \right\rvert + \left\lvert
        \dot{s}_{\lambda} \right\rvert \leq C \omega \left\lvert \eta_{\lambda} \right\rvert
        /D, \qquad \left\lvert \dot{N}_{\lambda} \right\rvert \leq C \omega \left\lvert
        \eta_{\lambda} \right\rvert /D^{2} .
\end{equation}
To verify this, abbreviate the interpolated parametrization and its normal by \begin{math} G,
n \end{math}, at time zero. Use partial time derivatives on the right in
\begin{equation*}
    \left\lbrack D_{\eta} G + s_{\lambda} D_{\eta} n, \ n \right\rbrack
        \binom{\dot{\eta}_{\lambda}}{\dot{s}_{\lambda}} = - \partial_{\tau} G - s_{\lambda}
        \partial_{\tau} n .
\end{equation*}
Both partial time derivatives vanish at \begin{math} \eta = 0 \end{math}. Since the normal is
a smooth function of \begin{math} D_{\eta} G \end{math}, \eqref{jetsG} gives
\begin{equation*}
    \left\lvert D_{\eta} \partial_{\tau} G \right\rvert \leq C \omega/D, \qquad \left\lvert
        D_{\eta} \partial_{\tau} n \right\rvert \leq C \omega/D^{2} .
\end{equation*}
At \begin{math} \eta_{\lambda} \end{math} the right hand side of the matrix equation is thus
bounded by \begin{math} C \omega b \left\lparen 1 + \frac{\left\lvert s_{\lambda}
\right\rvert}{D} \right\rparen \end{math}. Using the inverse bound and \begin{math}
\left\lvert s_{\lambda} \right\rvert \leq CD \end{math} gives the first estimate in
\eqref{movingfoot}. For the second we use
\begin{equation*}
    \dot{N}_{\lambda} = \partial_{\tau} n + D_{\eta} n\,\dot{\eta}_{\lambda}, \qquad
        \left\lvert D_{\eta} n \right\rvert \leq C/D .
\end{equation*}
Differentiating \eqref{dotu} now gives
\begin{align}
    \partial_{\tau} \left\lparen s_{\tau, 1} - s_{\tau, 0} \right\rparen |_{0} = -
        \int_{0}^{1} \Bigl\lbrack & N_{\lambda} \cdot \dot{r} \left\lparen \eta_{\lambda}
        \right\rparen + N_{\lambda} \cdot D_{\eta} r_{0} \left\lparen \eta_{\lambda}
        \right\rparen \dot{\eta}_{\lambda} + \dot{N}_{\lambda} \cdot r_{0} \left\lparen
        \eta_{\lambda} \right\rparen \Bigr\rbrack \,d \lambda .
    \label{intdiff}
\end{align}
The last two terms in brackets are bounded by
\begin{equation*}
    C \frac{\omega}{D} \left\lparen \left\lvert \eta_{\lambda} \right\rvert \, \left\lvert
        D_{\eta} r_{0} \right\rvert + b \left\lvert r_{0} \right\rvert \right\rparen \leq C
        \omega \left\lparen b^{3} + m_{0} b^{2 + \alpha} \right\rparen .
\end{equation*}
For the first term use \eqref{jetGone}. In particular the contribution from the product of
\begin{math} R_{y}^{2} h_{1} \end{math} and the change of the reference normal is at most
\begin{math} C \omega m_{1} b^{3 + \alpha} \end{math}. It is covered by the cubic bound even
if \begin{math} \frac{m_{1}}{m} \end{math} does not tend to zero.

We still need the distance \begin{math} s_{\tau, 0} \end{math} to the quadratic surface.
Consider the polynomial \begin{math} \eta \mapsto D^{-1} P_{\tau}^{2} \left\lparen D \eta
\right\rparen \end{math}. Its coefficients are bounded and their time derivatives are
\begin{math} O \left\lparen \frac{\omega}{D} \right\rparen \end{math}. The inverse
differential estimate shows that the normal coordinates depend smoothly on these coefficients
and the observation point, with uniform bounds on the smaller tube. Returning to physical
variables we get
\begin{equation*}
    \left\lvert \nabla^{3} s_{\tau, 0} \right\rvert \leq C D^{-2}, \qquad \left\lvert
        \nabla^{3} \partial_{\tau} s_{\tau, 0} \right\rvert \leq C \omega D^{-3}.
\end{equation*}
At \begin{math} \left\lparen 0, z \right\rparen \end{math} both surfaces give the same
distance, gradient and Hessian, since their parametrizations agree through order two at every
time. In the moving frame these quantities are
\begin{equation*}
    z, \qquad e_{9}, \qquad \begin{pmatrix} - A_{h} \left\lparen I - zA_{h} \right\rparen^{-1}
        & 0 \\
    0 & 0 \end{pmatrix}.
\end{equation*}
In particular the first terms of the expansions of the polynomial surface distance and its
time derivative are
\begin{align*}
    s_{0, 0} & = z + t + \tfrac{1}{2} v^{\mathrm{t}} B_{0} \left\lparen z \right\rparen v + O
        \left\lparen l^{3}/D^{2} \right\rparen, \\
    \left.\partial_{\tau} s_{\tau, 0} \right\rvert_{\tau = 0} & = \tfrac{1}{2} v^{\mathrm{t}}
        B_{1} \left\lparen z \right\rparen v + O \left\lparen \omega l^{3}/D^{3} \right\rparen
        .
\end{align*}
Adding the differences in \eqref{dotu} and \eqref{intdiff} proves
\eqref{exactdist}--\eqref{materialerr} with \begin{math} a_{\lambda} = N_{\lambda} \cdot n_{*}
\end{math}. On bounded physical balls the interpolated maps converge in \begin{math} C^{1}
\end{math} to \begin{math} \eta \mapsto \left\lparen \eta, 0 \right\rparen \end{math} in the
chosen frames, uniformly in \begin{math} \lambda \end{math}. Choose, for example, the tangent
frame obtained by orthonormalizing the derivatives of \begin{math} f \circ \mathcal{Y}
\end{math}. If \begin{math} \left\lvert y \right\rvert + \left\lvert z \right\rvert +
\left\lvert \xi \right\rvert \leq L \end{math} then
\begin{equation*}
    \left\lvert \eta_{\lambda} - v \right\rvert \leq C_{L} \left\lparen m + D^{-1}
        \right\rparen \left\lvert v \right\rvert, \qquad \left\lvert 1 - a_{\lambda}
        \right\rvert \leq C_{L} \left\lparen m + D^{-1} \right\rparen^{2} .
\end{equation*}
Indeed the tangent block of \begin{math} D_{\eta} G_{0, \lambda} \left\lparen 0 \right\rparen
\end{math} differs from the identity by \begin{math} O_{L} \left\lparen m + D^{-1}
\right\rparen \end{math}. Taylor expansion of the tangential component of the normal
coordinate identity gives
\begin{equation*}
    \left\lvert v - \eta_{\lambda} \right\rvert \leq C_{L} \left\lparen m + D^{-1}
        \right\rparen \left\lvert \eta_{\lambda} \right\rvert + C_{L} D^{-1} \bigl\lparen
        \left\lvert \eta_{\lambda} \right\rvert^{2} + \left\lvert s_{\lambda} \right\rvert \,
        \left\lvert \eta_{\lambda} \right\rvert \bigr\rparen .
\end{equation*}
Use \begin{math} \left\lvert s_{\lambda} \right\rvert \leq C_{L} \end{math} and \begin{math}
\left\lvert \eta_{\lambda} \right\rvert \leq C \left\lvert v \right\rvert \end{math} for the
first bound. For the other, since \begin{math} \left\lvert n - \nu \right\rvert \leq Cm
\end{math} at the center,
\begin{equation*}
    2 \left\lparen 1 - a_{\lambda} \right\rparen = \left\lvert N_{\lambda} - n_{*}
        \right\rvert^{2} \leq C \left\lparen m + \frac{\left\lvert \eta_{\lambda}
        \right\rvert}{D} \right\rparen^{2}.
\end{equation*}
For any other converging choice of frames we add the angular discrepancy to the first
estimate. This proves \eqref{footlimit}.
\end{proof}

\subsection{A consequence for differences of the heights}
Let us spell out a consequence of Lemma~\ref{distancelemma} which will be useful in the limit
on the scale of the layer. The integral form of Taylor's formula reads
\begin{equation}
    \label{integralremainder} R_{y}^{2} h_{i} \left\lparen \eta \right\rparen = \int_{0}^{1}
        \left\lparen 1 - \theta \right\rparen \bigl\lparen D^{2} h_{i} \left\lparen y + \theta
        \eta \right\rparen - D^{2} h_{i} \left\lparen y \right\rparen \bigr\rparen
        \left\lbrack \eta, \eta \right\rbrack \,d \theta .
\end{equation}
All the derivatives on the right are taken in physical coordinates. Thus on replacing
\begin{math} \eta \end{math} by \begin{math} v \end{math} in this expression the cost is
bounded by
\begin{equation*}
    C \left\lbrack D^{2} h_{i} \right\rbrack_{\alpha} \left\lparen \left\lvert \eta
        \right\rvert + \left\lvert v \right\rvert \right\rparen^{1 + \alpha} \left\lvert \eta
        - v \right\rvert .
\end{equation*}
Indeed the derivative with respect to the increment in \begin{math} R_{y}^{2} h_{i} \end{math}
is the remainder of order one for the gradient. This observation allows the change of
footpoint even though the second derivatives of the height are only H\"older continuous. In
view of \eqref{ball} and \eqref{tables},
\begin{equation*}
    \left\lbrack D^{2} h_{0} \right\rbrack_{\alpha} \leq C m D^{-1 - \alpha} = C N_{0}, \qquad
        \left\lbrack D^{2} h_{1} \right\rbrack_{\alpha} \leq C m \omega D^{-2 - \alpha} = C
        N_{1} .
\end{equation*}
At bounded \begin{math} y, z, \xi \end{math} and after division by \begin{math} N_{i}
\end{math}, replacing the integral in \eqref{exactdist} by \begin{math} R_{y}^{2} h_{i}
\left\lparen v \right\rparen \end{math} therefore costs \begin{math} o \left\lparen 1
\right\rparen \left\lvert v \right\rvert^{2 + \alpha} \end{math} as \begin{math} m + D^{-1}
\to 0 \end{math}. The individual Hessians divided by \begin{math} N_{i} \end{math} need not
stay bounded. It is the subtraction in \eqref{integralremainder} which permits this estimate.

For comparison, the smooth errors in \eqref{materialerr} divided by \begin{math} N_{i}
\end{math} are at most \begin{math} C B_{*}^{-1} D^{\gamma - 1} l^{3} \end{math} for both
indices. The remaining term for the derivative is bounded by
\begin{equation*}
    \frac{\omega m_{0} \lparen l/D \rparen^{2 + \alpha}}{N_{1}} = \frac{m_{0}}{m} l^{2 +
        \alpha}.
\end{equation*}
Consequently we must first prove that \begin{math} \frac{m_{0}}{m} \end{math} tends to zero in
the contradiction argument for the height. An estimate here involving \begin{math}
\frac{m_{1}}{m} \end{math} would leave the argument for the derivative incomplete. The use of
the same interpolation of footpoints in the two identities of the lemma is one way of avoiding
this loss.

\subsection{Integration of the error}
\begin{proposition}\label{err}
For \begin{math} \left\lvert z \right\rvert \leq \kappa D/2 \end{math} we have
\begin{equation}
    \label{Eest} \left\lvert E_{i} \left\lparen X \left\lparen p, z \right\rparen
        \right\rparen - Q \left\lparen z \right\rparen b_{i} \left\lparen p \right\rparen
        \right\rvert \leq C N_{i} \qquad \left\lparen i = 0, 1 \right\rparen .
\end{equation}
Outside the strip \begin{math} \left\lvert E_{i} \right\rvert \leq C L_{i} D^{-\gamma}
\end{math}. At index zero the more precise estimate inside the strip is
\begin{equation}
    \label{ordinaryE} \left\lvert E \left\lparen X \left\lparen p, z \right\rparen
        \right\rparen - Q \left\lparen z \right\rparen Jh \left\lparen p \right\rparen
        \right\rvert \leq \frac{C}{D} \left\lparen D^{-\gamma} + m_{0} D^{-\alpha} + m_{0}^{2}
        \right\rparen .
\end{equation}
Here \begin{math} m_{0} \end{math} is the ordinary height norm on a slightly enlarged chart,
as in Section~\ref{scomparison}. It follows in particular that the error on the unperturbed
graph is \begin{math} O \left\lparen D^{-2 s} \right\rparen \end{math}.
\end{proposition}

\begin{proof}
We first bound the far integrals. For a ball of radius \begin{math} l \geq cD \left\lparen X
\right\rparen \end{math} centered at \begin{math} X \end{math},
\begin{equation}
    \label{farint} \int_{B_{l} \lparen X \rparen} \left\lvert \nabla B \right\rvert \leq C_{c}
        l^{8}, \qquad \int_{B_{l} \lparen X \rparen} \left\lvert \partial_{9} B \right\rvert
        \leq C_{c} \omega \left\lparen X \right\rparen l^{8} .
\end{equation}
Decompose the ball into dyadic shells \begin{math} D \left\lparen Y \right\rparen \asymp b
\end{math} with \begin{math} \varepsilon^{-1} \lesssim b \lesssim_{c} l \end{math}. In such a
shell the horizontal diameter is \begin{math} O \left\lparen b \right\rparen \end{math}. In
each vertical interval of length \begin{math} b \end{math} a bounded number of charts suffices
by packing. We thus need at most \begin{math} C_{c} \left\lparen 1 + \frac{l}{b} \right\rparen
\end{math} charts of radius comparable with \begin{math} b \end{math}. By \eqref{qdec}, the
normal integral of the gradient in one chart is bounded, and for \begin{math} \partial_{9} B
\end{math} we gain the factor \begin{math} \left\lparen \varepsilon b \right\rparen^{-2}
\end{math} by \eqref{Tbounds}. The contributions of the shell are therefore bounded by
\begin{equation*}
    C_{c} l b^{7}, \qquad C_{c} l b^{7} \left\lparen \varepsilon b \right\rparen^{-2},
\end{equation*}
respectively. On summing, the second bound gives
\begin{equation*}
    C_{c} \varepsilon^{-2} l \sum_{b \lesssim_{c} l} b^{5} \leq C_{c} \varepsilon^{-2} l^{6}
        \leq C_{c} \omega \left\lparen X \right\rparen l^{8}
\end{equation*}
since \begin{math} D \left\lparen X \right\rparen \leq \frac{l}{c} \end{math}. The sum for the
full gradient is at most \begin{math} C_{c} l^{8} \end{math}.

We use the planar layer as a comparison in the ball of radius \begin{math} cD \end{math}. Take
\begin{math} c < \frac{\kappa}{32} \end{math} and decrease the tube width if necessary. For
\begin{math} x = X \left\lparen p, z \right\rparen \end{math} with \begin{math} \left\lvert z
\right\rvert \leq \kappa D/2 \end{math} we have
\begin{equation*}
    \left\lvert d \left\lparen x + \xi \right\rparen \right\rvert \leq \left\lvert z
        \right\rvert + \left\lvert \xi \right\rvert, \qquad D \left\lparen x + \xi
        \right\rparen \geq D \left\lparen p \right\rparen - \left\lvert h \left\lparen p
        \right\rparen \right\rvert - \left\lvert z \right\rvert - \left\lvert \xi \right\rvert
        .
\end{equation*}
Thus \begin{math} \left\lvert d \left\lparen x + \xi \right\rparen \right\rvert < \kappa D
\left\lparen x + \xi \right\rparen \end{math} throughout the comparison ball, including the
supports of the interior annular cutoffs. In the frame of \eqref{movdist} write \begin{math}
\xi = \left\lparen v, t \right\rparen \end{math}. At \begin{math} x \end{math} the function
\begin{equation*}
    Y \longmapsto w \bigl\lparen \left\lparen Y - f \left\lparen p \right\rparen \right\rparen
        \cdot n \left\lparen p \right\rparen \bigr\rparen
\end{equation*}
agrees with \begin{math} B \end{math} to first order. It solves the equation in the whole
space, so subtraction cancels the reaction at \begin{math} x \end{math}. Doing this at
\begin{math} p_{\tau} \left\lparen y \right\rparen \end{math} and differentiating at
\begin{math} \tau = 0 \end{math} gives the respective numerators
\begin{equation}
    \label{integrands} w \left\lparen z + t \right\rparen - w \left\lparen z + t + u_{0}
        \left\lparen \xi \right\rparen \right\rparen, \qquad - q \left\lparen z + t + u_{0}
        \left\lparen \xi \right\rparen \right\rparen u_{1} \left\lparen \xi \right\rparen
\end{equation}
for \begin{math} E \end{math} and \begin{math} \dot{E} \end{math} in \begin{math} \left\lvert
\xi \right\rvert < cD \end{math}, both with kernel \begin{math} c_{9, s} \left\lvert \xi
\right\rvert^{-9 - 2 s} \end{math}. To differentiate we center the frame at the moving
footpoint and rotate it with the skew matrix
\begin{equation*}
    K = \dot{n} \otimes n - n \otimes \dot{n}, \qquad Kn = \dot{n} .
\end{equation*}
On \begin{math} \left\lvert \xi \right\rvert \geq cD \end{math} the size of the first integral
is at most \begin{math} CD^{-2 s} \end{math} by boundedness of the profiles. In the rotated
coordinates the tangent layer is fixed. The velocity of the argument of \begin{math} B
\end{math} is \begin{math} e_{9} + Y \left\lparen p \right\rparen + K O \left\lparen v, z + t
\right\rparen \end{math}. On a shell of radius \begin{math} l \geq cD \end{math},
\begin{equation*}
    \left\lvert Y \left\lparen p \right\rparen \right\rvert + \left\lvert K O \left\lparen v,
        z + t \right\rparen \right\rvert \leq C \omega \left\lparen 1 + l/D \right\rparen .
\end{equation*}
For the \begin{math} e_{9} \end{math} term we use the second bound of \eqref{farint}, for the
other terms the first one. This bounds the differentiated integral on the shell by
\begin{equation*}
    C \omega \left\lparen 1 + l/D \right\rparen l^{-1 - 2 s}.
\end{equation*}
After summing in \begin{math} l \end{math} we find
\begin{equation*}
    C \omega D^{-1 - 2 s} \sum_{j \geq 0} \left\lparen 2^{-j \lparen 1 + 2 s \rparen} + 2^{-2
        sj} \right\rparen \leq C \omega D^{-1 - 2 s}.
\end{equation*}
The estimates hold throughout a small time interval and justify differentiation.

The estimates used in the inner ball, for \begin{math} l = \left\lvert \xi \right\rvert \leq
cD \end{math}, are
\begin{align}
    \left\lvert u_{i} \right\rvert & \leq C L_{i} l^{2}, \nonumber\\
    \left\lvert u_{i} - \tfrac{1}{2} v^{\mathrm{t}} B_{i} \left\lparen z \right\rparen v
        \right\rvert & \leq C L_{i} l^{2} \left\lparen l/D + m \left\lparen l/D
        \right\rparen^{\alpha} \right\rparen,
    \label{tay}\\
    \left\lvert \operatorname{tr} B_{i} \left\lparen z \right\rparen + V^{i} H_{h}
        \right\rvert & \leq C L_{i} \left\lvert z \right\rvert /D .\nonumber
\end{align}
Indeed \eqref{exactdist} and \eqref{materialerr} give the second bound by the H\"older
estimates on \begin{math} D_{y}^{2} h_{i} \end{math}. For \begin{math} i = 0 \end{math} the
coefficient of \begin{math} \left\lparen \frac{l}{D} \right\rparen^{\alpha} \end{math} can be
taken to be \begin{math} m_{0} \end{math} alone. In the moving frame \eqref{jetsG} gives
\begin{math} \left\lvert A_{h} \right\rvert \leq \frac{C}{D} \end{math} and \begin{math}
\left\lvert \dot{A}_{h} \right\rvert \leq C \frac{\omega}{D^{2}} \end{math}. For the trace use
\begin{equation*}
    A_{h} \left\lparen I - zA_{h} \right\rparen^{-1} - A_{h} = z A_{h}^{2} \left\lparen I -
        zA_{h} \right\rparen^{-1}.
\end{equation*}
The right hand side is bounded by \begin{math} C \left\lvert z \right\rvert /D^{2} \end{math}
and its derivative at fixed \begin{math} z \end{math} by \begin{math} C \omega \left\lvert z
\right\rvert /D^{3} \end{math}. This proves \eqref{tay}. In particular the integrals in
\eqref{integrands} converge absolutely at zero, with the same bounds during a small time
interval.

Consider a shell of radius \begin{math} 1 \leq l \leq cD \end{math}. The change of variable in
the last coordinate which we use here is
\begin{equation*}
    t \longmapsto z + t + \lambda u_{0} \left\lparen v, t \right\rparen, \qquad 1 + \lambda
        \partial_{t} u_{0} \left\lparen v, t \right\rparen \geq 1 - C l/D \geq \frac{1}{2},
        \quad 0 \leq \lambda \leq 1.
\end{equation*}
Indeed the gradient of the distance varies by at most \begin{math} C \frac{l}{D} \end{math} in
the ball of radius \begin{math} 2 l \end{math}. Since \begin{math} \int q = 2 \end{math}, the
integral of the translated profile derivative in \begin{math} t \end{math} is at most four.
The tangential radius is at most \begin{math} 2 l \end{math}. Thus \eqref{tay} bounds either
shell integral by
\begin{equation*}
    C L_{i} l^{2} l^{8} l^{-9 - 2 s} = C L_{i} l^{-\gamma}.
\end{equation*}
The same bound holds for the quadratic integral with \begin{math} q \left\lparen z + t
\right\rparen \end{math}. First replace \begin{math} u_{i} \end{math} by the quadratic form,
keeping the intermediate profile derivative. The cost on this shell is
\begin{equation}
    \label{dyads} C L_{i} l^{-\gamma} \bigl\lparen l/D + m \left\lparen l/D
        \right\rparen^{\alpha} \bigr\rparen .
\end{equation}
In the quadratic term make the change \begin{math} t^{\prime} = t + \lambda u_{0} \end{math},
with \begin{math} \lambda = 1 \end{math} for \begin{math} i = 1 \end{math}. The quadratic form
in \begin{math} v \end{math} is unchanged. Let \begin{math} K_{l} \end{math} denote the kernel
times a smooth cutoff on the shell, using a dyadic partition with slightly enlarged supports
in the comparison ball. We have
\begin{align*}
    \left\lvert t^{\prime} - t \right\rvert & \leq C l^{2}/D, \qquad \left\lvert
        \frac{dt}{dt^{\prime}} - 1 \right\rvert \leq C l/D, \\
    \left\lvert K_{l} \left\lparen v, t \right\rparen - K_{l} \left\lparen v, t^{\prime}
        \right\rparen \right\rvert & \leq C l^{-10 - 2 s} \left\lvert t - t^{\prime}
        \right\rvert \leq C \left\lparen l/D \right\rparen l^{-9 - 2 s}.
\end{align*}
Thus the cost of using \begin{math} q \left\lparen z + t \right\rparen \end{math} in the
quadratic integral is at most the first term of \eqref{dyads}. For \begin{math} l < 1
\end{math} we use boundedness of \begin{math} q, q^{\prime} \end{math} and replace
\begin{math} l^{-\gamma} \end{math} by the summable factor \begin{math} l^{2 - 2 s}
\end{math}.

On adding the shells and the tail of the quadratic integral the smooth error is bounded by
\begin{math} C L_{i} D^{-\gamma} \end{math}. The error containing the H\"older seminorm is
bounded by \begin{math} C N_{i} \end{math} since \begin{math} \alpha < \gamma \end{math}.
Angular integration gives \begin{math} - Q \left\lparen z \right\rparen \operatorname{tr}B_{i}
\left\lparen z \right\rparen \end{math} for the quadratic term. By integrating first in the
tangential variables in \eqref{coef} we find
\begin{equation*}
    Q \left\lparen z \right\rparen = C_{s} \int_{\mathbb{R}} q \left\lparen z + t
        \right\rparen \left\lvert t \right\rvert^{-\gamma}\,dt \leq C \langle z
        \rangle^{-\gamma}.
\end{equation*}
Consequently \eqref{tay} gives, for \begin{math} \left\lvert z \right\rvert \leq \kappa D/2
\end{math},
\begin{equation*}
    Q \left\lparen z \right\rparen \left\lvert \operatorname{tr}B_{i} \left\lparen z
        \right\rparen + V^{i} H_{h} \right\rvert \leq C L_{i} \frac{\left\lvert z
        \right\rvert}{D} \langle z \rangle^{-\gamma} \leq C L_{i} D^{-\gamma}.
\end{equation*}
Finally by \eqref{curv} the cost of substituting \begin{math} Jh \end{math} for \begin{math}
H_{h} \end{math} is bounded by
\begin{equation*}
    C m^{2} L_{i} = C mD^{\alpha} N_{i} \leq C B_{*} \varepsilon^{\delta - \alpha} N_{i} .
\end{equation*}

At index zero we use \begin{math} m_{0} \end{math} in \eqref{tay} and in the quadratic bound
for \begin{math} H_{h} - Jh \end{math}. To obtain \eqref{ordinaryE}, the two sums on annuli
with \begin{math} 1 \leq 2^{k} \leq cD \end{math} are
\begin{equation*}
    D^{-1} \sum_{k} 2^{k \lparen 1 - \gamma \rparen} \leq C D^{-\gamma}, \qquad m_{0}
        D^{-\alpha} \sum_{k} 2^{k \lparen \alpha - \gamma \rparen} \leq C m_{0} D^{-\alpha}.
\end{equation*}
These bounds are multiplied by \begin{math} L_{0} \end{math}. All contributions from outside
the comparison chart were estimated by the first term alone.

Finally take \begin{math} \left\lvert d \right\rvert \geq \kappa D/2 \end{math}. On a small
ball of radius \begin{math} cD \end{math} the profile differs from a constant by \begin{math}
O \left\lparen D^{-2 s} \right\rparen \end{math} with its first two unit derivatives bounded
by \begin{math} C D^{-1 - 2 s} \end{math}. Take first \begin{math} \left\lvert d \right\rvert
\leq 3 \kappa D \end{math} and use the same moving frame. On the small ball the layer is a
smooth function \begin{math} b \left\lparen d, D \right\rparen \end{math} of the two arguments
in \eqref{layer}, where \begin{math} \left\lvert d \right\rvert \asymp D \end{math} and the
sign is fixed. With \begin{math} X_{\xi} = x + O \xi \end{math} and \begin{math} Z_{\xi} =
e_{9} + Y \left\lparen p \right\rparen + K O \left\lparen v, z + t \right\rparen \end{math},
its derivative in this calculation is
\begin{equation*}
    b_{d} \left\lparen d \left\lparen X_{\xi} \right\rparen, D \left\lparen X_{\xi}
        \right\rparen \right\rparen u_{1} \left\lparen \xi \right\rparen + b_{D} \left\lparen
        d \left\lparen X_{\xi} \right\rparen, D \left\lparen X_{\xi} \right\rparen
        \right\rparen \nabla D \left\lparen X_{\xi} \right\rparen \cdot Z_{\xi} .
\end{equation*}
The first term vanishes at zero and is bounded in absolute value by \begin{math} C D^{-1 - 2
s} \omega \frac{l^{2}}{D^{2}} \end{math} by \eqref{tay}. The second term and two unit spatial
derivatives of it are bounded by \begin{math} C \omega D^{-1 - 2 s} \end{math}. In fact the
horizontal part of \begin{math} Z_{\xi} \end{math} is of size \begin{math} O \left\lparen
\omega \right\rparen \end{math}, its derivative is \begin{math} O \left\lparen
\frac{\omega}{D} \right\rparen \end{math}, and the derivatives of \begin{math} b_{D}
\end{math} of orders zero through two satisfy the bound \begin{math} C D^{-1 - 2 s} \end{math}
by \eqref{qdec}. Subtract the value at zero and use symmetric differences below radius one for
the second term. Above radius one both terms may be estimated directly. Farther away the
profile is locally constant and one can translate with constant velocity \begin{math} T
\left\lparen x \right\rparen \end{math}. In both cases \eqref{farint} controls the outside
integrals as before. This gives \begin{math} C L_{i} D^{-\gamma} \end{math}, including the
reaction.
\end{proof}

This proves Proposition~\ref{stepone}. In this calculation the shift of the profile is of
order \begin{math} \frac{l^{2}}{D} \end{math}. It need not be small, even for \begin{math} l
\ll D \end{math}. By changing the normal variable we estimated instead the relative variation
of the kernel, of order \begin{math} \frac{l}{D} \end{math}. On the other hand subtracting the
curvature at the center gave the factor \begin{math} D^{-\alpha} \end{math} in \begin{math}
N_{i} = M_{i} D^{-\alpha} \end{math}. Both gains will be used in passing to the limit. More
precisely, for \begin{math} 1 \leq \ell < d_{0} \leq cD \end{math} we have
\begin{align}
    \sum_{l} L_{i} l^{-\gamma} \frac{l}{D} & \leq C L_{i} D^{-1} d_{0}^{1 - \gamma},
        \nonumber\\
    \sum_{l} L_{i} l^{-\gamma} m \left\lparen l/D \right\rparen^{\alpha} & \leq C N_{i}
        \ell^{\alpha - \gamma}.
    \label{splitpowers}
\end{align}
The sums are over dyadic radii. The first is controlled by its largest radius, the second by
its smallest. This will allow us to separate the physical and macroscopic contributions to the
orthogonality condition.

\section{First the outer equation, then the inner equation}\label{solve}
The height remains fixed in this section. We shall construct the map \begin{math} h \mapsto
\Phi \left\lparen h \right\rparen \end{math} of Proposition~\ref{steptwo}, including an
estimate on its derivative along the surface. We begin with the operator which is present in
both equations.

\subsection{The equation with constant potential}

Put
\begin{equation*}
    H_{0} = \left\lparen - \Delta \right\rparen^{s} + 2, \qquad G = H_{0}^{-1}, \qquad W = 3
        \left\lparen 1 - B^{2} \right\rparen, \qquad N \left\lparen u \right\rparen = 3 Bu^{2}
        + u^{3} .
\end{equation*}
The same letter \begin{math} G \end{math} denotes the convolution kernel. For any of the
weights \begin{math} w_{0} = 1, M_{i}, N_{i} \end{math} write \begin{math} \left\lVert v
\right\rVert_{w_{0}} = \sup \frac{\left\lvert v \right\rvert}{w_{0}} \end{math}. Up to
constants depending on \begin{math} \varepsilon \end{math} these are powers \begin{math}
D^{-b} \end{math}, \begin{math} 0 \leq b < 5 \end{math}. For \begin{math} l \geq 1 \end{math}
we have
\begin{equation}
    \label{tailbound} \int_{\left\lvert \xi \right\rvert > l} \left\lvert \xi \right\rvert^{-9
        - 2 s} w_{0} \left\lparen x + \xi \right\rparen \,d \xi \leq C l^{-2 s} w_{0}
        \left\lparen x \right\rparen .
\end{equation}
Use comparability up to \begin{math} D \left\lparen x \right\rparen /2 \end{math}. On larger
annuli of radius \begin{math} b_{1} \end{math} integrate the horizontal power in eight
variables first, which bounds its integral on the annulus by \begin{math} C b_{1}^{9 - b}
\end{math} for the weight \begin{math} D^{-b} \end{math}. This argument works for each power
\begin{math} b < 8 \end{math} used below.

For \begin{math} j = 0, 1, 2 \end{math},
\begin{equation}
    \label{kernel} \left\lvert \nabla^{j} G \left\lparen \xi \right\rparen \right\rvert \leq C
    \begin{cases} \left\lvert \xi \right\rvert^{-9 + 2 s - j} & \left\lvert \xi \right\rvert
        \leq 1, \\
    \left\lvert \xi \right\rvert^{-9 - 2 s - j} & \left\lvert \xi \right\rvert \geq 1 .
    \end{cases}
\end{equation}
To see this subtract from \begin{math} \left\lparen 2 + \left\lvert \zeta \right\rvert^{2 s}
\right\rparen^{-1} \end{math} one half times a smooth low frequency cutoff. On frequency
annuli of radius \begin{math} l \end{math} every fixed scaled derivative of the remaining
symbol is bounded by \begin{math} C \min \left\lparen l^{2 s}, l^{-2 s} \right\rparen
\end{math}. Integration by parts gives a bound \begin{math} C_{k} l^{9 + j} \min \left\lparen
l^{2 s}, l^{-2 s} \right\rparen \left\lparen 1 + l \left\lvert \xi \right\rvert
\right\rparen^{-k} \end{math}. Sum over dyadic radii. For the one-dimensional kernel
\begin{math} G^{\lparen 1 \rparen} \end{math} the same summation gives the bounds
\begin{align*}
    \left\lvert G^{\lparen 1 \rparen} \left\lparen t \right\rparen \right\rvert \leq C, \qquad
        \left\lvert \left\lparen G^{\lparen 1 \rparen} \right\rparen ' \left\lparen t
        \right\rparen \right\rvert & \leq C \left\lvert t \right\rvert^{2 s - 2} & &
        \left\lparen 0 < \left\lvert t \right\rvert \leq 1 \right\rparen, \\
    \left\lvert \left\lparen G^{\lparen 1 \rparen} \right\rparen^{\lparen j \rparen}
        \left\lparen t \right\rparen \right\rvert & \leq C \left\lvert t \right\rvert^{-1 - 2
        s - j} & & \left\lparen \left\lvert t \right\rvert \geq 1, \ j = 0, 1 \right\rparen .
\end{align*}
In particular the kernel has a finite value at zero in dimension one, since \begin{math} 2 s >
1 \end{math}. Both \begin{math} G \end{math} and \begin{math} \nabla G \end{math} act
boundedly in the weighted norms by \eqref{tailbound}. The convolution formula for bounded
solutions follows by testing and Fourier inversion, since the only bounded homogeneous
solution of the constant mass equation is zero. This last assertion also follows by
translating to an approximate maximum, using interior compactness and applying the maximum
principle.

\subsection{The exterior solution}
Use \begin{math} \eta = \chi \left\lparen d/L \right\rparen \end{math} with \begin{math} L > 2
\end{math} large and fixed. We cut the sources, keeping the full tails of the two solutions.
Write \begin{math} \Phi = \phi + \phi_{\mathrm{out}} \end{math}, with \begin{math} \phi
\end{math} the inner correction. For given \begin{math} \phi \end{math} solve first
\begin{equation}
    \label{outer} \bigl\lparen H_{0} - \left\lparen 1 - \eta \right\rparen W \bigr\rparen
        \phi_{\mathrm{out}} = \left\lparen 1 - \eta \right\rparen \left\lparen - E + W \phi -
        N \left\lparen \phi + \phi_{\mathrm{out}} \right\rparen \right\rparen .
\end{equation}
The lift vanishes on the support of \begin{math} 1 - \eta \end{math}. Since \begin{math}
\left\lVert \left\lparen 1 - \eta \right\rparen W \right\rVert_{\infty} \leq C L^{-2 s}
\end{math}, the inverse on the left is given by the Neumann series after applying \begin{math}
G \end{math}. The quadratic term is a contraction in a small ball. More explicitly, on
\begin{math} \left\lVert \phi \right\rVert_{M_{0}} \leq K \end{math} for fixed \begin{math} K
\end{math},
\begin{align}
    \left\lVert \phi_{\mathrm{out}} \left\lparen \phi \right\rparen \right\rVert_{M_{0}} &
        \leq C \left\lparen 1 + L^{-2 s} K \right\rparen, \nonumber\\
    \left\lVert \phi_{\mathrm{out}} \left\lparen \phi_{1} \right\rparen - \phi_{\mathrm{out}}
        \left\lparen \phi_{2} \right\rparen \right\rVert_{M_{0}} & \leq C \left\lparen L^{-2
        s} + C_{K} B_{*} \varepsilon^{1 + \delta} \right\rparen \left\lVert \phi_{1} -
        \phi_{2} \right\rVert_{M_{0}}.
    \label{outest}
\end{align}
To prove this let \begin{math} G_{\mathrm{out}} \end{math} denote the inverse of \begin{math}
H_{0} - \left\lparen 1 - \eta \right\rparen W \end{math}. The only small coefficient we need
to construct this inverse is the part of \begin{math} W \end{math} left outside the strip. For
any one of the weights we have
\begin{equation*}
    G_{\mathrm{out}} = \sum_{j = 0}^{\infty} \bigl\lparen G \left\lparen 1 - \eta
        \right\rparen W \bigr\rparen^{j} G, \qquad \left\lVert G_{\mathrm{out}} g
        \right\rVert_{w_{0}} \leq 2 \left\lVert G \right\rVert_{w_{0} \to w_{0}} \left\lVert g
        \right\rVert_{w_{0}}
\end{equation*}
once \begin{math} \left\lVert G \right\rVert_{w_{0} \to w_{0}} \left\lVert \left\lparen 1 -
\eta \right\rparen W \right\rVert_{\infty} \leq \frac{1}{2} \end{math}. The equation for the
outer function \begin{math} \theta \end{math} becomes
\begin{equation*}
    \theta = \mathcal{A}_{\phi} \left\lparen \theta \right\rparen : = G_{\mathrm{out}}
        \bigl\lbrack \left\lparen 1 - \eta \right\rparen \left\lparen - E + W \phi - N
        \left\lparen \phi + \theta \right\rparen \right\rparen \bigr\rbrack .
\end{equation*}
Put \begin{math} \mu = \sup M_{0} = B_{*} \varepsilon^{1 + \delta} \end{math}. For
\begin{math} \left\lVert \theta \right\rVert_{M_{0}} \leq K^{\prime} \end{math} and
\begin{math} \left\lparen K + K^{\prime} \right\rparen \mu \leq 1 \end{math},
\begin{align*}
    \left\lVert \mathcal{A}_{\phi} \left\lparen \theta \right\rparen \right\rVert_{M_{0}} &
        \leq C_{0} \left\lbrace 1 + L^{-2 s} K + \mu \left\lparen K + K^{\prime}
        \right\rparen^{2} \right\rbrace, \\
    \left\lVert \mathcal{A}_{\phi} \left\lparen \theta \right\rparen - \mathcal{A}_{\phi}
        \left\lparen \tilde{\theta} \right\rparen \right\rVert_{M_{0}} & \leq C_{0} \mu
        \left\lparen K + K^{\prime} \right\rparen \left\lVert \theta - \tilde{\theta}
        \right\rVert_{M_{0}}.
\end{align*}
Here we used \begin{math} \left\lvert B \right\rvert \leq 1 \end{math} and
\begin{equation*}
    N \left\lparen u \right\rparen - N \left\lparen v \right\rparen = \left\lparen u - v
        \right\rparen \bigl\lbrack 3 B \left\lparen u + v \right\rparen + u^{2} + uv + v^{2}
        \bigr\rbrack .
\end{equation*}
Choose \begin{math} L \end{math} large, fix \begin{math} K \end{math} and take \begin{math}
K^{\prime} = 2 C_{0} \left\lparen 1 + L^{-2 s} K \right\rparen \end{math}. For \begin{math}
\varepsilon \end{math} sufficiently small we have
\begin{equation*}
    C_{0} \mu \left\lparen K + K^{\prime} \right\rparen^{2} \leq K^{\prime}/2, \qquad C_{0}
        \mu \left\lparen K + K^{\prime} \right\rparen \leq 1/2.
\end{equation*}
The map is then a contraction of the closed ball of radius \begin{math} K^{\prime} \end{math}
into itself. Write \begin{math} \theta_{i} = \phi_{\mathrm{out}} \left\lparen \phi_{i}
\right\rparen \end{math}. Subtracting the two fixed point equations we find
\begin{align*}
    \theta_{1} - \theta_{2} & = \mathcal{A}_{\phi_{1}} \left\lparen \theta_{1} \right\rparen -
        \mathcal{A}_{\phi_{1}} \left\lparen \theta_{2} \right\rparen \\
    & \quad + \mathcal{A}_{\phi_{1}} \left\lparen \theta_{2} \right\rparen -
        \mathcal{A}_{\phi_{2}} \left\lparen \theta_{2} \right\rparen .
\end{align*}
The first difference has norm at most \begin{math} \left\lVert \theta_{1} - \theta_{2}
\right\rVert_{M_{0}}/2 \end{math}. The second is bounded in the same norm by
\begin{equation*}
    C \bigl\lparen L^{-2 s} + \mu \left\lparen K + K^{\prime} \right\rparen \bigr\rparen
        \left\lVert \phi_{1} - \phi_{2} \right\rVert_{M_{0}}.
\end{equation*}
Absorbing the first difference gives \eqref{outest}. In particular the part of the outer
solution that varies with \begin{math} \phi \end{math} satisfies
\begin{equation*}
    \left\lVert \phi_{\mathrm{out}} \left\lparen \phi \right\rparen - \phi_{\mathrm{out}}
        \left\lparen 0 \right\rparen \right\rVert_{M_{0}} \leq C \left\lparen L^{-2 s} + C_{K}
        \mu \right\rparen \left\lVert \phi \right\rVert_{M_{0}}.
\end{equation*}
We shall use this estimate in the inner problem, keeping \begin{math} \phi_{\mathrm{out}}
\left\lparen 0 \right\rparen \end{math} in the inhomogeneous term.

\subsection{Substitution and projection}
We now insert \begin{math} \phi_{\mathrm{out}} \left\lparen \phi \right\rparen \end{math} into
the equation in the strip. For the moment let \begin{math} \phi = G*g \end{math} with
\begin{math} g \end{math} bounded and continuous, as will be the case at the fixed point. Then
\begin{math} H_{0} \phi = g \end{math} in distributions. We use its continuous representative
in the normal integrals, so we need no pointwise principal value for a trial correction. By
\eqref{outer},
\begin{align*}
    \mathcal{R} \left\lparen \phi \right\rparen & = \mathcal{S} \left\lparen B + \phi +
        \phi_{\mathrm{out}} \left\lparen \phi \right\rparen \right\rparen \\
    & = H_{0} \phi - \eta \bigl\lbrack W \left\lparen \phi + \phi_{\mathrm{out}} \left\lparen
        \phi \right\rparen \right\rparen - E - N \left\lparen \phi + \phi_{\mathrm{out}}
        \left\lparen \phi \right\rparen \right\rparen \bigr\rbrack .
\end{align*}
Take \begin{math} \zeta \end{math} smooth, equal to one on \begin{math} \left\lbrack - 1, 1
\right\rbrack \end{math} and zero outside \begin{math} \left\lparen - 2, 2 \right\rparen
\end{math}. Define
\begin{equation*}
    P_{q} r \left\lparen p \right\rparen = \int \zeta \left\lparen z \right\rparen q
        \left\lparen z \right\rparen r \left\lparen X \left\lparen p, z \right\rparen
        \right\rparen \,dz .
\end{equation*}
Since \begin{math} \zeta = 1 \end{math} on the support of \begin{math} \psi \end{math}, we
have
\begin{equation*}
    P_{q} \left\lparen I b \right\rparen \left\lparen p \right\rparen = b \left\lparen p
        \right\rparen \int_{\mathbb{R}} \zeta \left\lparen z \right\rparen q \left\lparen z
        \right\rparen \psi \left\lparen z \right\rparen \,dz = b \left\lparen p \right\rparen
        .
\end{equation*}
Thus the equation projected off the lifted functions is
\begin{equation*}
    \left\lparen 1 - I P_{q} \right\rparen \mathcal{R} \left\lparen \phi \right\rparen = 0 .
\end{equation*}
This equation leaves one scalar function on the surface. For fixed \begin{math} h \end{math}
impose the phase
\begin{equation*}
    P \left\lparen \phi + \phi_{\mathrm{out}} \left\lparen \phi \right\rparen \right\rparen +
        P_{q} \mathcal{R} \left\lparen \phi \right\rparen = A_{s} Jh .
\end{equation*}
Indeed the first equation says that \begin{math} \mathcal{R} \left\lparen \phi \right\rparen
\end{math} is the lift of its \begin{math} q \end{math}-moment. Substituting the second
equation we get
\begin{equation*}
    \mathcal{R} \left\lparen \phi \right\rparen = I \bigl\lbrack A_{s} Jh - P \left\lparen
        \phi + \phi_{\mathrm{out}} \left\lparen \phi \right\rparen \right\rparen \bigr\rbrack
        .
\end{equation*}
Conversely applying \begin{math} P_{q} \end{math} recovers the phase, and applying
\begin{math} 1 - I P_{q} \end{math} recovers the projected equation. The condition left for
the height is
\begin{equation*}
    P_{q} \mathcal{R} \left\lparen \phi \right\rparen = 0 .
\end{equation*}
In deriving it we have already substituted the outer solution. Collecting the terms linear in
\begin{math} \phi \end{math} on the left we arrive at
\begin{equation}
    \label{inner} \left\lparen H_{0} - \eta W + \Pi \right\rparen \phi = - \eta \bigl\lparen E
        + N \left\lparen \phi + \phi_{\mathrm{out}} \left\lparen \phi \right\rparen
        \right\rparen \bigr\rparen + I A_{s} Jh + \left\lparen \eta W - \Pi \right\rparen
        \phi_{\mathrm{out}} \left\lparen \phi \right\rparen .
\end{equation}
Adding \eqref{outer} to \eqref{inner} gives \eqref{proj}. The cutoffs act only on the sources.
Thus
\begin{equation*}
    \operatorname{supp} \left\lparen H_{0} \phi \right\rparen \subset \left\lbrace \left\lvert
        d \right\rvert \leq 2 L \right\rbrace
\end{equation*}
while \begin{math} \phi \end{math} has a tail in all of space. No commutator with a cutoff
occurs in this addition.

Let us emphasize the distinction between the two moments. The splitting of a residual is
\begin{equation*}
    r = I \ell + r^{\perp}, \qquad \ell = P_{q} r, \qquad P_{q} r^{\perp} = 0 .
\end{equation*}
On the other hand the term \begin{math} \Pi \end{math} in the inner operator contributes
\begin{math} \left\lvert \int \psi v \right\rvert^{2} \end{math} to the quadratic form on a
flat fiber and controls the translation of the layer. Its normalization in \eqref{PI} is fixed
by the phase. Normalizing it to be idempotent would also change the coefficient in that
equation.

\subsection{The inverse in the inner problem}

\begin{lemma}\label{innerinverse}
For large \begin{math} L \end{math} and sufficiently small \begin{math} \varepsilon
\end{math}, the operator \begin{math} H_{0} - \eta W + \Pi \end{math} has an inverse on
bounded data in each of the above weighted spaces, with
\begin{equation}
    \label{innerestimate} \left\lVert \left\lparen H_{0} - \eta W + \Pi \right\rparen^{-1} g
        \right\rVert_{w_{0}} \leq C \left\lVert g \right\rVert_{w_{0}}.
\end{equation}
The constant is uniform, also for \begin{math} \eta = 1 \end{math}.
\end{lemma}

\begin{proof}
First use \begin{math} P_{J} \end{math} given by \eqref{PI} with the volume factor
\begin{math} \det \left\lparen I - zA_{h} \right\rparen \end{math} in the integral. Then
\begin{math} I = P_{J}^{*} \end{math} for surface measure on the moved surface. The difference
between \begin{math} IP_{J} \end{math} and \begin{math} \Pi \end{math} is of norm \begin{math}
O \left\lparen \varepsilon \right\rparen \end{math} on each space, and will be absorbed at the
end. Write \begin{math} \Pi_{J} = IP_{J} \end{math}.

Indeed, using \begin{math} dS_{h} \end{math} on the moved surface, the volume formula is
\begin{equation*}
    dX = j \left\lparen p, z \right\rparen \,dS_{h}\,dz, \qquad j \left\lparen p, z
        \right\rparen = \det \left\lparen I - zA_{h} \left\lparen p \right\rparen
        \right\rparen .
\end{equation*}
For \begin{math} \left\lvert z \right\rvert \leq 1 \end{math} we have \begin{math} \left\lvert
j - 1 \right\rvert \leq \frac{C}{D \lparen p \rparen} \end{math}. The weights at any two
points on the same such segment are comparable. It follows that
\begin{equation*}
    \left\lvert \left\lparen P_{J} - P \right\rparen v \left\lparen p \right\rparen
        \right\rvert \leq C D \left\lparen p \right\rparen^{-1} w_{0} \left\lparen p
        \right\rparen \left\lVert v \right\rVert_{w_{0}}, \qquad \int_{\mathbb{R}^{9}} v
        \Pi_{J} v\,dX = \int_{\Gamma_{\varepsilon, h}} \left\lvert P_{J} v
        \right\rvert^{2}\,dS_{h}.
\end{equation*}
This is the only point in the proof where the Jacobian has to be inserted in the moment. For
the final equation, integration with \begin{math} dz \end{math} alone will permit us to
differentiate the moment without differentiating the area element.

\medskip\noindent\emph{The form estimate.}

We first prove a uniform positive lower bound for the quadratic forms. We use the usual
integral form of the fractional Sobolev norm, as in \cite{DNPV}. The flat operator in
\begin{math} \left\lparen y, z \right\rparen \in \mathbb{R}^{8} \times \mathbb{R} \end{math}
is
\begin{equation}
    \label{flatoperator} A_{0} v = \left\lparen - \Delta \right\rparen^{s} v + \left\lparen 3
        w^{2} - 1 \right\rparen v + \psi \left\lparen z \right\rparen \int_{\mathbb{R}} \psi
        \left\lparen t \right\rparen v \left\lparen y, t \right\rparen \,dt .
\end{equation}
We start in dimension one. Recall that \begin{math} q = w^{\prime} > 0 \end{math} satisfies
\begin{equation*}
    L_{\mathrm{n}} q = 0, \qquad L_{\mathrm{n}} = \left\lparen - \partial_{zz}
        \right\rparen^{s} + 3 w^{2} - 1 .
\end{equation*}
Take \begin{math} a \end{math} smooth of compact support. Subtracting the equation for
\begin{math} q \end{math} tested against \begin{math} \frac{a^{2}}{q} \end{math} from the form
at \begin{math} a \end{math}, we obtain
\begin{equation*}
    \langle L_{\mathrm{n}} a, a \rangle = \frac{c_{1, s}}{2} \iint \frac{q \lparen z \rparen q
        \lparen t \rparen}{\left\lvert z - t \right\rvert^{1 + 2 s}} \left\lparen \frac{a
        \lparen z \rparen}{q \lparen z \rparen} - \frac{a \lparen t \rparen}{q \lparen t
        \rparen} \right\rparen^{2}\,dz\,dt .
\end{equation*}
It follows by density and Fatou's lemma that the form is nonnegative and can vanish only on
multiples of \begin{math} q \end{math}. We claim that for some \begin{math} c > 0 \end{math},
\begin{equation*}
    \langle L_{\mathrm{n}} a, a \rangle + \left\lvert \int_{\mathbb{R}} \psi a
        \right\rvert^{2} \geq c \left\lVert a \right\rVert_{L^{2} \lparen \mathbb{R}
        \rparen}^{2} .
\end{equation*}
Indeed, if its left hand side went to zero along a sequence \begin{math} a_{j} \end{math} of
unit \begin{math} L^{2} \end{math} norm, this sequence would be bounded in \begin{math} H^{s}
\end{math}. Any weak limit would be a multiple of \begin{math} q \end{math} with zero moment
and hence zero, since \begin{math} \int \psi q = 1 \end{math}. Now \begin{math} w^{2} - 1
\end{math} tends to zero at both ends. By local compactness,
\begin{equation*}
    \int_{\mathbb{R}} 3 \left\lparen w^{2} - 1 \right\rparen a_{j}^{2} = o \left\lparen 1
        \right\rparen, \qquad \langle L_{\mathrm{n}} a_{j}, a_{j} \rangle = \left\lVert
        \left\lparen - \partial_{zz} \right\rparen^{s/2} a_{j} \right\rVert_{2}^{2} + 2 + o
        \left\lparen 1 \right\rparen ,
\end{equation*}
which is impossible. Integrate the one-dimensional estimate in \begin{math} y \end{math} and
use \begin{math} \left\lvert \left\lparen \xi, \tau \right\rparen \right\rvert^{2 s} \geq
\left\lvert \tau \right\rvert^{2 s} \end{math} in Fourier variables. We find
\begin{equation*}
    \langle A_{0} v, v \rangle \geq c \left\lVert v \right\rVert_{L^{2} \lparen \mathbb{R}^{9}
        \rparen}^{2} .
\end{equation*}

Fix a radius \begin{math} \ell > 2 \end{math} and let \begin{math} c_{0} = \frac{1}{2} \min
\left\lparen c, 2 \right\rparen \end{math}. We next show that for all sufficiently small
\begin{math} \varepsilon \end{math},
\begin{equation*}
    \langle \left\lparen H_{0} - W + \Pi_{J} \right\rparen v, v \rangle \geq c_{0} \left\lVert
        v \right\rVert_{2}^{2} \qquad\text{if }\operatorname{supp}v \subset B_{\ell}
        \left\lparen X_{0} \right\rparen,
\end{equation*}
uniformly in \begin{math} X_{0} \end{math}. Otherwise translate the centers of a sequence of
such balls to the origin and take functions of unit \begin{math} L^{2} \end{math} norm
violating the inequality. They are bounded in \begin{math} H^{s} \end{math} and hence, up to a
subsequence, converge strongly in \begin{math} L^{2} \end{math}.

If the distance of the center to the surface goes to infinity, \begin{math} W \end{math} tends
uniformly to zero in the ball by \eqref{layer}. The mass term alone then gives a lower bound
\begin{math} 2 - o \left\lparen 1 \right\rparen \end{math}. In the other case we may center at
the nearest point of the surface and rotate the normal to \begin{math} e_{9} \end{math}. On
bounded sets the signed distances converge to \begin{math} z \end{math} in \begin{math} C^{2}
\end{math} and the layers converge to \begin{math} w \left\lparen z \right\rparen \end{math}.
Here we also have
\begin{equation*}
    \int_{\Gamma_{\varepsilon_{j}, h_{j}}} \left\lvert P_{J, j} v_{j}
        \right\rvert^{2}\,dS_{h_{j}} \longrightarrow \int_{\mathbb{R}^{8}} \left\lvert
        \int_{\mathbb{R}} \psi \left\lparen z \right\rparen v \left\lparen y, z \right\rparen
        \,dz \right\rvert^{2} dy,
\end{equation*}
where \begin{math} v \end{math} is the strong limit. To see this, first replace \begin{math}
v_{j} \end{math} by a fixed smooth function of compact support and parametrize each surface
over its tangent plane. The result follows for \begin{math} v_{j} \end{math} by approximation,
since the fiber formula bounds the moment operators uniformly on \begin{math} L^{2}
\end{math}. Lower semicontinuity of the fractional energy now gives the flat lower bound
\begin{math} c \end{math}.

To remove the restriction on the support of \begin{math} v \end{math} take a partition
\begin{math} \sum_{i} \chi_{i}^{2} = 1 \end{math} subordinate to balls of radius \begin{math}
\ell \end{math}, with bounded overlap and \begin{math} \left\lvert \nabla \chi_{i}
\right\rvert \leq \frac{C}{\ell} \end{math}. For real \begin{math} v \end{math} the
localization error is given by the identity
\begin{align*}
    \sum_{j} \left\lvert \chi_{j} \left\lparen x \right\rparen v \left\lparen x \right\rparen
        - \chi_{j} \left\lparen y \right\rparen v \left\lparen y \right\rparen
        \right\rvert^{2} - \left\lvert v \left\lparen x \right\rparen - v \left\lparen y
        \right\rparen \right\rvert^{2} = v \left\lparen x \right\rparen v \left\lparen y
        \right\rparen \sum_{j} \left\lvert \chi_{j} \left\lparen x \right\rparen - \chi_{j}
        \left\lparen y \right\rparen \right\rvert^{2} .
\end{align*}
Since the sum on the right is bounded by \begin{math} C \min \left\lparen 1, \frac{\left\lvert
x - y \right\rvert^{2}}{\ell^{2}} \right\rparen \end{math} and \begin{math} 2 \left\lvert v
\left\lparen x \right\rparen v \left\lparen y \right\rparen \right\rvert \leq v \left\lparen x
\right\rparen^{2} + v \left\lparen y \right\rparen^{2} \end{math}, the error in the energy is
bounded by
\begin{equation*}
    C \left\lVert v \right\rVert_{2}^{2} \int_{\mathbb{R}^{9}} \frac{\min \left\lparen 1,
        \left\lvert h \right\rvert^{2}/\ell^{2} \right\rparen}{\left\lvert h \right\rvert^{9 +
        2 s}}\,dh \leq C \ell^{-2 s} \left\lVert v \right\rVert_{2}^{2}.
\end{equation*}
Indeed the radial integral, apart from the area of the unit sphere, is
\begin{equation*}
    \ell^{-2} \int_{0}^{\ell} r^{1 - 2 s}\,dr + \int_{\ell}^{\infty} r^{-1 - 2 s}\,dr =
        \left\lparen \frac{1}{2 - 2 s} + \frac{1}{2 s} \right\rparen \ell^{-2 s}.
\end{equation*}
For the moment we have \begin{math} x = X \left\lparen p, z \right\rparen \end{math},
\begin{math} y = X \left\lparen p, t \right\rparen \end{math} with \begin{math} \left\lvert z
\right\rvert, \left\lvert t \right\rvert \leq 1 \end{math}. In particular \begin{math}
\left\lvert x - y \right\rvert \leq 2 \end{math} and
\begin{equation*}
    1 - \sum_{i} \chi_{i} \left\lparen x \right\rparen \chi_{i} \left\lparen y \right\rparen =
        \frac{1}{2} \sum_{i} \left\lvert \chi_{i} \left\lparen x \right\rparen - \chi_{i}
        \left\lparen y \right\rparen \right\rvert^{2} \leq C \ell^{-2}.
\end{equation*}
Cauchy--Schwarz on the fibers gives an error bounded by \begin{math} C \ell^{-2} \left\lVert v
\right\rVert_{2}^{2} \end{math}. We choose \begin{math} \ell \end{math} so large that
\begin{math} C \left\lparen \ell^{-2 s} + \ell^{-2} \right\rparen < c_{0}/2 \end{math} and
then take \begin{math} \varepsilon \end{math} small for this fixed \begin{math} \ell
\end{math}. Summing the estimates for \begin{math} \chi_{i} v \end{math} gives
\begin{equation*}
    \langle \left\lparen H_{0} - \eta W + \Pi_{J} \right\rparen v, v \rangle \geq \langle
        \left\lparen H_{0} - W + \Pi_{J} \right\rparen v, v \rangle \geq \frac{c_{0}}{2}
        \left\lVert v \right\rVert_{2}^{2},
\end{equation*}
since \begin{math} 0 \leq \eta \leq 1 \end{math} and \begin{math} W \geq 0 \end{math}. This
choice of \begin{math} \ell \end{math} is independent of the strip width \begin{math} L
\end{math}. Boundedness of the lower order terms now gives coercivity in \begin{math} H^{s}
\end{math}.

\medskip\noindent\emph{From the energy space to bounded functions.}

For bounded compactly supported data we now have a unique energy solution. It is bounded. In
fact \begin{math} \Pi_{J} \end{math} acts boundedly on every \begin{math} L^{p}, \ 2 \leq p
\leq \infty \end{math} by the fiber formula. In \begin{math} v = G* \left\lparen g + \eta Wv -
\Pi_{J} v \right\rparen \end{math} use Young's inequality successively, starting with
\begin{math} p = 2 \end{math}. The kernel estimate in \eqref{kernel} gives \begin{math} G \in
L^{a}, \ 1 \leq a < \frac{9}{9 - 2 s} \end{math}, so a fixed positive decrease of \begin{math}
\frac{1}{p} \end{math} smaller than \begin{math} \frac{2 s}{9} \end{math} is available until
the final step to \begin{math} L^{\infty} \end{math}.

We next prove uniqueness among bounded solutions of the limiting homogeneous equation. More
generally, suppose \begin{math} v \end{math} is bounded and
\begin{equation*}
    \left\lparen - \Delta \right\rparen^{s} v + 2 v - 3 \eta \left\lparen 1 - w^{2}
        \right\rparen v + \psi P_{0} v = 0, \qquad 0 \leq \eta \leq 1,
\end{equation*}
with a smooth cutoff, where \begin{math} P_{0} v \left\lparen y \right\rparen = \int \psi
\left\lparen z \right\rparen v \left\lparen y, z \right\rparen \,dz \end{math}. We shall
recover the form estimate by multiplying \begin{math} v \end{math} by a slowly varying weight.
With \begin{math} L \end{math} large let
\begin{equation*}
    \varpi \left\lparen x \right\rparen = \left\lparen 1 + \left\lvert x
        \right\rvert^{2}/L^{2} \right\rparen^{-b/4}, \qquad 9 < b < 9 + 2 s .
\end{equation*}
We claim that
\begin{equation}
    \label{weightbound} \int \frac{\left\lvert \varpi \lparen x \rparen - \varpi \lparen y
        \rparen \right\rvert^{2}}{\left\lvert x - y \right\rvert^{9 + 2 s}}\,dy \leq C L^{-2
        s} \varpi \left\lparen x \right\rparen^{2} .
\end{equation}
By scaling we can take \begin{math} L = 1 \end{math}. Put \begin{math} r = 1 + \left\lvert x
\right\rvert \end{math}. In \begin{math} \left\lvert x - y \right\rvert \leq \frac{r}{2}
\end{math} we have \begin{math} \left\lvert \varpi \left\lparen x \right\rparen - \varpi
\left\lparen y \right\rparen \right\rvert \leq C \varpi \left\lparen x \right\rparen
\frac{\left\lvert x - y \right\rvert}{r} \end{math}. The integral over this ball is bounded by
\begin{equation*}
    C \varpi \left\lparen x \right\rparen^{2} r^{-2} \int_{0}^{r/2} t^{1 - 2 s}\,dt \leq C
        \varpi \left\lparen x \right\rparen^{2} r^{-2 s}.
\end{equation*}
The complementary integral is bounded by
\begin{equation*}
    C \varpi \left\lparen x \right\rparen^{2} r^{-2 s} + C r^{-9 - 2 s} \int_{\mathbb{R}^{9}}
        \varpi \left\lparen y \right\rparen^{2}\,dy \leq C \varpi \left\lparen x
        \right\rparen^{2} .
\end{equation*}
Here we use both inequalities on \begin{math} b \end{math}.

We compare the form at \begin{math} \varpi v \end{math} with the equation tested against
\begin{math} \varpi^{2} v \end{math}. For the fractional part the difference is given by
\begin{align*}
    & \left\lparen \varpi \left\lparen x \right\rparen v \left\lparen x \right\rparen - \varpi
        \left\lparen y \right\rparen v \left\lparen y \right\rparen \right\rparen^{2} \\
    & \quad - \left\lparen v \left\lparen x \right\rparen - v \left\lparen y \right\rparen
        \right\rparen \left\lparen \varpi \left\lparen x \right\rparen^{2} v \left\lparen x
        \right\rparen - \varpi \left\lparen y \right\rparen^{2} v \left\lparen y \right\rparen
        \right\rparen \\
    & = v \left\lparen x \right\rparen v \left\lparen y \right\rparen \left\lparen \varpi
        \left\lparen x \right\rparen - \varpi \left\lparen y \right\rparen \right\rparen^{2} .
\end{align*}
Use \begin{math} 2 \left\lvert v \left\lparen x \right\rparen v \left\lparen y \right\rparen
\right\rvert \leq v \left\lparen x \right\rparen^{2} + v \left\lparen y \right\rparen^{2}
\end{math} and \eqref{weightbound}. The integrated difference is bounded by \begin{math} C
L^{-2 s} \left\lVert \varpi v \right\rVert_{2}^{2} \end{math}. For the moment term
symmetrization in \begin{math} z, t \end{math} gives the same squared difference of the
weights with factor \begin{math} - \psi \left\lparen z \right\rparen \psi \left\lparen t
\right\rparen /2 \end{math} times the two values of \begin{math} v \end{math}. Both points are
on the same fiber at distance at most two. Since \begin{math} \left\lvert \nabla \log \varpi
\right\rvert \leq \frac{C}{L} \end{math}, the resulting error is at most \begin{math} C L^{-2}
\left\lVert \varpi v \right\rVert_{2}^{2} \end{math}.

Let us justify the test. Boundedness of \begin{math} v \end{math} and \begin{math} \nabla G
\in L^{1} \end{math} give \begin{math} \left\lVert \nabla v \right\rVert_{\infty} < \infty
\end{math} by the mass resolvent formula. Thus \begin{math} \varpi v \in H^{1} \end{math} and
we may approximate \begin{math} \varpi^{2} v \end{math} in \begin{math} W^{1, 1} \end{math} by
smooth functions of compact support. For a test difference \begin{math} a \end{math} the
contribution of increments smaller than one is bounded by
\begin{equation*}
    C \left\lVert \nabla v \right\rVert_{\infty} \left\lVert \nabla a \right\rVert_{L^{1}}
        \int_{0}^{1} r^{1 - 2 s}\,dr.
\end{equation*}
For larger increments we have the bound \begin{math} C \left\lVert v \right\rVert_{\infty}
\left\lVert a \right\rVert_{L^{1}} \end{math}. These estimates justify passage to the limit.
The form bound now yields
\begin{equation*}
    c \left\lVert \varpi v \right\rVert_{2}^{2} \leq C \left\lparen L^{-2 s} + L^{-2}
        \right\rparen \left\lVert \varpi v \right\rVert_{2}^{2} .
\end{equation*}
Taking \begin{math} L \end{math} large gives \begin{math} v = 0 \end{math}, with no sign
condition on \begin{math} v \end{math}. In dimension one the proof is identical with
\begin{math} 1 < b < 1 + 2 s \end{math}.

\medskip\noindent\emph{The estimate with weights.}

First replace \begin{math} w_{0} \end{math} by \begin{math} \widetilde{w} = w_{0} + \tau
\end{math}, \begin{math} \tau > 0 \end{math}. This makes the quotient of a bounded solution by
the weight bounded, and \eqref{tailbound} holds with the same constant. Suppose the estimate
is false. For a sequence \begin{math} \varepsilon_{j} \to 0 \end{math} we can normalize the
solutions and choose \begin{math} X_{j} \end{math} so that
\begin{equation*}
    \sup_{X} \frac{\left\lvert v_{j} \lparen X \rparen \right\rvert}{\widetilde{w}_{j} \lparen
        X \rparen} = 1, \qquad \frac{\left\lvert v_{j} \lparen X_{j} \rparen
        \right\rvert}{\widetilde{w}_{j} \lparen X_{j} \rparen} \geq \frac{1}{2}, \qquad
        \left\lVert g_{j} \right\rVert_{w_{0, j}} \longrightarrow 0 .
\end{equation*}
Set
\begin{equation*}
    \widetilde{v}_{j} \left\lparen \xi \right\rparen = \frac{v_{j} \lparen X_{j} + \xi
        \rparen}{\widetilde{w}_{j} \lparen X_{j} \rparen}, \qquad \widetilde{g}_{j}
        \left\lparen \xi \right\rparen = \frac{g_{j} \lparen X_{j} + \xi
        \rparen}{\widetilde{w}_{j} \lparen X_{j} \rparen} .
\end{equation*}
For every fixed \begin{math} l \end{math},
\begin{equation*}
    \sup_{\left\lvert \xi \right\rvert \leq l} \left\lvert \frac{\widetilde{w}_{j} \lparen
        X_{j} + \xi \rparen}{\widetilde{w}_{j} \lparen X_{j} \rparen} - 1 \right\rvert
        \longrightarrow 0,
\end{equation*}
since \begin{math} D \left\lparen X_{j} \right\rparen \geq \varepsilon_{j}^{-1} \end{math} and
\begin{math} D \end{math} is Lipschitz. The moment term involves points at distance at most
two and is locally bounded in this normalization. For \begin{math} l \geq 1 \end{math} the
tail satisfies
\begin{equation*}
    \int_{\left\lvert \xi \right\rvert > l} \frac{\left\lvert v_{j} \lparen X_{j} + \xi
        \rparen \right\rvert}{\widetilde{w}_{j} \lparen X_{j} \rparen} \frac{d
        \xi}{\left\lvert \xi \right\rvert^{9 + 2 s}} \leq C l^{-2 s}
\end{equation*}
by \eqref{tailbound}. The local bounds and the tail estimate give compactness by interior
regularity. After passing to a subsequence we obtain
\begin{equation*}
    \widetilde{v}_{j} \longrightarrow v \quad\text{locally uniformly}, \qquad \left\lvert v
        \right\rvert \leq 1, \qquad \left\lvert v \left\lparen 0 \right\rparen \right\rvert
        \geq \frac{1}{2}.
\end{equation*}
Write \begin{math} d_{j} \end{math} for the signed distance to the moved surface. If
\begin{math} \left\lvert d_{j} \left\lparen X_{j} \right\rparen \right\rvert \to \infty
\end{math}, the potential \begin{math} W \end{math} tends locally to zero and the moment
vanishes on each fixed ball for large \begin{math} j \end{math}. Thus \begin{math}
\left\lparen - \Delta \right\rparen^{s} v + 2 v = 0 \end{math}, which implies \begin{math} v =
0 \end{math}.

For bounded \begin{math} d_{j} \left\lparen X_{j} \right\rparen \end{math} we recenter at the
footpoints and take the normals as last coordinate directions. Let \begin{math} p_{j}
\end{math} be the base points of these normals. Denote by \begin{math} v \end{math} also the
limit in the new coordinates. For \begin{math} p \end{math} in a bounded part of the
translated chart and \begin{math} z \end{math} in a fixed interval we have
\begin{equation*}
    B_{j} \left\lparen X^{\lparen j \rparen} \left\lparen p, z \right\rparen \right\rparen = w
        \left\lparen z \right\rparen, \qquad \det \left\lparen I - zA_{h_{j}} \left\lparen p
        \right\rparen \right\rparen = 1 + O \left\lparen \frac{\left\lvert z \right\rvert}{D
        \lparen p_{j} \rparen} \right\rparen .
\end{equation*}
In this formula \begin{math} X^{\lparen j \rparen} \left\lparen p, z \right\rparen \end{math}
denotes the fiber map in the new frame. We can thus pass to the limit in the moment with the
Jacobian as well as in the potential. The equation becomes
\begin{equation*}
    \left\lparen - \Delta \right\rparen^{s} v + 2 v - 3 \eta \left\lparen z \right\rparen
        \left\lparen 1 - w \left\lparen z \right\rparen^{2} \right\rparen v + \psi
        \left\lparen z \right\rparen \int_{\mathbb{R}} \psi \left\lparen t \right\rparen v
        \left\lparen y, t \right\rparen \,dt = 0 .
\end{equation*}
Here \begin{math} \eta = 1 \end{math} if the widths tend to infinity. The change of center is
bounded, so the limit still has a nonzero value. This contradicts the bounded uniqueness just
proved.

It follows that for bounded solutions we have
\begin{equation*}
    \sup_{X} \frac{\left\lvert v \lparen X \rparen \right\rvert}{w_{0} \lparen X \rparen +
        \tau} \leq C \left\lVert g \right\rVert_{w_{0}} \qquad\text{for all } \tau > 0 .
\end{equation*}
Let \begin{math} \tau \downarrow 0 \end{math}. This gives uniqueness, and existence follows by
approximation by bounded data of compact support and local compactness. Finally the correction
in the moment has norm \begin{math} \left\lVert \Pi - \Pi_{J} \right\rVert = O \left\lparen
\varepsilon \right\rparen \end{math}, so a Neumann series gives \eqref{innerestimate}.
\end{proof}

\subsection{Solution after substitution}
Let \begin{math} G_{\mathrm{in}} \end{math} denote the inverse just constructed. For
\begin{math} \theta = \phi_{\mathrm{out}} \left\lparen \phi \right\rparen \end{math} the map
to be iterated is
\begin{equation*}
    \phi \longmapsto G_{\mathrm{in}} \Bigl\lbrack - \eta E + I A_{s} Jh + \left\lparen \eta W
        - \Pi \right\rparen \theta - \eta N \left\lparen \phi + \theta \right\rparen
        \Bigr\rbrack .
\end{equation*}
The occurrence of \begin{math} - \Pi \theta \end{math} in this equation is important. In fact
\begin{equation*}
    \Pi \phi + \Pi \theta = I P \left\lparen \phi + \theta \right\rparen .
\end{equation*}
Thus the moment prescribing the phase includes the value of the outer solution inside the
layer.

Denote the displayed map with \begin{math} G_{\mathrm{in}} \end{math} by \begin{math}
\mathcal{A} \end{math}. At zero its norm is bounded independently of \begin{math} K
\end{math}, by Lemma~\ref{innerinverse}, \eqref{outest} at \begin{math} \phi = 0 \end{math}
and the uniform bounds for \begin{math} I, P \end{math} between the corresponding surface and
ambient spaces. For \begin{math} \left\lVert \phi_{i} \right\rVert_{M_{0}} \leq K \end{math}
write \begin{math} \theta_{i} = \phi_{\mathrm{out}} \left\lparen \phi_{i} \right\rparen
\end{math}. Using the difference formula for \begin{math} N \end{math}, we obtain
\begin{align*}
    \left\lVert \mathcal{A} \left\lparen \phi_{1} \right\rparen - \mathcal{A} \left\lparen
        \phi_{2} \right\rparen \right\rVert_{M_{0}} & \leq C \left\lVert \theta_{1} -
        \theta_{2} \right\rVert_{M_{0}} \\
    & \quad + C_{K} \mu \bigl\lparen \left\lVert \phi_{1} - \phi_{2} \right\rVert_{M_{0}} +
        \left\lVert \theta_{1} - \theta_{2} \right\rVert_{M_{0}} \bigr\rparen \\
    & \leq \left\lparen C L^{-2 s} + C_{K} B_{*} \varepsilon^{1 + \delta} \right\rparen
        \left\lVert \phi_{1} - \phi_{2} \right\rVert_{M_{0}}.
\end{align*}
For the last inequality we used \eqref{outest}. Choose \begin{math} L \end{math} so the first
coefficient is at most \begin{math} \frac{1}{4} \end{math}, \begin{math} K \end{math} larger
than twice the bound at zero, and finally \begin{math} \varepsilon \end{math} so the second
coefficient is at most \begin{math} \frac{1}{4} \end{math}. This gives a contraction of the
closed ball of radius \begin{math} K \end{math} into itself. Adding the two corrections we
obtain a solution of \eqref{proj} with
\begin{equation}
    \label{coarse} \left\lvert \Phi \right\rvert + \left\lvert \nabla \Phi \right\rvert \leq C
        M_{0} .
\end{equation}
The derivative estimate follows by convolution. We will also use the following consequence
with \begin{math} \eta = 1 \end{math}. For \begin{math} \mathcal{B} = W - \Pi \end{math} the
identity
\begin{equation}
    \label{residentity} \left\lparen 1 - G \mathcal{B} \right\rparen^{-1} = 1 + \left\lparen
        H_{0} - \mathcal{B} \right\rparen^{-1} \mathcal{B}
\end{equation}
holds on all the weighted spaces. Adding a multiplication operator of small supremum norm to
\begin{math} \mathcal{B} \end{math} preserves the bound. This follows by multiplication of the
two sides, or directly by solving for the difference between the solution and the datum.

\subsection{The equation after differentiation}
Write \begin{math} \Phi_{0} = \Phi \end{math} and \begin{math} \Phi_{1} = T \cdot \nabla \Phi
\end{math}. On each normal fiber the flow of \begin{math} T \end{math} moves the base point
and keeps \begin{math} z \end{math} fixed. Consequently
\begin{equation*}
    V \left\lparen P \Phi \right\rparen \left\lparen p \right\rparen = \int_{-1}^{1} \psi
        \left\lparen z \right\rparen \Phi_{1} \left\lparen X \left\lparen p, z \right\rparen
        \right\rparen \,dz = P \Phi_{1} \left\lparen p \right\rparen .
\end{equation*}
There is no derivative of a surface measure in this formula. Recall that
\begin{equation*}
    F_{*} = \mathcal{B} \Phi - N \left\lparen \Phi \right\rparen - E + I A_{s} b_{0}, \qquad
        \Phi = G*F_{*} .
\end{equation*}
In \begin{math} F_{*} \end{math} we know only a scaled \begin{math} C^{\alpha} \end{math}
bound for \begin{math} Jh \end{math} in arbitrary tangential directions. Along \begin{math} V
\end{math} we have the additional information
\begin{equation*}
    V \left\lparen Jh \right\rparen = J \left\lparen Vh \right\rparen - \left\lbrack J, V
        \right\rbrack h .
\end{equation*}
To use just this derivative let \begin{math} \Theta_{\tau} \end{math} be the flow of
\begin{math} T \end{math} and \begin{math} j_{\tau} \end{math} its Jacobian. Changing
variables in the convolution gives
\begin{equation*}
    \Phi \left\lparen \Theta_{\tau} x \right\rparen = \int G \left\lparen \Theta_{\tau} x -
        \Theta_{\tau} y \right\rparen F_{*} \left\lparen \Theta_{\tau} y \right\rparen
        j_{\tau} \left\lparen y \right\rparen \,dy .
\end{equation*}
On the support of the lift, \begin{math} \Theta_{\tau} X \left\lparen p, z \right\rparen = X
\left\lparen p_{\tau}, z \right\rparen \end{math} for small times. The part of \begin{math}
F_{*} \left\lparen \Theta_{\tau} y \right\rparen \end{math} arising from \begin{math} \Pi \Phi
\end{math} is therefore
\begin{equation*}
    \psi \left\lparen z \right\rparen \int \psi \left\lparen t \right\rparen \Phi \left\lparen
        X \left\lparen p_{\tau}, t \right\rparen \right\rparen \,dt, \qquad y = X \left\lparen
        p, z \right\rparen .
\end{equation*}
The other lift evaluated at \begin{math} \Theta_{\tau} y \end{math} is \begin{math} \psi
\left\lparen z \right\rparen A_{s} Jh \left\lparen p_{\tau} \right\rparen \end{math}. In
particular, at \begin{math} \tau = 0 \end{math} the two derivatives are
\begin{equation*}
    \left. \frac{d}{d \tau} \left\lparen \Pi \Phi \right\rparen \left\lparen \Theta_{\tau} y
        \right\rparen \right\rvert_{\tau = 0} = \left\lparen \Pi \Phi_{1} \right\rparen
        \left\lparen y \right\rparen, \qquad \left. \frac{d}{d \tau} \left\lparen I A_{s} Jh
        \right\rparen \left\lparen \Theta_{\tau} y \right\rparen \right\rvert_{\tau = 0} =
        \left\lparen I A_{s} b_{1} \right\rparen \left\lparen y \right\rparen .
\end{equation*}
For the kernel and the volume element we have
\begin{align*}
    \left.\partial_{\tau} G \left\lparen \Theta_{\tau} x - \Theta_{\tau} y \right\rparen
        \right\rvert_{\tau = 0} & = \nabla G \left\lparen x - y \right\rparen \cdot
        \left\lparen T \left\lparen x \right\rparen - T \left\lparen y \right\rparen
        \right\rparen, \\
    \left.\partial_{\tau} j_{\tau} \left\lparen y \right\rparen \right\rvert_{\tau = 0} & =
        \operatorname{div}T \left\lparen y \right\rparen .
\end{align*}
Thus only \begin{math} T - e_{9} \end{math} enters these two derivatives. Collecting terms
gives
\begin{align}
    \left\lparen 1 - G \mathcal{B} \right\rparen \Phi_{1} & = G* \left\lbrack - E_{1} + I
        A_{s} b_{1} + \dot{W} \Phi - 3 \dot{B} \Phi^{2} - \left\lparen 6 B \Phi + 3 \Phi^{2}
        \right\rparen \Phi_{1} \right\rbrack + \mathcal{C} F_{*},
    \label{derres}\\
    \mathcal{C} F_{*} \left\lparen x \right\rparen & = \int \left\lbrack \nabla G \left\lparen
        x - y \right\rparen \cdot \left\lparen T \left\lparen x \right\rparen - T \left\lparen
        y \right\rparen \right\rparen + G \left\lparen x - y \right\rparen \operatorname{div}T
        \left\lparen y \right\rparen \right\rbrack F_{*} \left\lparen y \right\rparen \,dy
        .\nonumber
\end{align}
All the directional derivatives of the data are continuous by \eqref{ball}, \eqref{comm} and
Proposition~\ref{err}. One may first use a smooth truncation vanishing near the origin and
then remove it. We verify this in estimating the last integral. For \begin{math} w_{0} =
M_{0}, N_{0} \end{math} we claim that
\begin{equation}
    \label{commG} \left\lvert \mathcal{C} F_{*} \right\rvert + \left\lvert \nabla \mathcal{C}
        F_{*} \right\rvert \leq C \left\lVert F_{*} \right\rVert_{w_{0}} \frac{\omega}{D}
        w_{0} .
\end{equation}
Indeed up to \begin{math} D \left\lparen x \right\rparen /2 \end{math} use \begin{math}
\left\lvert T \left\lparen x \right\rparen - T \left\lparen y \right\rparen \right\rvert \leq
C \omega \frac{\left\lvert x - y \right\rvert}{D} \end{math}. To take a spatial derivative,
first integrate over \begin{math} \left\lvert x - y \right\rvert > r \end{math}. The boundary
contribution at \begin{math} r < 1 \end{math} is at most \begin{math} C r^{2 s - 1}
\left\lparen \frac{\omega}{D} \right\rparen w_{0} \left\lparen x \right\rparen \left\lVert
F_{*} \right\rVert_{w_{0}} \end{math}. In the integral the one term with two derivatives on
the kernel is multiplied by \begin{math} T \left\lparen x \right\rparen - T \left\lparen y
\right\rparen \end{math}. All differentiated kernels, including their factors from the vector
field, are bounded near zero by \begin{math} C \left\lparen \frac{\omega}{D} \right\rparen
\left\lvert x - y \right\rvert^{-9 + 2 s - 1} \end{math}. Both passages to the limit use
\begin{math} 2 s > 1 \end{math}. We do not take any transverse derivative of \begin{math}
F_{*} \end{math}. Farther away bound the difference by \begin{math} C \left\lparen \omega
\left\lparen x \right\rparen + \omega \left\lparen y \right\rparen \right\rparen \end{math},
use the extra inverse distance in the derivative of the kernel, and apply \eqref{tailbound} to
the products of the powers. Thus the calculation is justified also for the untruncated kernel.
By \eqref{residentity}, absorbing the small multiplication operator on the right of
\eqref{derres}, we find
\begin{equation}
    \label{coarse1} \left\lvert \Phi_{1} \right\rvert + \left\lvert \nabla \Phi_{1}
        \right\rvert \leq C M_{1} .
\end{equation}
Initially \begin{math} \Phi_{1} \end{math} is bounded by \eqref{coarse}. Uniqueness in the
unweighted space identifies it with the weighted solution. The gradient estimate then follows
from \eqref{derres}. In particular the directional derivative is continuously differentiable
in all spatial directions. The convolution terms have continuous gradients since \begin{math}
\nabla G \in L^{1} \end{math}, and the differentiated commutator is a locally uniform limit by
the preceding estimates.

For use in the next section, we give the powers in the far part of \eqref{commG}. If
\begin{math} w_{0} = C_{\varepsilon} D^{-\ell} \end{math} with \begin{math} \ell = 1 + \delta
\end{math} or \begin{math} 1 + \gamma \end{math}, the three terms to estimate there, up to a
common factor \begin{math} C \left\lVert F_{*} \right\rVert_{w_{0}} \end{math}, are
\begin{align*}
    & \omega \left\lparen x \right\rparen \int_{\left\lvert x - y \right\rvert > D \lparen x
        \rparen /2} \frac{w_{0} \lparen y \rparen}{\left\lvert x - y \right\rvert^{10 + 2
        s}}\,dy, \\
    & \int_{\left\lvert x - y \right\rvert > D \lparen x \rparen /2} \frac{\omega \lparen y
        \rparen w_{0} \lparen y \rparen}{\left\lvert x - y \right\rvert^{10 + 2 s}}\,dy,
        \qquad \int_{\left\lvert x - y \right\rvert > D \lparen x \rparen /2} \frac{\omega
        \lparen y \rparen w_{0} \lparen y \rparen}{D \lparen y \rparen \left\lvert x - y
        \right\rvert^{9 + 2 s}}\,dy .
\end{align*}
The horizontal exponents of the weights inside the integrals are \begin{math} \ell, \ell + 2,
\ell + 3 \end{math}, all smaller than eight. Estimate \eqref{tailbound} bounds every term by
\begin{math} C \omega \left\lparen x \right\rparen w_{0} \left\lparen x \right\rparen D
\left\lparen x \right\rparen^{-1 - 2 s} \end{math}. A derivative on the kernel gains one more
inverse distance. A derivative on \begin{math} T \left\lparen x \right\rparen \end{math} gives
\begin{math} O \left\lparen \frac{\omega \lparen x \rparen}{D \lparen x \rparen} \right\rparen
\end{math}. This verifies the far estimate even for centers with \begin{math} R \left\lparen x
\right\rparen \end{math} arbitrarily large.

At this stage the bounds for \begin{math} \Phi \end{math} and \begin{math} \dot{\Phi}
\end{math} are sufficient for the monotonicity argument. For the equation determining
\begin{math} h \end{math} we need to estimate the much smaller quantity \begin{math} \int \psi
\Phi \end{math}.

\section{The normal moment and a family of height equations}\label{moment}
\subsection{The correction for constant curvature}
In \eqref{proj} replace the surface by a plane and keep \begin{math} Jh \left\lparen p
\right\rparen = b \end{math} fixed in the leading term of the error. The two terms containing
\begin{math} b \end{math} combine to give \begin{math} \left\lparen A_{s} \psi - Q
\right\rparen b \end{math}. We first solve this problem for \begin{math} b = 1 \end{math}. Let
\begin{math} \Psi \end{math} be the bounded solution of
\begin{equation}
    \label{normal} \bigl\lparen \left\lparen - \partial_{zz} \right\rparen^{s} + 3 w^{2} - 1
        \bigr\rparen \Psi + \psi \int \psi \Psi = A_{s} \psi - Q .
\end{equation}
Existence, uniqueness and boundedness of the first derivative follow from the one-dimensional
version of Lemma~\ref{innerinverse} with constant weight. The quantity we need for the
equation of the height is \begin{math} \int \psi \Psi \end{math}. Pairing \eqref{normal} with
\begin{math} q \end{math} yields
\begin{equation}
    \label{zero} \int \psi \Psi = \int q \left\lparen A_{s} \psi - Q \right\rparen = 0 .
\end{equation}
Here we have used \begin{math} L_{\mathrm{n}} q = 0 \end{math} and \begin{math} \int q \psi =
1 \end{math}. To justify the pairing for a bounded solution, put \begin{math} W_{0} = 3
\left\lparen 1 - w^{2} \right\rparen \end{math} and use \begin{math} q = G^{\lparen 1
\rparen}* \left\lparen W_{0} q \right\rparen \end{math}. By symmetry of the kernel,
\begin{equation*}
    \int_{\mathbb{R}} W_{0} q\, \Psi = \int_{\mathbb{R}} q \left\lbrack W_{0} \Psi + A_{s}
        \psi - Q - \psi \int_{\mathbb{R}} \psi \Psi \right\rbrack .
\end{equation*}
Fubini's theorem applies since \begin{math} q, G^{\lparen 1 \rparen} \in L^{1} \end{math} and
the bracket is bounded. The first term on the right cancels the left hand side.

Had we chosen a coefficient \begin{math} A \end{math} in place of \begin{math} A_{s}
\end{math}, the same computation would give \begin{math} A - A_{s} \end{math} for the moment.
The term left in the height equation would then be \begin{math} \left\lparen A - A_{s}
\right\rparen Jh \end{math}, of the same order as its principal part.

We shall also use the bound \begin{math} \left\lvert \Psi \left\lparen z \right\rparen
\right\rvert \leq C \langle z \rangle^{-\gamma} \end{math}. In fact we can compute the first
term at infinity. In Appendix~\ref{kernelapp} we find a constant \begin{math} \kappa_{s}
\end{math} such that \begin{math} Q \left\lparen z \right\rparen \sim 2 \kappa_{s} \left\lvert
z \right\rvert^{-\gamma} \end{math}. By \eqref{zero} the mass resolvent formula on the line
reads
\begin{equation*}
    \Psi = G^{\lparen 1 \rparen}* \bigl\lbrack 3 \left\lparen 1 - w^{2} \right\rparen \Psi +
        A_{s} \psi - Q \bigr\rbrack .
\end{equation*}
The expression in brackets is bounded and equals \begin{math} - 2 \kappa_{s} \left\lvert z
\right\rvert^{-\gamma} + o \left\lparen \left\lvert z \right\rvert^{-\gamma} \right\rparen
\end{math} at either end. To compute the convolution, split the integration variable
\begin{math} t \end{math} of the kernel at \begin{math} \frac{\left\lvert z \right\rvert}{2}
\end{math}. On the inner interval, after multiplication by \begin{math} \left\lvert z
\right\rvert^{\gamma} \end{math}, dominated convergence applies with majorant \begin{math} C
\left\lvert G^{\lparen 1 \rparen} \left\lparen t \right\rparen \right\rvert \end{math}. On the
outer interval the contribution is \begin{math} O \left\lparen \left\lvert z
\right\rvert^{\gamma - 2 s} \right\rparen = o \left\lparen 1 \right\rparen \end{math}. Since
\begin{math} \int G^{\lparen 1 \rparen} = 1/2 \end{math}, we obtain
\begin{equation}
    \label{normaltail} \lim_{\left\lvert z \right\rvert \to \infty} \left\lvert z
        \right\rvert^{\gamma} \Psi \left\lparen z \right\rparen = - \kappa_{s} .
\end{equation}
This relatively slow decay is one reason to compare the solutions by their integral equations.

The following identity also checks the normalization of \begin{math} A_{s} \end{math}. For a
tangential frequency \begin{math} \xi \in \mathbb{R}^{8} \end{math} put \begin{math} L_{\xi} =
\left\lparen \left\lvert \xi \right\rvert^{2} - \partial_{zz} \right\rparen^{s} + 3 w^{2} - 1
\end{math}. With \begin{math} \widehat{q} \left\lparen t \right\rparen = \int e^{-itz} q
\left\lparen z \right\rparen \,dz \end{math} one has
\begin{equation*}
    A_{s} = \lim_{r \downarrow 0} \frac{\langle q, \left\lparen L_{r e_{1}} - L_{\mathrm{n}}
        \right\rparen q \rangle}{r^{2}} = \frac{s}{2 \pi} \int_{\mathbb{R}} \left\lvert t
        \right\rvert^{2 s - 2} \left\lvert \widehat{q} \left\lparen t \right\rparen
        \right\rvert^{2}\,dt .
\end{equation*}
Indeed in the singular integral the difference of the two operators, paired with \begin{math}
q \end{math}, gives the kernel in \eqref{coef} with \begin{math} \frac{v_{1}^{2}}{2}
\end{math} replaced by \begin{math} \frac{1 - \cos \lparen rv_{1} \rparen}{r^{2}} \end{math}
after division by \begin{math} r^{2} \end{math} and with the additional factor \begin{math} q
\left\lparen z \right\rparen \end{math} integrated in \begin{math} z \end{math}. The odd part
vanishes by reflection. On the Fourier side, concavity bounds the difference quotient by
\begin{math} s \left\lvert t \right\rvert^{2 s - 2} \end{math}. Both limits follow by
dominated convergence, using \begin{math} q \in L^{1} \cap L^{2} \end{math} and \begin{math} 2
s > 1 \end{math}. Thus the projected linear response to the displacement \begin{math} - qh
\end{math} on a plane has leading symbol \begin{math} - A_{s} \left\lvert \xi \right\rvert^{2}
\end{math}, in agreement with \eqref{height}.

\subsection{A deformation of the equation for the height}
We would like to solve \eqref{height} using the cancellation \eqref{zero}. The right hand side
depends on the second derivatives of \begin{math} h \end{math} through both \begin{math} E
\end{math} and the lift \begin{math} I A_{s} Jh \end{math}. We obtain compactness first by
truncating the right hand side of the equation for \begin{math} h \end{math}. The equation
defining \begin{math} \Phi \left\lparen h \right\rparen \end{math} will be kept unchanged,
including the coefficient of this lift. This distinction is also used when we let the
truncation radius tend to infinity.

We use compactly supported cutoffs
\begin{equation*}
    \lambda \left\lparen p \right\rparen = \tau \chi \left\lparen R \left\lparen p
        \right\rparen /K \right\rparen, \qquad 0 \leq \tau \leq 1, \qquad K \geq 2.
\end{equation*}
Here \begin{math} K \end{math} is the truncation radius in the equation for \begin{math} h
\end{math}, independent of the constants in the inner and outer problems. On the support of
\begin{math} \chi^{\prime} \left\lparen R/K \right\rparen \end{math} we have \begin{math} K
\leq R \leq 2 K \end{math} and
\begin{equation*}
    \left\lvert \nabla R \right\rvert \leq \varepsilon, \qquad \left\lvert VR \right\rvert =
        \left\lvert a \nu \cdot \nabla_{\mathbb{R}^{9}} R \right\rvert \leq C \varepsilon
        \omega .
\end{equation*}
Indeed \begin{math} R \end{math} is independent of the last coordinate. It follows that
\begin{equation*}
    \left\lvert \nabla \lambda \right\rvert \leq C D^{-1}, \qquad \left\lvert V \lambda
        \right\rvert \leq C \omega D^{-1}
\end{equation*}
with the corresponding bounds for scaled derivatives. We consider
\begin{equation}
    \label{hom} A_{s} Jh = \lambda P \Phi \left\lparen h \right\rparen .
\end{equation}
All estimates below are independent of these two parameters.

There are two estimates in the following lemma. The first is for arbitrary trial heights and
only involves the moment. The second uses the equation for \begin{math} h \end{math} and
bounds the correction itself and the derivative of its moment. The distinction is relevant
because the comparison for the derivative uses the full equation at the preceding step.

\begin{lemma}\label{freeze}
For heights in the unit ball one has
\begin{equation}
    \label{moment0} \left\lvert P \Phi \right\rvert \leq C N_{0} .
\end{equation}
For solutions of \eqref{hom} in this ball, for both indices,
\begin{equation}
    \label{sharp} \left\lvert b_{i} \right\rvert + \left\lvert \nabla b_{i} \right\rvert \leq
        C N_{i}, \qquad \left\lvert \Phi_{i} \right\rvert + \left\lvert \nabla \Phi_{i}
        \right\rvert \leq C N_{i} .
\end{equation}
Here gradients are taken in physical units, on the surface for the first inequality.
\end{lemma}

\begin{proof}
For either index we use the following comparison. Suppose
\begin{equation}
    \label{template} \left\lparen 1 - G \mathcal{B} \right\rparen \Phi_{i} = G* \left\lparen -
        E_{i} + I A_{s} b_{i} \right\rparen + \mathfrak{e}_{i}, \qquad \left\lvert
        \mathfrak{e}_{i} \right\rvert \leq C N_{i} .
\end{equation}
Then
\begin{equation}
    \label{frozen} \left\lvert \Phi_{i} \left\lparen X \right\rparen - \chi \left\lparen d/
        \left\lparen \kappa D \right\rparen \right\rparen \, b_{i} \left\lparen p
        \right\rparen \Psi \left\lparen d \right\rparen \right\rvert \leq C N_{i} \left\lparen
        X \right\rparen
\end{equation}
with the product understood as zero off the tube. For \begin{math} x = X \left\lparen p, z
\right\rparen \end{math} set
\begin{equation*}
    U_{i} \left\lparen x \right\rparen = \chi \left\lparen d/ \left\lparen \kappa D
        \right\rparen \right\rparen \,b_{i} \left\lparen p \right\rparen \Psi \left\lparen d
        \right\rparen .
\end{equation*}
On the support of the moment the cutoff is identically one. By \eqref{zero} we have
\begin{math} P U_{i} = 0 \end{math}. We compare \begin{math} U_{i} \end{math} with the right
hand side of the integral equation. We can first replace \begin{math} E_{i} \end{math} by the
cutoff of its leading term, since
\begin{equation*}
    \left\lvert E_{i} - \chi \left\lparen d/ \left\lparen \kappa D \right\rparen \right\rparen
        Q \left\lparen d \right\rparen b_{i} \left\lparen p \right\rparen \right\rvert \leq C
        N_{i} .
\end{equation*}
In the inner strip this follows from \eqref{Eest}. For \begin{math} \left\lvert d \right\rvert
\geq \kappa D/2 \end{math} we use the exterior estimate in \eqref{Eest} and \begin{math}
\left\lvert Q \left\lparen d \right\rparen b_{i} \left\lparen p \right\rparen \right\rvert
\leq CM_{i} D^{-\gamma} \end{math} wherever the product is supported. This argument also
applies to balls meeting the boundary of the strip.

Take first \begin{math} \left\lvert z \right\rvert \leq \kappa D/2 \end{math}. Integrating the
free kernel in the tangential variables gives
\begin{equation*}
    \int_{\mathbb{R}^{8}} G \left\lparen v, t \right\rparen \,dv = G^{\lparen 1 \rparen}
        \left\lparen t \right\rparen,
\end{equation*}
as is seen by setting the tangential frequency equal to zero. Freeze \begin{math} b_{i}
\end{math} at \begin{math} p \end{math} and replace distance by its tangent approximation. The
expression to be convolved then becomes
\begin{equation*}
    b_{i} \left\lparen p \right\rparen \bigl\lbrack 3 \left\lparen 1 - w \left\lparen z + t
        \right\rparen^{2} \right\rparen \Psi \left\lparen z + t \right\rparen + A_{s} \psi
        \left\lparen z + t \right\rparen - Q \left\lparen z + t \right\rparen \bigr\rbrack .
\end{equation*}
Its convolution against \begin{math} G \left\lparen v, t \right\rparen \end{math} evaluated in
the centered frame is exactly \begin{math} b_{i} \left\lparen p \right\rparen \Psi
\left\lparen z \right\rparen \end{math}. To quantify the comparison put \begin{math} a =
D^{1/4} \end{math}. For \begin{math} \left\lvert \xi \right\rvert < a \end{math} the inverse
tubular coordinates have bounded differential. The footpoint varies by \begin{math} O
\left\lparen \left\lvert \xi \right\rvert \right\rparen \end{math} and the estimate
\eqref{curv} bounds the change of \begin{math} b_{i} \end{math} by \begin{math} C N_{i}
\left\lvert \xi \right\rvert^{\alpha} \end{math}. Also
\begin{equation*}
    \left\lvert d \left\lparen x + \xi \right\rparen - z - t \right\rvert \leq C D^{-1}
        \left\lvert \xi \right\rvert^{2} .
\end{equation*}
The functions \begin{math} w, \Psi, Q, \psi \end{math} are Lipschitz. For \begin{math} Q
\end{math} this follows by differentiating its convolution formula using \eqref{qdec}.
Consequently the two integrated errors are bounded as follows,
\begin{align*}
    C N_{i} \int_{\left\lvert \xi \right\rvert < a} \left\lvert G \left\lparen \xi
        \right\rparen \right\rvert \left\lvert \xi \right\rvert^{\alpha}\,d \xi & \leq C
        N_{i}, \\
    C \frac{M_{i}}{D} \int_{\left\lvert \xi \right\rvert < a} \left\lvert G \left\lparen \xi
        \right\rparen \right\rvert \left\lvert \xi \right\rvert^{2}\,d \xi & \leq C
        \frac{M_{i}}{D} \left\lparen 1 + a^{2 - 2 s} \right\rparen \leq C N_{i} .
\end{align*}
The tail is controlled by \eqref{tailbound}, since
\begin{equation*}
    M_{i} a^{-2 s} = M_{i} D^{-s/2} = N_{i} D^{-1/4}.
\end{equation*}
When the center is outside the inner region, the distance on this ball is at least a fixed
multiple of \begin{math} D \end{math} for large \begin{math} D \end{math}. There \begin{math}
U_{i} \end{math} is small by \eqref{normaltail}, the lift is zero and the estimate on
\begin{math} E_{i} \end{math} applies with the same power, allowing a fixed decrease of the
strip width. Combining these estimates we have
\begin{equation*}
    \left\lvert \left\lparen 1 - G \mathcal{B} \right\rparen U_{i} - G* \left\lparen - E_{i} +
        I A_{s} b_{i} \right\rparen \right\rvert \leq C N_{i} .
\end{equation*}
Subtract this identity with its error from \eqref{template} and apply \eqref{residentity} in
the \begin{math} N_{i} \end{math} norm. This proves \eqref{frozen} using only the integral
equation for \begin{math} U_{i} \end{math}.

At index zero \eqref{template} follows from \eqref{coarse} and \begin{math} M_{0}^{2} = o
\left\lparen N_{0} \right\rparen \end{math}. Taking the moment gives \eqref{moment0}. At a
solution, \eqref{hom} implies \begin{math} \left\lvert b_{0} \right\rvert \leq C N_{0}
\end{math}, so \eqref{frozen}, \eqref{Eest} and the convolution formula imply \begin{math}
\left\lvert \Phi \right\rvert + \left\lvert \nabla \Phi \right\rvert + \left\lvert F_{*}
\right\rvert \leq C N_{0} \end{math}. Here the symbol \begin{math} F_{*} \end{math} includes
the full correction. For index one use \eqref{derres}, \eqref{coarse1} and \eqref{commG}. In
particular
\begin{equation*}
    \left\lparen \omega/D \right\rparen N_{0} = N_{1} .
\end{equation*}
To make explicit the dependence on the first solution, the extra term in \eqref{template} at
index one satisfies
\begin{equation}
    \label{extraone} \left\lVert \mathfrak{e}_{1} \right\rVert_{N_{1}} + \left\lVert \nabla
        \mathfrak{e}_{1} \right\rVert_{N_{1}} \leq C \bigl\lparen \left\lVert F_{*}
        \right\rVert_{N_{0}} + \left\lparen \varepsilon^{2 s} + \left\lVert M_{0}
        \right\rVert_{\infty} \right\rparen \left\lVert \Phi \right\rVert_{N_{0}} \bigr\rparen
        .
\end{equation}
Indeed \eqref{commG} bounds the commutator. For the terms with \begin{math} \dot{B} \end{math}
or \begin{math} \dot{W} \end{math} use \eqref{Tbounds} and \begin{math} \frac{N_{0}}{N_{1}} =
\frac{D}{\omega} \end{math}. For the product \begin{math} \Phi \Phi_{1} \end{math} use
\eqref{coarse1} and \begin{math} M_{1} N_{0}/N_{1} = M_{0} \end{math}. The operators
\begin{math} G, \nabla G \end{math} preserve the weight. This gives \eqref{extraone}, with a
bounded right hand side. Thus \eqref{template} holds and \begin{math} \left\lvert P \Phi_{1}
\right\rvert \leq C N_{1} \end{math}. Differentiate \eqref{hom} to get
\begin{equation}
    \label{Vhom} A_{s} b_{1} = \lambda P \Phi_{1} + \left\lparen V \lambda \right\rparen P
        \Phi .
\end{equation}
For the second term we gain just the power required at index one,
\begin{equation*}
    \left\lvert \left\lparen V \lambda \right\rparen P \Phi \right\rvert \leq C \omega D^{-1}
        N_{0} = C N_{1} .
\end{equation*}
We obtain \begin{math} \left\lvert b_{1} \right\rvert \leq C N_{1} \end{math} and then
\begin{math} \left\lvert \Phi_{1} \right\rvert + \left\lvert \nabla \Phi_{1} \right\rvert \leq
C N_{1} \end{math} as for index zero. To estimate ordinary tangential derivatives observe that
for any unit tangent vector \begin{math} \tau \end{math},
\begin{equation*}
    \partial_{\tau} \left\lparen P \Phi_{i} \right\rparen = \int_{-1}^{1} \psi \left\lparen z
        \right\rparen \nabla \Phi_{i} \left\lparen X \left\lparen p, z \right\rparen
        \right\rparen \cdot \left\lparen \partial_{\tau} f + z \partial_{\tau} n \right\rparen
        \,dz .
\end{equation*}
The last factor is bounded uniformly. Differentiating \eqref{hom} and \eqref{Vhom}, using also
\begin{math} \left\lvert \nabla V \lambda \right\rvert \leq C \omega D^{-2} \end{math}, gives
the remaining bounds in \eqref{sharp}.
\end{proof}

We have now proved the estimates of Proposition~\ref{steptwo}. Notice in particular that, for
a trial height, the bound on \begin{math} P \Phi_{1} \end{math} cannot be obtained from
\eqref{coarse1} simply by integration. That would give \begin{math} M_{1} \end{math} in place
of \begin{math} N_{1} \end{math}. For a solution of \eqref{hom}, \eqref{extraone} is what
enables the second use of the comparison on the line.

\section{The equation on the scale of the layer}\label{physical}
Estimate \eqref{sharp} by itself gives boundedness in the scaled H\"older seminorms. To make
the seminorms small we prove
\begin{equation}
    \label{smallsup} \sup_{p} \left\lvert b_{i} \left\lparen p \right\rparen \right\rvert
        /N_{i} \left\lparen p \right\rparen \longrightarrow 0, \qquad i = 0, 1,
\end{equation}
along all sequences of solutions of \eqref{hom} in the unit ball for which
\begin{equation}
    \label{contrseq} B_{*} \longrightarrow \infty, \qquad B_{*} \varepsilon^{\delta - \alpha}
        \longrightarrow 0 .
\end{equation}
In particular the smooth error in \eqref{dyads} after summation is \begin{math} O \left\lparen
\frac{N_{i}}{B_{*}} \right\rparen \end{math}. We argue first at index zero. At index one we
use the conclusion at index zero to remove the terms in \eqref{derres} which are only bounded
after division by \begin{math} N_{1} \end{math}.

\subsection{The equation obtained by keeping the width fixed}
To see which equation should arise, disregard for a moment the curvature of the reference
graph. In coordinates relative to a plane the variation of the layer when its center is
displaced by \begin{math} \lambda k \left\lparen y \right\rparen \end{math} is
\begin{equation*}
    \left. \frac{d}{d \lambda} w \left\lparen z - \lambda k \left\lparen y \right\rparen
        \right\rparen \right\rvert_{\lambda = 0} = - q \left\lparen z \right\rparen k
        \left\lparen y \right\rparen .
\end{equation*}
The variation of the error is therefore \begin{math} - L \left\lparen qk \right\rparen
\end{math}, with \begin{math} L \end{math} the linearization at the planar layer. In the
actual limiting argument \begin{math} k \end{math} is obtained only after subtracting a
polynomial from the physical height. For this reason it is useful to express \begin{math} - L
\left\lparen qk \right\rparen \end{math} by second differences. This also specifies what
happens to the quadratic polynomial which is removed.

On a plane with coordinates \begin{math} \left\lparen y, z \right\rparen \in \mathbb{R}^{8}
\times \mathbb{R} \end{math} put
\begin{equation*}
    L = \left\lparen - \Delta \right\rparen^{s} + 3 w \left\lparen z \right\rparen^{2} - 1,
        \qquad P_{0} \varphi \left\lparen y \right\rparen = \int \psi \left\lparen z
        \right\rparen \varphi \left\lparen y, z \right\rparen \,dz .
\end{equation*}
For a function \begin{math} k \end{math} with globally \begin{math} \alpha \end{math}-H\"older
Hessian, define
\begin{align}
    \mathcal{D} k \left\lparen y, z \right\rparen & = c_{9, s} \int \frac{q \lparen z + t
        \rparen \bigl\lparen k \lparen y + v \rparen - k \lparen y \rparen - \nabla k \lparen
        y \rparen \cdot v \bigr\rparen} {\left\lparen \left\lvert v \right\rvert^{2} + t^{2}
        \right\rparen^{\lparen 9 + 2 s \rparen /2}}\,dv\,dt .
    \label{Dk}
\end{align}
For \begin{math} y \end{math} fixed the numerator in \eqref{Dk} vanishes to second order at
the origin. To see the convergence at infinity, use Taylor's formula with the global H\"older
bound on the Hessian. On a shell of radius \begin{math} l \geq 1 \end{math},
\begin{equation*}
    \left\lvert k \left\lparen y + v \right\rparen - k \left\lparen y \right\rparen - \nabla k
        \left\lparen y \right\rparen \cdot v \right\rvert \leq C_{y} \bigl\lparen \left\lvert
        v \right\rvert^{2} + \left\lvert v \right\rvert^{2 + \alpha} \bigr\rparen .
\end{equation*}
Integrating first with respect to \begin{math} t \end{math}, we bound the shell integral by
\begin{math} C_{y} l^{8 + 2 + \alpha - 9 - 2 s} = C_{y} l^{\alpha - \gamma} \end{math}. This
proves absolute convergence. The same computation using the integrable factor \begin{math} q
\left\lparen z + t \right\rparen \end{math} allows \begin{math} \left\lvert k \left\lparen y
\right\rparen \right\rvert \leq C \left\lparen 1 + \left\lvert y \right\rvert^{2 + \alpha}
\right\rparen \end{math} in the identity
\begin{equation*}
    \mathcal{D} k = kLq - L \left\lparen qk \right\rparen = - L \left\lparen qk \right\rparen
        .
\end{equation*}
Indeed the term linear in \begin{math} v \end{math} integrates to zero on every symmetric
annulus. For a quadratic polynomial only the trace of the quadratic part enters, by angular
integration.

We record the effect of this subtraction explicitly. If \begin{math} P \left\lparen y
\right\rparen = a_{0} + a \cdot y + \tfrac{1}{2} y^{\mathrm{t}} C y \end{math}, with
\begin{math} C \end{math} symmetric, then
\begin{equation*}
    \mathcal{D} \left\lparen k + P \right\rparen = \mathcal{D} k + Q \left\lparen z
        \right\rparen \operatorname{tr}C .
\end{equation*}
In particular two choices of the quadratic polynomial which have the same trace give the same
equation. There is no need to estimate the traceless part of the central Hessian after
normalization. The trace will be recovered from the limit of \begin{math} b_{i} \end{math}.

\begin{lemma}\label{blowup}
Take points \begin{math} p_{j} \in \Gamma_{\varepsilon_{j}} \end{math} along solutions
satisfying \eqref{contrseq}. For index zero no further condition is needed. For index one
assume also
\begin{equation}
    \label{afterzero} \sup_{p} \left\lvert h \right\rvert_{2, \alpha;p}/ \left\lparen mD
        \right\rparen = o \left\lparen 1 \right\rparen, \qquad \left\lVert F_{*}
        \right\rVert_{N_{0}} + \left\lVert \Phi \right\rVert_{N_{0}} = o \left\lparen 1
        \right\rparen .
\end{equation}
Use physical tangent charts at \begin{math} p_{j} \end{math} and compatible orthonormal frames
at \begin{math} f \left\lparen p_{j} \right\rparen \end{math}. Divide \begin{math} b_{i},
\Phi_{i}, E_{i} \end{math} by the common constant \begin{math} N_{i} \left\lparen p_{j}
\right\rparen \end{math}. After taking subsequences the first two functions converge locally
uniformly to bounded functions \begin{math} b \left\lparen y \right\rparen, \varphi
\left\lparen y, z \right\rparen \end{math}. There is a function \begin{math} k \end{math} with
globally \begin{math} \alpha \end{math}-H\"older Hessian such that
\begin{equation}
    \label{limit} \Delta_{y} k = b, \qquad \left\lparen L + \psi P_{0} \right\rparen \varphi =
        \psi A_{s} b - \mathcal{D} k, \qquad A_{s} b = \lambda_{*} P_{0} \varphi, \qquad 0
        \leq \lambda_{*} \leq 1 .
\end{equation}
\end{lemma}

\begin{proof}
In this proof the denominator \begin{math} N_{i} \left\lparen p_{j} \right\rparen \end{math}
stays fixed throughout each chart. On sets of bounded physical diameter, \begin{math} \frac{D
\lparen p \rparen}{D_{j}} = 1 + O \left\lparen D_{j}^{-1} \right\rparen \end{math} on the
reference surface, where \begin{math} D_{j} = D \left\lparen p_{j} \right\rparen \end{math}.
The corresponding ratio at \begin{math} X \left\lparen p, z \right\rparen \end{math} differs
from one by \begin{math} O \left\lparen m \left\lparen p_{j} \right\rparen + D_{j}^{-1}
\right\rparen \end{math}, since the displacement itself may be unbounded. Both estimates hold
for the ratios of the other weights. Thus \eqref{sharp} gives the first compactness assertion
by a diagonal choice of subsequence. The limiting bounds are global. The cutoff tends to a
constant on each fixed ball since its gradient is bounded by \begin{math} \frac{C}{D_{j}}
\end{math}. The last equation follows from \eqref{hom} or \eqref{Vhom}. At index one the
remainder \begin{math} \left\lparen V \lambda \right\rparen P \Phi/N_{1} \end{math} goes to
zero by \eqref{afterzero}. In the chart \begin{math} \mathcal{Y}_{j} \end{math} centered at
\begin{math} p_{j} \end{math} set \begin{math} h_{0} = h \circ \mathcal{Y}_{j} \end{math},
\begin{math} h_{1} = \left\lparen Vh \right\rparen \circ \mathcal{Y}_{j} \end{math}. Remove
the quadratic Taylor polynomial at the origin before dividing by \begin{math} N_{i}
\left\lparen p_{j} \right\rparen \end{math}, that is, put
\begin{equation*}
    k_{j} \left\lparen y \right\rparen = \frac{h_{i} \lparen y \rparen - h_{i} \lparen 0
        \rparen - D h_{i} \lparen 0 \rparen y - \tfrac{1}{2}D^{2} h_{i} \lparen 0 \rparen
        \left\lbrack y, y \right\rbrack }{N_{i} \lparen p_{j} \rparen} .
\end{equation*}
By \eqref{ball} the H\"older seminorms of \begin{math} D^{2} h_{0}, D^{2} h_{1} \end{math} in
physical coordinates are bounded, respectively, by
\begin{equation*}
    C m \left\lparen p_{j} \right\rparen D_{j}^{-1 - \alpha} = C N_{0} \left\lparen p_{j}
        \right\rparen, \qquad C m \left\lparen p_{j} \right\rparen \omega \left\lparen p_{j}
        \right\rparen D_{j}^{-2 - \alpha} = C N_{1} \left\lparen p_{j} \right\rparen .
\end{equation*}
Hence \begin{math} \left\lbrack D^{2} k_{j} \right\rbrack_{\alpha} \leq C \end{math}
throughout the growing chart. As \begin{math} k_{j}, D k_{j}, D^{2} k_{j} \end{math} vanish at
zero we obtain
\begin{equation*}
    \left\lvert D^{2} k_{j} \left\lparen y \right\rparen \right\rvert \leq C \left\lvert y
        \right\rvert^{\alpha}, \qquad \left\lvert D k_{j} \left\lparen y \right\rparen
        \right\rvert \leq C \left\lvert y \right\rvert^{1 + \alpha}, \qquad \left\lvert k_{j}
        \left\lparen y \right\rparen \right\rvert \leq C \left\lvert y \right\rvert^{2 +
        \alpha}.
\end{equation*}
A subsequence converges in \begin{math} C^{2}_{\mathrm{loc}} \end{math} to a function
\begin{math} k_{0}^{*} \end{math} with the same bounds. The global H\"older assertion about
\begin{math} D^{2} k_{0}^{*} \end{math} refers to its seminorm, since the last estimates allow
growth of the Hessian. Subtracting the value of \begin{math} b_{i} \end{math} at the center
gives
\begin{equation}
    \label{lapdiff} \Delta k_{0}^{*} \left\lparen y \right\rparen = b \left\lparen y
        \right\rparen - b \left\lparen 0 \right\rparen .
\end{equation}
In fact in the physical chart
\begin{equation*}
    J = g^{ab} \partial_{ab} + c^{a} \partial_{a} + c^{0}, \qquad g^{ab} \left\lparen 0
        \right\rparen = \delta_{ab}.
\end{equation*}
On each fixed ball the gradients of these coefficients are bounded respectively by
\begin{math} \frac{C}{D_{j}}, \frac{C}{D_{j}^{2}}, \frac{C}{D_{j}^{3}} \end{math}, and
\begin{math} \left\lvert c^{a} \right\rvert + D_{j} \left\lvert c^{0} \right\rvert \leq
\frac{C}{D_{j}} \end{math}. Thus
\begin{equation*}
    \left\lvert Jh_{i} \left\lparen y \right\rparen - Jh_{i} \left\lparen 0 \right\rparen -
        \Delta \left\lparen h_{i} \left\lparen y \right\rparen - T_{0}^{2} h_{i} \left\lparen
        y \right\rparen \right\rparen \right\rvert \leq C_{L} M_{i} \left\lparen p_{j}
        \right\rparen D_{j}^{-1} \qquad \left\lparen \left\lvert y \right\rvert \leq L
        \right\rparen,
\end{equation*}
where \begin{math} T_{0}^{2} \end{math} denotes the Taylor polynomial. Here the derivatives in
the expression with \begin{math} \Delta \end{math} act on the whole difference of functions
before evaluation at \begin{math} y \end{math}. After division the bound becomes \begin{math}
O_{L} \left\lparen D_{j}^{\alpha - 1} \right\rparen \end{math}. At index one we must subtract
the commutator as well. If \begin{math} \mu_{j} = \sup_{p} \left\lvert h \right\rvert_{2,
\alpha;p}/ \left\lparen mD \right\rparen \end{math}, then \eqref{comm} gives
\begin{equation*}
    \left\lvert \left\lbrack J, V \right\rbrack h \left\lparen y \right\rparen - \left\lbrack
        J, V \right\rbrack h \left\lparen 0 \right\rparen \right\rvert \leq C \mu_{j} M_{1}
        \left\lparen p_{j} \right\rparen \left\lparen \left\lvert y \right\rvert /D_{j}
        \right\rparen^{\alpha} = C \mu_{j} N_{1} \left\lparen p_{j} \right\rparen \left\lvert
        y \right\rvert^{\alpha} .
\end{equation*}
By \eqref{afterzero} this is negligible on fixed balls. It is the oscillation of the
commutator that occurs here. Its central value need not be small on division by \begin{math}
N_{1} \left\lparen p_{j} \right\rparen \end{math}.

To choose the moving frames, orthonormalize the coordinate vectors of \begin{math} f \circ
\mathcal{Y}_{j} \end{math}. On bounded parameter sets their difference from the original basis
tends to zero, since it is \begin{math} O \left\lparen m \left\lparen p_{j} \right\rparen +
\frac{\left\lvert y \right\rvert}{D_{j}} \right\rparen \end{math}.

We verify that the limit of the normalized error is
\begin{equation}
    \label{Elimit} Q \left\lparen z \right\rparen b \left\lparen 0 \right\rparen + \mathcal{D}
        k_{0}^{*} \left\lparen y, z \right\rparen .
\end{equation}
Here the quadratic part must be kept until after the angular integration. On the chart at
\begin{math} p_{j} \end{math} use the notation of Lemma~\ref{distancelemma}. We claim that,
uniformly on bounded sets of the observation parameter \begin{math} y \end{math}, the normal
coordinate \begin{math} z \end{math} and the increments \begin{math} \xi = \left\lparen v, t
\right\rparen \end{math},
\begin{equation}
    \label{jetlimit} \frac{u_{i} \lparen \xi \rparen - \tfrac{1}{2} v^{\mathrm{t}} B_{i}
        \lparen z \rparen v}{N_{i} \lparen p_{j} \rparen} \ \longrightarrow\ - R_{y}^{2}
        k_{0}^{*} \left\lparen v \right\rparen .
\end{equation}
We give an estimate with an integrable majorant before passing to the limit. Subtracting a
polynomial of degree two does not change the remainder at any other point. Thus
\begin{equation*}
    R_{y}^{2} h_{i} \left\lparen \eta \right\rparen = N_{i} \left\lparen p_{j} \right\rparen
        R_{y}^{2} k_{j} \left\lparen \eta \right\rparen, \qquad \left\lvert R_{y}^{2} k_{j}
        \left\lparen \eta \right\rparen \right\rvert + \left\lvert \eta \right\rvert \,
        \left\lvert D_{\eta} R_{y}^{2} k_{j} \left\lparen \eta \right\rparen \right\rvert \leq
        C \left\lvert \eta \right\rvert^{2 + \alpha}.
\end{equation*}
Let \begin{math} m_{j} = m \left\lparen p_{j} \right\rparen \end{math}. The estimates at the
end of Lemma~\ref{distancelemma} and the mean value theorem show that
\begin{equation*}
    \left\lvert a_{\lambda} R_{y}^{2} k_{j} \left\lparen \eta_{\lambda} \right\rparen -
        R_{y}^{2} k_{j} \left\lparen v \right\rparen \right\rvert \leq C_{L} \left\lparen
        m_{j} + D_{j}^{-1} \right\rparen \left\lvert v \right\rvert^{2 + \alpha}
\end{equation*}
for \begin{math} \left\lvert y \right\rvert + \left\lvert z \right\rvert + \left\lvert \xi
\right\rvert \leq L \end{math}. The two remainders in \eqref{materialerr}, divided by the
respective normalizations, satisfy
\begin{align*}
    \frac{\left\lvert e_{0} \right\rvert}{N_{0} \lparen p_{j} \rparen} & \leq C
        \frac{D_{j}^{\gamma - 1}}{B_{*}} \left\lvert \xi \right\rvert^{3}, \\
    \frac{\left\lvert e_{1} \right\rvert}{N_{1} \lparen p_{j} \rparen} & \leq C \left\lparen
        \frac{D_{j}^{\gamma - 1}}{B_{*}} \left\lvert \xi \right\rvert^{3} + \mu_{j}
        \left\lvert \xi \right\rvert^{2 + \alpha} \right\rparen .
\end{align*}
Indeed \begin{math} N_{1} \left\lparen p_{j} \right\rparen = B_{*} \omega \left\lparen p_{j}
\right\rparen D_{j}^{-2 - \gamma} \end{math}. The factor \begin{math} \omega \left\lparen
p_{j} \right\rparen \end{math} cancels even at points escaping to infinity in macroscopic
variables. It follows that
\begin{align*}
    & \left\lvert \frac{u_{i} \lparen \xi \rparen - \tfrac{1}{2} v^{\mathrm{t}} B_{i} \lparen
        z \rparen v}{N_{i} \lparen p_{j} \rparen} + R_{y}^{2} k_{j} \left\lparen v
        \right\rparen \right\rvert \\
    & \hspace{9 mm} \leq C_{L} \left\lvert \xi \right\rvert^{2 + \alpha} \left\lparen m_{j} +
        D_{j}^{-1} + B_{*}^{-1} D_{j}^{\gamma - 1} + i\,\mu_{j} \right\rparen .
\end{align*}
The right side tends to zero by \eqref{contrseq}, using \eqref{afterzero} only at index one.
This proves \eqref{jetlimit} and gives a bound at the singularity by the integrable radial
power \begin{math} l^{1 + \alpha - 2 s}\,dl \end{math} after insertion of the kernel. At
neither index was the corresponding smallness of the norm of \begin{math} Vh \end{math} used.

In the quadratic terms of \eqref{integrands} replace the profile derivative by \begin{math} q
\left\lparen z + t \right\rparen \end{math} as in the proof of Proposition~\ref{err}. The
smooth errors are \begin{math} O \left\lparen L_{i} D^{-\gamma} \right\rparen = o \left\lparen
N_{i} \right\rparen \end{math} in the limit under consideration. On bounded increments the
intermediate profile derivative in the Taylor remainder converges to \begin{math} q
\left\lparen z + t \right\rparen \end{math}. In the remainder use smooth radial cutoffs. The
normalized contribution from annuli of radii \begin{math} r \geq l \geq 1 \end{math} is at
most
\begin{equation*}
    \frac{C}{B_{*}} + C \sum_{k \geq 0} \left\lparen 2^{k} l \right\rparen^{\alpha - \gamma}
        \leq \frac{C}{B_{*}} + C_{s} l^{\alpha - \gamma}.
\end{equation*}
This follows from \eqref{dyads} up to the comparison radius and the far estimates of
Proposition~\ref{err} beyond it. Use first the limit in \begin{math} j \end{math}, then
\begin{math} l \to \infty \end{math}. For the quadratic integral, \eqref{curv} and \eqref{tay}
give
\begin{equation*}
    \frac{\left\lvert \operatorname{tr} B_{i} \lparen z \rparen + b_{i} \lparen p \rparen
        \right\rvert}{N_{i} \lparen p_{j} \rparen} \leq C_{L} \left\lparen B_{*}
        \varepsilon^{\delta - \alpha} + B_{*}^{-1} D_{j}^{\gamma - 1} \right\rparen .
\end{equation*}
Here we have integrated in angle before dividing by \begin{math} N_{i} \left\lparen p_{j}
\right\rparen \end{math}. Individual entries of \begin{math} B_{i} \end{math} need not be of
that order. The contribution of the trace is \begin{math} Q \left\lparen z \right\rparen b
\left\lparen y \right\rparen \end{math}. The second order remainder of \eqref{jetlimit} enters
\eqref{integrands} with the opposite sign to the distance error. Thus the limit of the error
is
\begin{equation*}
    Q \left\lparen z \right\rparen b \left\lparen y \right\rparen + \mathcal{D} k_{0}^{*}
        \left\lparen y, z \right\rparen - Q \left\lparen z \right\rparen \Delta k_{0}^{*}
        \left\lparen y \right\rparen = Q \left\lparen z \right\rparen b \left\lparen 0
        \right\rparen + \mathcal{D} k_{0}^{*} \left\lparen y, z \right\rparen
\end{equation*}
by \eqref{lapdiff}. This proves \eqref{Elimit}. If we put
\begin{equation*}
    k \left\lparen y \right\rparen = k_{0}^{*} \left\lparen y \right\rparen + \frac{b \lparen
        0 \rparen}{16} \left\lvert y \right\rvert^{2},
\end{equation*}
then \begin{math} R_{y}^{2} k = R_{y}^{2} k_{0}^{*} \end{math} and the same limit can be
written as
\begin{equation*}
    \mathcal{D} k \left\lparen y, z \right\rparen = Q \left\lparen z \right\rparen b
        \left\lparen y \right\rparen + c_{9, s} \int \frac{q \lparen z + t \rparen R_{y}^{2} k
        \lparen v \rparen}{\left\lparen \left\lvert v \right\rvert^{2} + t^{2}
        \right\rparen^{\lparen 9 + 2 s \rparen /2}}\,dv\,dt, \qquad \Delta k = b .
\end{equation*}

It remains to pass to the limit in \eqref{template}. At index zero we have \begin{math}
\left\lvert \Phi \right\rvert \leq C N_{0} \end{math} and \begin{math} \left\lvert N
\left\lparen \Phi \right\rparen \right\rvert \leq C N_{0}^{2} \end{math}. At index one we use
\eqref{extraone} and \eqref{afterzero}. In both cases the extra term divided by \begin{math}
N_{i} \left\lparen p_{j} \right\rparen \end{math} tends to zero locally. In the translated and
rotated frames we have
\begin{equation*}
    X \left\lparen \mathcal{Y}_{j} \left\lparen y \right\rparen, z \right\rparen
        \longrightarrow \left\lparen y, z \right\rparen \quad\text{in }C^{1}_{\mathrm{loc}}.
\end{equation*}
Thus the local limits in the fiber variables also hold in the ambient variables in which we
take the convolution. The moment involves a fixed strip, and \begin{math} G \end{math} is
locally integrable. By \eqref{tailbound}, \eqref{Eest} and \eqref{sharp} the normalized tails
outside radius \begin{math} l \geq 1 \end{math} are bounded by \begin{math} C l^{-2 s}
\end{math}. We obtain
\begin{equation*}
    \varphi = G* \bigl\lbrack 3 \left\lparen 1 - w^{2} \right\rparen \varphi - \psi P_{0}
        \varphi + \psi A_{s} b - \mathcal{D} k \bigr\rbrack,
\end{equation*}
which is the middle equation of \eqref{limit}.
\end{proof}

\subsection{The bounded solutions of the limiting system}
The extra term \begin{math} \psi A_{s} b \end{math} in the second equation of \eqref{limit} is
the term put into the phase in Section~\ref{scheme}. It carries two derivatives of
\begin{math} k \end{math} at every tangential frequency. The identity \begin{math} \mathcal{D}
k = - L \left\lparen qk \right\rparen \end{math} will reduce the other occurrence of
\begin{math} k \end{math} to one of order zero after inversion away from frequency zero.

\begin{lemma}\label{flatlimit}
For the bounded functions in \eqref{limit} one has \begin{math} b = 0, \ \varphi = 0
\end{math}.
\end{lemma}
\begin{proof}
Set \begin{math} c = P_{0} \varphi \end{math}. Subtracting \begin{math} L \left\lparen qk
\right\rparen = - \mathcal{D} k \end{math} from the equation for \begin{math} L \varphi
\end{math} in \eqref{limit} gives
\begin{equation}
    \label{diff} L \left\lparen \varphi - q k \right\rparen = \psi \left\lparen A_{s} b - c
        \right\rparen .
\end{equation}
We first work away from the zero tangential frequency. With the notation of
Section~\ref{moment} put
\begin{equation*}
    g \left\lparen \xi \right\rparen = \langle \psi, L_{\xi}^{-1} \psi \rangle, \qquad \xi
        \neq 0 .
\end{equation*}
To see that the inverse exists, compare the form of \begin{math} L_{\xi} \end{math} with the
one-dimensional form of Section~\ref{solve}. With the Fourier convention of
Section~\ref{moment} their difference at \begin{math} a \end{math} is
\begin{equation*}
    \frac{1}{2 \pi} \int_{\mathbb{R}} \left\lbrack \left\lparen \left\lvert \xi
        \right\rvert^{2} + \tau^{2} \right\rparen^{s} - \left\lvert \tau \right\rvert^{2 s}
        \right\rbrack \left\lvert \widehat{a} \left\lparen \tau \right\rparen
        \right\rvert^{2}\,d \tau .
\end{equation*}
It is strictly positive for \begin{math} a \neq 0 \end{math}. On a closed annulus it suffices
to prove a gap at the inner radius by monotonicity in \begin{math} \left\lvert \xi
\right\rvert \end{math}. A sequence of unit vectors with form tending to zero there is bounded
in \begin{math} H^{s} \end{math}. Its weak limit is zero by lower semicontinuity and strict
positivity. As in the proof of Lemma~\ref{innerinverse}, compactness of multiplication by
\begin{math} 1 - w^{2} \end{math} then contradicts the positive mass of the free operator. In
particular \begin{math} g \left\lparen \xi \right\rparen > 0 \end{math}.

Invert \eqref{diff} on the annulus and take the moment against \begin{math} \psi \end{math}.
Since \begin{math} \int \psi q = 1 \end{math} this gives, together with the other two
equations,
\begin{equation}
    \label{annulus} \widehat{c} - \widehat{k} = g \left\lparen \xi \right\rparen \left\lparen
        A_{s} \widehat{b} - \widehat{c} \right\rparen, \qquad - \left\lvert \xi
        \right\rvert^{2} \widehat{k} = \widehat{b}, \qquad A_{s} \widehat{b} = \lambda_{*}
        \widehat{c} .
\end{equation}
We justify this computation for bounded \begin{math} \varphi \end{math}, since \begin{math} k
\end{math} need not even be bounded. Let \begin{math} \theta \end{math} be a smooth cutoff
supported in the annulus. The localized height is bounded, as
\begin{equation*}
    \theta \left\lparen \xi \right\rparen \widehat{k} \left\lparen \xi \right\rparen = -
        \frac{\theta \lparen \xi \rparen}{\left\lvert \xi \right\rvert^{2}} \widehat{b}
        \left\lparen \xi \right\rparen
\end{equation*}
and the multiplier on the right has an integrable kernel. Localization commutes with
\eqref{Dk} by the bound on second differences and rapid decay of the cutoff kernel.

Denote the free resolvent in the normal variable by \begin{math} G_{\xi} \end{math} and put
\begin{equation*}
    G_{\xi} = \bigl\lparen 2 + \left\lparen \left\lvert \xi \right\rvert^{2} - \partial_{zz}
        \right\rparen^{s} \bigr\rparen^{-1}, \qquad v_{\xi} = L_{\xi}^{-1} \psi, \qquad W_{0}
        = 3 \left\lparen 1 - w^{2} \right\rparen .
\end{equation*}
The resolvent identity gives smooth dependence of \begin{math} v_{\xi} \end{math} on
\begin{math} \xi \end{math} in \begin{math} L^{2} \end{math} on the annulus. We need the same
assertion in \begin{math} L^{1} \end{math}. For this use
\begin{equation*}
    v_{\xi} = G_{\xi} \left\lparen \psi + W_{0} v_{\xi} \right\rparen .
\end{equation*}
Indeed \begin{math} W_{0} \in L^{2} \end{math}, and the convolution kernel of \begin{math}
G_{\xi} \end{math} and each of its tangential frequency derivatives have uniformly bounded
\begin{math} L^{1} \end{math} norm. To verify the latter bound, the symbol and its first two
derivatives in \begin{math} \tau \end{math} are integrable since \begin{math} 2 s > 1
\end{math} and \begin{math} \left\lvert \xi \right\rvert \end{math} stays away from zero.
Fourier inversion and two integrations by parts then give a bound \begin{math} C \left\lparen
1 + z^{2} \right\rparen^{-1} \end{math} for the kernel, also after differentiation in
\begin{math} \xi \end{math}.

Take any smooth test function \begin{math} \zeta \end{math} compactly supported where
\begin{math} \theta = 1 \end{math}. In the mass resolvent equation for the localized
\begin{math} \varphi - qk \end{math} use as test the inverse tangential Fourier transform of
\begin{equation*}
    \zeta \left\lparen \xi \right\rparen \bigl\lparen \psi + W_{0} v_{\xi} \bigr\rparen .
\end{equation*}
It is integrable in \begin{math} \left\lparen y, z \right\rparen \end{math} by integration by
parts in \begin{math} \xi \end{math}. Moving the free resolvent to the test replaces this
expression by \begin{math} \zeta v_{\xi} \end{math}. The two terms with \begin{math} W_{0}
\end{math} cancel. The remaining pairing gives the first identity of \eqref{annulus} in
distributions.

We include the elimination since a change of sign in either the distance or the phase would
give a different conclusion. In the last two equations of \eqref{annulus} one can always solve
for \begin{math} \widehat{b} \end{math} and \begin{math} \widehat{k} \end{math} in terms of
\begin{math} \widehat{c} \end{math} on the annulus. This gives
\begin{equation*}
    \widehat{b} = \frac{\lambda_{*}}{A_{s}} \widehat{c}, \qquad \widehat{k} = -
        \frac{\lambda_{*}}{A_{s} \left\lvert \xi \right\rvert^{2}} \widehat{c} .
\end{equation*}
Thus the left hand side of the first equation is \begin{math} \left\lparen 1 +
\frac{\lambda_{*}}{A_{s} \left\lvert \xi \right\rvert^{2}} \right\rparen \widehat{c}
\end{math} and the right hand side is \begin{math} - \left\lparen 1 - \lambda_{*}
\right\rparen g \left\lparen \xi \right\rparen \widehat{c} \end{math}. We have not divided by
\begin{math} \lambda_{*} \end{math} or \begin{math} 1 - \lambda_{*} \end{math}. In particular
both endpoints are included.

It follows that
\begin{equation}
    \label{positive} \left\lparen 1 + \frac{\lambda_{*}}{A_{s} \left\lvert \xi
        \right\rvert^{2}} + \left\lparen 1 - \lambda_{*} \right\rparen g \left\lparen \xi
        \right\rparen \right\rparen \widehat{c} = 0 .
\end{equation}
The factor is positive for \begin{math} 0 \leq \lambda_{*} \leq 1 \end{math}. Since the
annulus was arbitrary, \begin{math} \widehat{c} \end{math} is supported at the origin. It is a
finite sum of derivatives of the Dirac measure. Thus \begin{math} c \end{math} is a polynomial
and, being bounded, is constant. By the last equation of \eqref{limit}, \begin{math} b
\end{math} is constant as well.

Recall that \begin{math} y \in \mathbb{R}^{8} \end{math}. Hence
\begin{equation*}
    \Delta_{y} \left\lparen k - \frac{b}{16} \left\lvert y \right\rvert^{2} \right\rparen = 0
        .
\end{equation*}
At any fixed \begin{math} y \end{math} the interior estimate in a ball of radius \begin{math}
R \geq 1 \end{math} gives
\begin{equation*}
    \left\lvert \nabla^{3} k \left\lparen y \right\rparen \right\rvert \leq C R^{-3} \sup_{x
        \in B_{R} \lparen y \rparen} \left\lvert k \left\lparen x \right\rparen - \frac{b}{16}
        \left\lvert x \right\rvert^{2} \right\rvert \leq C_{y} R^{\alpha - 1}.
\end{equation*}
Letting \begin{math} R \to \infty \end{math} we conclude that \begin{math} k \end{math} is a
polynomial of degree at most two. It follows that \begin{math} \mathcal{D} k = Qb \end{math}
and
\begin{equation*}
    \left\lparen L + \psi P_{0} \right\rparen \varphi = \left\lparen A_{s} \psi - Q
        \right\rparen b .
\end{equation*}
Bounded uniqueness for the flat problem yields \begin{math} \varphi = b \Psi \end{math}. By
\eqref{zero} we obtain \begin{math} c = b \int \psi \Psi = 0 \end{math}, so \begin{math} A_{s}
b = 0 \end{math} and finally \begin{math} \varphi = 0 \end{math}.
\end{proof}

\subsection{The order of the two estimates}
At index zero, failure of \eqref{smallsup} would give points where the normalized value stays
away from zero, excluded by Lemmas~\ref{blowup} and \ref{flatlimit}. Interpolation with the
physical derivative estimate in \eqref{sharp} gives
\begin{equation}
    \label{smallnorm} \sup_{p} M_{i}^{-1} \left\lvert b_{i} \right\rvert_{0, \alpha;p} = o
        \left\lparen 1 \right\rparen
\end{equation}
for \begin{math} i = 0 \end{math}. On each chart the unscaled seminorm is at most \begin{math}
C \left\lparen o \left\lparen N_{i} \right\rparen \right\rparen^{1 - \alpha} \left\lparen C
N_{i} \right\rparen^{\alpha} \end{math} and rescaling costs \begin{math} D^{\alpha}
\end{math}.

We verify \eqref{afterzero} before repeating the argument at index one. Put \begin{math} b
\left\lparen x \right\rparen = B_{*}^{-1} \varepsilon^{1 - \delta} h \left\lparen x/
\varepsilon \right\rparen \end{math}. The first two bounds of \eqref{slowa} follow from
\eqref{ball} with \begin{math} d = \delta \end{math}. The third follows from \eqref{smallnorm}
at index zero since \begin{math} J_{\Gamma} b = B_{*}^{-1} \varepsilon^{-1 - \delta} b_{0}
\left\lparen x/ \varepsilon \right\rparen \end{math}. Lemma~\ref{slow} and scaled interior
Schauder estimates give the first assertion of \eqref{afterzero}. Dividing \eqref{ordinaryE}
by \begin{math} N_{0} \end{math}, and using the exterior estimate of Proposition~\ref{err},
now gives
\begin{equation*}
    \left\lVert E \right\rVert_{N_{0}} \leq C \left\lparen \sup_{p} \frac{\left\lvert b_{0}
        \right\rvert}{N_{0}} + B_{*}^{-1} + \sup_{p} \frac{m_{0}}{m} + B_{*}
        \varepsilon^{\delta - \alpha} \right\rparen = o \left\lparen 1 \right\rparen .
\end{equation*} The full inverse in Lemma~\ref{innerinverse} applied
to \eqref{proj}, and then the definition of \begin{math} F_{*} \end{math}, give the second
assertion of \eqref{afterzero}.

Now Lemmas~\ref{blowup} and \ref{flatlimit} apply at index one. This proves \eqref{smallsup}
and then \eqref{smallnorm} at index one. In this argument the small factor in the ordinary
second jets was proved using just the bound on \begin{math} Vh \end{math} in the trial ball.
No smallness of the normalized directional second jets has been used.

\section{Solution of the nonlinear Jacobi equation}\label{degree}
We have solved the two equations for the corrections for all heights in the closed ball. The
remaining equation is
\begin{equation*}
    Jh = A_{s}^{-1} \int_{\mathbb{R}} \psi \left\lparen z \right\rparen \Phi \left\lparen h
        \right\rparen \left\lparen p + h \left\lparen p \right\rparen \nu \left\lparen p
        \right\rparen + zn \left\lparen p \right\rparen \right\rparen \,dz .
\end{equation*}
There are two reasons to work first with \eqref{hom}. The derivative of the right hand side
with respect to the height would involve a change of the displaced surface in a nonlocal
operator. A priori estimates for solutions of \eqref{hom} avoid differentiating this map.
Also, the inverse of Lemma~\ref{fast} is at our disposal for compactly supported data. We can
then separate existence for each fixed truncation from the estimates for removing the
truncation.

\begin{proposition}\label{heightprop}
There are \begin{math} B_{*} \end{math} and \begin{math} \varepsilon_{0} \left\lparen s
\right\rparen > 0 \end{math} such that for every \begin{math} 0 < \varepsilon <
\varepsilon_{0} \left\lparen s \right\rparen \end{math} equation \eqref{height} has an
invariant odd solution in the ball \eqref{ball}. It satisfies \eqref{claim} and
\eqref{claim2}. For the corrections of \eqref{outer} and \eqref{inner} the corresponding
moment of the full residual vanishes at every point of the graph.
\end{proposition}

\begin{proof}
For solutions of \eqref{hom} in the closed ball along \eqref{contrseq} we claim
\begin{equation}
    \label{smallh} \left\lVert h \right\rVert_{\mathcal{X}} = o \left\lparen 1 \right\rparen .
\end{equation}
The first term of \eqref{ball} has already been estimated in \eqref{afterzero}. To bound the
second, apply \eqref{comm} and \eqref{smallnorm} at index one to
\begin{equation*}
    J \left\lparen Vh \right\rparen = b_{1} + \left\lbrack J, V \right\rbrack h .
\end{equation*}
The scaled \begin{math} C^{\alpha} \end{math} norm of the right side is \begin{math} o
\left\lparen m \omega D^{-2} \right\rparen \end{math}. On the original graph put \begin{math}
v \left\lparen x \right\rparen = B_{*}^{-1} \varepsilon^{-\delta} \left\lparen Vh
\right\rparen \left\lparen x/ \varepsilon \right\rparen \end{math}. Then \begin{math}
\left\lvert v \right\rvert \leq \rho^{-2 - \delta} \end{math} and
\begin{equation*}
    \left\lvert J_{\Gamma} v \right\rvert_{0, \alpha;x} = B_{*}^{-1} \varepsilon^{-2 - \delta}
        \left\lvert b_{1} + \left\lbrack J, V \right\rbrack h \right\rvert_{0, \alpha;x/
        \varepsilon} = o \left\lparen \rho^{-4 - \delta} \right\rparen .
\end{equation*}
We use corresponding dilated charts in these identities. The symmetry of \begin{math} h
\end{math} gives \begin{math} Vh \left\lparen Sp \right\rparen = Vh \left\lparen p
\right\rparen \end{math}, since \begin{math} S \end{math} reverses the direction of
\begin{math} V \end{math}. We can use Lemma~\ref{fast} for this even function. Returning to
the dilated graph, the estimate and interior Schauder regularity give
\begin{equation*}
    \sup_{p} \frac{\left\lvert Vh \right\rvert_{2, \alpha;p}}{m \lparen p \rparen \omega
        \lparen p \rparen} = o \left\lparen 1 \right\rparen .
\end{equation*}
This and \eqref{afterzero} prove \eqref{smallh}.

Suppose we could not enforce a uniform bound below half the ball radius. Then, for arbitrarily
large \begin{math} B_{*} \end{math} and arbitrarily small \begin{math} \varepsilon \end{math}
depending on \begin{math} B_{*} \end{math}, we could find solutions in the ball of norm at
least \begin{math} \frac{1}{2} \end{math}. We could then take \begin{math} B_{*, j} \geq j
\end{math} and
\begin{equation*}
    B_{*, j} \varepsilon_{j}^{\delta - \alpha} < 1/j.
\end{equation*}
The parameters \begin{math} K_{j}, \tau_{j} \end{math} may vary with \begin{math} j
\end{math}. This would contradict \eqref{smallh}. Thus we can fix \begin{math} B_{*}
\end{math} large and then \begin{math} \varepsilon_{0} > 0 \end{math} so that every solution
in the ball satisfies
\begin{equation*}
    \left\lVert h \right\rVert_{\mathcal{X}} < \frac{1}{2} \qquad \left\lparen 0 < \varepsilon
        < \varepsilon_{0}, \ K \geq 2, \ 0 \leq \tau \leq 1 \right\rparen .
\end{equation*}
This is an a priori bound on solutions. In using degree below we need no estimate of the image
of the whole ball.

\medskip\noindent\emph{Local convergence of the projected solutions.}
Fix \begin{math} \varepsilon \end{math} and \begin{math} B_{*} \end{math} in the range of the
preceding estimates. We shall use the following continuity property, also when the radii of
truncation go to infinity. Suppose \begin{math} h_{j} \end{math} are in the closed ball
\eqref{ball} and \begin{math} h_{j}, Vh_{j} \end{math} converge to \begin{math} h, Vh
\end{math} locally in \begin{math} C^{2} \end{math}. Then
\begin{equation*}
    \Phi \left\lparen h_{j} \right\rparen \longrightarrow \Phi \left\lparen h \right\rparen
        \quad\text{in } C^{1}_{\mathrm{loc}} \left\lparen \mathbb{R}^{9} \right\rparen, \qquad
        P_{h_{j}} \Phi \left\lparen h_{j} \right\rparen \longrightarrow P_{h} \Phi
        \left\lparen h \right\rparen \quad\text{in } C^{1}_{\mathrm{loc}} \left\lparen
        \Gamma_{\varepsilon} \right\rparen,
\end{equation*}
where the subscripts on the moments indicate the surfaces used in \eqref{PI}. This assertion
requires no convergence in the global norm.

Indeed, the charts and the fiber maps converge on compact sets with one derivative. Their
inverses converge on smaller common tubes. For points \begin{math} X \end{math} in a fixed
compact set all relevant parameters remain in a compact set, since \begin{math} \left\lvert X
- p \right\rvert \leq \left\lvert h_{j} \left\lparen p \right\rparen \right\rvert + 2 \kappa D
\left\lparen X \right\rparen \end{math} on the support of the cutoff and \begin{math} \sup m
\end{math} is small. Off the tubes the signs agree locally in the limit by the ambient
deformations of Section~\ref{error}. Thus \begin{math} B_{j} \to B \end{math} locally and the
local second derivatives are bounded uniformly. For the convergence of \begin{math} E_{j}
\end{math} split the symmetric integral into \begin{math} \left\lvert \xi \right\rvert < r, \
r \leq \left\lvert \xi \right\rvert \leq l, \ \left\lvert \xi \right\rvert > l \end{math}. The
first and last contributions on a fixed compact set are bounded by \begin{math} Cr^{2 - 2 s}
\end{math} and \begin{math} Cl^{-2 s} \end{math} for \begin{math} 0 < r < 1 < l \end{math}.
The middle integrals converge uniformly. Hence \begin{math} E_{j} \to E \end{math} locally
uniformly.

By \eqref{coarse} a subsequence of the corrections converges locally uniformly to a function
\begin{math} \Phi^{*} \end{math} obeying the same bound. All terms of the corresponding
\begin{math} F_{*, j} \end{math} then converge locally uniformly, including the moment and the
lift, which only involve a fixed strip. They are bounded by \begin{math} CM_{0} \end{math}
throughout space. By \eqref{kernel} and \eqref{tailbound},
\begin{equation*}
    \int_{\left\lvert \xi \right\rvert > l} \left\lparen \left\lvert G \left\lparen \xi
        \right\rparen \right\rvert + \left\lvert \nabla G \left\lparen \xi \right\rparen
        \right\rvert \right\rparen \left\lvert F_{*, j} \left\lparen X - \xi \right\rparen
        \right\rvert \,d \xi \leq C l^{-2 s} M_{0} \left\lparen X \right\rparen .
\end{equation*}
It follows that \begin{math} \Phi^{*} \end{math} solves \eqref{proj} for \begin{math} h
\end{math} and the convergence holds with one derivative. Two solutions with this bound have
difference bounded in the \begin{math} M_{0} \end{math} norm by \begin{math} C \left\lVert
M_{0} \right\rVert_{\infty} \end{math} times its own norm by Lemma~\ref{innerinverse} with
\begin{math} \eta = 1 \end{math}. Thus \begin{math} \Phi^{*} = \Phi \left\lparen h
\right\rparen \end{math} and the whole sequence converges. Finally, to differentiate the
moment in a tangent direction \begin{math} \tau \end{math} we use
\begin{equation*}
    \partial_{\tau} \left\lparen P_{h_{j}} \Phi \left\lparen h_{j} \right\rparen \right\rparen
        \left\lparen p \right\rparen = \int_{-1}^{1} \psi \left\lparen z \right\rparen \nabla
        \Phi \left\lparen h_{j} \right\rparen \left\lparen X_{j} \left\lparen p, z
        \right\rparen \right\rparen \cdot \partial_{\tau} X_{j} \left\lparen p, z
        \right\rparen \,dz .
\end{equation*}
Both factors in the integrand converge uniformly for \begin{math} p \end{math} in compact
sets. This proves the asserted convergence of the moments.

\medskip\noindent\emph{Existence for a finite truncation.}
Use the Banach space of functions in the stated symmetry class with finite norm \eqref{ball}.
It is complete by local convergence of a Cauchy sequence and of its derivatives along the
fixed field \begin{math} V \end{math}. For fixed \begin{math} \varepsilon, K \end{math} define
on its closed unit ball
\begin{equation}
    \label{compact} \mathcal{T}_{K} \left\lparen h \right\rparen = J^{-1}_{\mathrm{fast}}
        \bigl\lbrack \chi \left\lparen R/K \right\rparen A_{s}^{-1} P \Phi \left\lparen h
        \right\rparen \bigr\rbrack .
\end{equation}
For the inverse we use Lemma~\ref{fast} after dilation with \begin{math} d = \delta
\end{math}. Its argument, which we denote by \begin{math} g \end{math}, is compactly
supported. Let us first check the oddness of \begin{math} g \end{math}. If \begin{math} S
\end{math} interchanges the blocks and reverses the last coordinate, then
\begin{align*}
    \nu \left\lparen Sp \right\rparen & = - S \nu \left\lparen p \right\rparen, & f
        \left\lparen Sp \right\rparen & = Sf \left\lparen p \right\rparen, \\
    n \left\lparen Sp \right\rparen & = - Sn \left\lparen p \right\rparen, & X \left\lparen
        Sp, - z \right\rparen & = S X \left\lparen p, z \right\rparen .
\end{align*}
The layer, its error and the lift \begin{math} I Jh \end{math} are odd under \begin{math} S
\end{math}, while the potential is even. By uniqueness, first in the exterior problem and then
in the interior problem after substitution, we obtain \begin{math} \Phi \left\lparen SX
\right\rparen = - \Phi \left\lparen X \right\rparen \end{math}. Since \begin{math} \psi
\end{math} is even we have
\begin{equation*}
    P \Phi \left\lparen Sp \right\rparen = \int \psi \left\lparen - z \right\rparen \Phi
        \left\lparen S X \left\lparen p, z \right\rparen \right\rparen \,dz = - P \Phi
        \left\lparen p \right\rparen .
\end{equation*}
The radial cutoff preserves this relation, as does the inverse by uniqueness. For rotations of
either block the argument is the same with no change of sign.

Keep \begin{math} K \end{math} and \begin{math} \varepsilon \end{math} fixed. The two data
\begin{math} g, Vg \end{math} vanish outside a common compact set. For the second one we have
\begin{equation*}
    Vg = A_{s}^{-1} \left\lbrace \frac{VR}{K} \chi^{\prime} \left\lparen R/K \right\rparen P
        \Phi + \chi \left\lparen R/K \right\rparen P \Phi_{1} \right\rbrace .
\end{equation*}
In differentiating the last moment once we need only \begin{math} \nabla \Phi_{1} \end{math}
and one derivative of the fiber map. Thus \eqref{coarse} and \eqref{coarse1} give a uniform
Lipschitz bound for both data. They are precompact in \begin{math} C^{\alpha} \end{math} and,
by the local convergence just proved and interpolation, depend continuously on \begin{math} h
\end{math} in that topology.

We explain why convergence of these two data implies convergence of the outputs in the full
norm \eqref{ball}. For differences write \begin{math} Ju = g \end{math} and denote by
\begin{math} a_{0} \end{math} the sum of the two \begin{math} C^{\alpha} \end{math} norms of
the data differences. Lemma~\ref{fast} and the interior estimates give
\begin{equation*}
    \left\lvert u \right\rvert_{2, \alpha;p} \leq C_{\varepsilon, K} a_{0} D^{-2 - \delta},
        \qquad \left\lvert Vu \right\rvert \leq C_{\varepsilon, K} a_{0} D^{-3 - \delta}.
\end{equation*}
In particular \begin{math} Vu \end{math} is already in the fast supremum class. To estimate
its derivatives we use, in distributions,
\begin{equation*}
    J \left\lparen Vu \right\rparen = Vg + \left\lbrack J, V \right\rbrack u .
\end{equation*}
By \eqref{comm},
\begin{equation*}
    \left\lvert \left\lbrack J, V \right\rbrack u \right\rvert_{0, \alpha;p} \leq C \omega
        D^{-3} \left\lvert u \right\rvert_{2, \alpha;p} \leq C_{\varepsilon, K} a_{0} \omega
        D^{-5 - \delta}.
\end{equation*}
Adding the compactly supported term \begin{math} Vg \end{math} we thus get
\begin{equation*}
    \left\lvert J \left\lparen Vu \right\rparen \right\rvert_{0, \alpha;p} \leq
        C_{\varepsilon, K} a_{0} D^{-4 - \delta}.
\end{equation*}
We can apply Lemma~\ref{fast} a second time. Together with the interior estimates it gives
\begin{equation*}
    \left\lvert Vu \right\rvert_{2, \alpha;p} \leq C_{\varepsilon, K} a_{0} D^{-2 - \delta}.
\end{equation*}
The two estimates for \begin{math} u, Vu \end{math} prove compactness and continuity of
\eqref{compact} in the norm \eqref{ball}. At this point the constants may depend on
\begin{math} K \end{math}.

Let \begin{math} \mathcal{U} \end{math} be the open unit ball in \begin{math} \mathcal{X}
\end{math}. For the choices made after \eqref{smallh}, a fixed point of \begin{math} \tau
\mathcal{T}_{K} \end{math} on \begin{math} \partial \mathcal{U} \end{math} would solve
\eqref{hom} and would contradict the boundary estimate. The homotopy
\begin{equation*}
    \left\lbrack 0, 1 \right\rbrack \times \overline{\mathcal{U}} \longrightarrow \mathcal{X},
        \qquad \left\lparen \tau, h \right\rparen \longmapsto h - \tau \mathcal{T}_{K}
        \left\lparen h \right\rparen
\end{equation*}
is the identity minus a compact map. By homotopy invariance and normalization of the
Leray--Schauder degree,
\begin{equation*}
    \deg \left\lparen I - \mathcal{T}_{K}, \mathcal{U}, 0 \right\rparen = \deg \left\lparen I,
        \mathcal{U}, 0 \right\rparen = 1.
\end{equation*}
We obtain a height \begin{math} h_{K} \end{math} solving \eqref{hom} with \begin{math} \tau =
1 \end{math}. This height has fast decay for every fixed \begin{math} K \end{math} because it
is the image of the particular inverse in \eqref{compact}. The estimate for this decay may
deteriorate with \begin{math} K \end{math}. Only the bound in \begin{math} \mathcal{X}
\end{math} has been made independent of the truncation so far.

\medskip\noindent\emph{The power in the displacement estimate.}
We recover the power \begin{math} 2 s - 1 \end{math} up to one derivative by using the
supremum estimates on the two sources. Here is the Jacobi estimate needed for this step on the
undilated graph. For \begin{math} 0 < d < 1 \end{math} and invariant odd \begin{math} u
\end{math} for which the left side is finite, one has
\begin{align}
    & \sup_{p} \left\lparen \rho^{d - 1} \left\lvert u \right\rvert_{1, \alpha;p} + \rho^{2 +
        d} \left\lvert Vu \right\rvert_{1, \alpha;p} \right\rparen \nonumber \\
    & \hspace{10 mm} \leq C_{d} \sup_{p} \left\lparen \rho^{1 + d} \left\lvert J_{\Gamma} u
        \right\rvert + \rho^{4 + d} \left\lvert V \left\lparen J_{\Gamma} u \right\rparen
        \right\rvert \right\rparen .
    \label{pairbound}
\end{align}
We prove this for smooth functions and for functions with the regularity of the truncated
solutions. Let \begin{math} A \end{math} denote the supremum on the right of
\eqref{pairbound}, without the constant. We first prove
\begin{equation*}
    \sup_{p} \bigl\lparen \rho^{d - 1} \left\lvert u \right\rvert + \rho^{2 + d} \left\lvert
        Vu \right\rvert \bigr\rparen \leq C_{d} A .
\end{equation*}
Suppose this supremum is one for \begin{math} u = u_{j} \end{math} with \begin{math} A = A_{j}
\to 0 \end{math}. Lemma~\ref{slow} yields
\begin{equation*}
    \sup_{p} \rho^{d - 1} \left\lvert u_{j} \right\rvert \longrightarrow 0 .
\end{equation*}
Fix \begin{math} p_{0} > \frac{8}{1 - \alpha} \end{math} and take concentric scaled patches
\begin{math} U^{\prime \prime} \Subset U^{\prime} \Subset U \end{math} with \begin{math} \rho
\end{math} evaluated at the center. All Sobolev norms below are in the scaled coordinates. By
the interior estimate
\begin{equation*}
    \left\lVert u_{j} \right\rVert_{W^{2, p_{0}} \lparen U^{\prime} \rparen} \leq C
        \left\lparen \left\lVert u_{j} \right\rVert_{\infty;U} + \rho^{2} \left\lVert
        J_{\Gamma} u_{j} \right\rVert_{\infty;U} \right\rparen = o \left\lparen \rho^{1 - d}
        \right\rparen .
\end{equation*}
By \eqref{comm} and the definition of \begin{math} A_{j} \end{math},
\begin{align*}
    \left\lVert J_{\Gamma} \left\lparen Vu_{j} \right\rparen \right\rVert_{L^{p_{0}} \lparen
        U^{\prime} \rparen} & \leq C A_{j} \rho^{-4 - d} + C \rho^{-5} \left\lVert u_{j}
        \right\rVert_{W^{2, p_{0}} \lparen U^{\prime} \rparen} \\
    & = o \left\lparen \rho^{-4 - d} \right\rparen .
\end{align*}
For global functions Lemma~\ref{fast} also gives
\begin{equation*}
    \sup_{p} \rho^{2 + d} \left\lvert b \right\rvert \leq C_{d} \sup_{p} \rho^{4 + d}
        \left\lVert J_{\Gamma} b \right\rVert_{L^{p_{0}} \lparen U^{\prime}_{p} \rparen} .
\end{equation*}
Indeed in the contradiction argument on the whole graph the scaled \begin{math} W^{2, p_{0}}
\end{math} estimates give local uniform convergence. The right hand sides tend to zero in
distributions. There is no boundary and the same three homogeneous limits are excluded.
Applied to \begin{math} b = Vu_{j} \end{math} this gives \begin{math} \sup_{p} \rho^{2 + d}
\left\lvert Vu_{j} \right\rvert \to 0 \end{math}, a contradiction.

With the supremum estimate proved we return to \begin{math} u \end{math}. Applying the
interior estimate once more we have
\begin{align*}
    \left\lVert u \right\rVert_{W^{2, p_{0}} \lparen U^{\prime} \rparen} & \leq C A \rho^{1 -
        d}, \\
    \rho^{2} \left\lVert \left\lbrack J_{\Gamma}, V \right\rbrack u \right\rVert_{L^{p_{0}}
        \lparen U^{\prime} \rparen} & \leq C \rho^{-3} \left\lVert u \right\rVert_{W^{2,
        p_{0}} \lparen U^{\prime} \rparen} \leq C A \rho^{-2 - d}.
\end{align*}
Applying the interior estimate to \begin{math} Vu \end{math} gives
\begin{equation*}
    \left\lVert Vu \right\rVert_{W^{2, p_{0}} \lparen U^{\prime \prime} \rparen} \leq C
        \bigl\lparen \left\lVert Vu \right\rVert_{\infty;U^{\prime}} + \rho^{2} \left\lVert V
        \left\lparen J_{\Gamma} u \right\rparen \right\rVert_{\infty;U^{\prime}} + C A
        \rho^{-2 - d} \bigr\rparen \leq C A \rho^{-2 - d}.
\end{equation*}
In dimension eight the chosen exponent gives \begin{math} 1 - \frac{8}{p_{0}} > \alpha
\end{math}. In particular the bound for \begin{math} Vu \end{math} in \eqref{pairbound} uses
no H\"older seminorm of \begin{math} V \left\lparen J_{\Gamma} u \right\rparen \end{math}.
This is what permits the choice \begin{math} d = 2 s - 1 \end{math} below.

For each finite truncation the left side is finite with \begin{math} d = \gamma \end{math}.
Indeed the selected height has fast decay with two scaled derivatives and its directional
derivative has the corresponding extra inverse radius at infinity. For \begin{math} u
\left\lparen x \right\rparen = \varepsilon h \left\lparen x/ \varepsilon \right\rparen
\end{math} one has
\begin{equation*}
    J_{\Gamma} u = \varepsilon^{-1} b_{0} \left\lparen x/ \varepsilon \right\rparen, \qquad V
        \left\lparen J_{\Gamma} u \right\rparen = \varepsilon^{-2} b_{1} \left\lparen x/
        \varepsilon \right\rparen .
\end{equation*}
In particular, by \eqref{sharp}, \eqref{tables} and \begin{math} \rho = \varepsilon D
\end{math},
\begin{align*}
    \rho^{1 + \gamma} \varepsilon^{-1} N_{0} \left\lparen x/ \varepsilon \right\rparen & =
        B_{*} \varepsilon^{\gamma}, \\
    \rho^{4 + \gamma} \varepsilon^{-2} N_{1} \left\lparen x/ \varepsilon \right\rparen & =
        B_{*} \varepsilon^{\gamma} .
\end{align*}
Both terms in \eqref{pairbound} are therefore controlled with the same power of \begin{math}
\varepsilon \end{math}. In the original variables we get
\begin{equation*}
    \sup_{x} \left\lparen \rho^{\gamma - 1} \left\lvert u \right\rvert_{1, \alpha;x} + \rho^{2
        + \gamma} \left\lvert Vu \right\rvert_{1, \alpha;x} \right\rparen \leq C B_{*}
        \varepsilon^{\gamma} .
\end{equation*}
This is \eqref{claim}, uniformly in \begin{math} K \end{math}. Estimate \eqref{claim2} is the
original ball estimate.

\medskip\noindent\emph{Removing the truncation.}
Keep \begin{math} \varepsilon \end{math} fixed and take \begin{math} K \to \infty \end{math}.
The bounds independent of \begin{math} K \end{math} yield, on a common subsequence,
\begin{equation*}
    h_{K} \longrightarrow h, \qquad Vh_{K} \longrightarrow Vh \qquad\text{in }C^{2,
        \alpha^{\prime}}_{\mathrm{loc}} \left\lparen \Gamma_{\varepsilon} \right\rparen \quad
        \left\lparen 0 < \alpha^{\prime} < \alpha \right\rparen .
\end{equation*}
The second limit is the derivative of the first along the fixed flow. The estimates with
exponent \begin{math} \alpha \end{math} pass to the limit by lower semicontinuity. We use here
only the a priori estimates independent of \begin{math} K \end{math}. By the local convergence
proved before \eqref{compact},
\begin{equation*}
    P_{h_{K}} \Phi \left\lparen h_{K} \right\rparen \longrightarrow P_{h} \Phi \left\lparen h
        \right\rparen \qquad\text{in } C^{1}_{\mathrm{loc}} \left\lparen \Gamma_{\varepsilon}
        \right\rparen .
\end{equation*}
On any compact subset of \begin{math} \Gamma_{\varepsilon} \end{math} the cutoff equals one
for large \begin{math} K \end{math}. Passing to the limit in the height equation gives
\begin{equation*}
    A_{s} Jh \left\lparen p \right\rparen = P \Phi \left\lparen h \right\rparen \left\lparen p
        \right\rparen, \qquad \mathcal{S} \left\lparen B + \Phi \right\rparen = I \bigl\lparen
        A_{s} Jh - P \Phi \left\lparen h \right\rparen \bigr\rparen = 0 .
\end{equation*}
One can also check the equation without passing the fractional Laplacian through the limit.
For \begin{math} u_{K} = B_{K} + \Phi \left\lparen h_{K} \right\rparen \end{math}, the
residual is exactly
\begin{equation*}
    \mathcal{S} \left\lparen u_{K} \right\rparen = I_{h_{K}} \bigl\lbrack \left\lparen \chi
        \left\lparen R/K \right\rparen - 1 \right\rparen P_{h_{K}} \Phi \left\lparen h_{K}
        \right\rparen \bigr\rbrack .
\end{equation*}
Its support leaves every compact subset of the ambient space by the bound on the parameters of
the fibers above. For any compactly supported smooth test function \begin{math} \zeta
\end{math} we thus have
\begin{equation*}
    \int_{\mathbb{R}^{9}} \bigl\lbrack u_{K} \left\lparen - \Delta \right\rparen^{s} \zeta +
        \left\lparen u_{K}^{3} - u_{K} \right\rparen \zeta \bigr\rbrack \,dX = 0
\end{equation*}
for all sufficiently large \begin{math} K \end{math}. Pass to the limit using the uniform
supremum bound and \begin{math} \left\lparen - \Delta \right\rparen^{s} \zeta \in L^{1}
\end{math}.
\end{proof}

The estimates and existence assertions of Proposition~\ref{stepthree} are proved. We point out
the order in which the parameters have been chosen. First \begin{math} s \end{math} and hence
\begin{math} \gamma, \alpha, \delta \end{math} are fixed. The charts, tube width and normal
cutoff in the phase can be fixed using the geometry of \begin{math} \Gamma \end{math}. Next
the width \begin{math} L \end{math} in the splitting is fixed using the bounded inverse, and
the radii of the two balls for the gluing are chosen. The estimate \eqref{smallh} fixes
\begin{math} B_{*} \end{math} and an upper bound for \begin{math} \varepsilon \end{math}. For
every fixed \begin{math} \varepsilon \end{math} below this upper bound we have finally let
\begin{math} K \end{math} tend to infinity. In particular \begin{math} \lambda \end{math}
tends to one on every compact set before we study the expansion as \begin{math} \varepsilon
\end{math} tends to zero.

\section{Vertical monotonicity and the level sets}\label{mono}
\begin{proof}[Conclusion of the proof of Theorem~\ref{main}]
Let \begin{math} u = B + \Phi \end{math} be the solution given by
Proposition~\ref{heightprop}. By interior regularity \cite{CaS1,ROS} it is smooth with uniform
bounds for the derivatives of every fixed order. Here we may also argue directly from the
equation
\begin{equation*}
    u = G* \left\lparen 3 u - u^{3} \right\rparen, \qquad \nabla \partial^{\beta} u = \nabla
        G* \partial^{\beta} \left\lparen 3 u - u^{3} \right\rparen .
\end{equation*}
Since \begin{math} \nabla G \in L^{1} \end{math}, induction on \begin{math} \left\lvert \beta
\right\rvert \end{math} gives the bounds. We shall use them for translates of \begin{math} u
\end{math} whose centers go to infinity.

\medskip\noindent\emph{The sign of the vertical derivative.}
We first show that \begin{math} u \end{math} is increasing in the strip. Take \begin{math} L
\end{math} large and fixed, so that by \eqref{layer} and \eqref{coarse}
\begin{equation*}
    3 u^{2} - 1 \geq c_{0} > 0 \qquad\text{outside } \left\lvert d \right\rvert \leq L .
\end{equation*}
In the strip we have
\begin{align*}
    \partial_{9} B & = q \left\lparen d \right\rparen \,n \cdot e_{9}, \qquad n \cdot e_{9}
        \geq c \omega, \\
    \left\lvert \partial_{9} \Phi \right\rvert & \leq \left\lvert \Phi_{1} \right\rvert +
        \left\lvert T - e_{9} \right\rvert \, \left\lvert \nabla \Phi \right\rvert \leq C
        \omega m \left\lparen D^{-2} + D^{-1} \right\rparen = o \left\lparen \omega
        \right\rparen
\end{align*}
by \eqref{Tbounds}, \eqref{coarse} and \eqref{coarse1}. These estimates hold for the limiting
projected solution. The factor \begin{math} \omega \end{math} tends to zero at infinity. To
compare the two derivatives we divide by this same factor, obtaining
\begin{equation*}
    \inf_{\left\lvert d \right\rvert \leq L} \frac{\partial_{9} u}{\omega} \geq c \min_{
        \left\lbrack - L, L \right\rbrack } q - o \left\lparen 1 \right\rparen > 0
\end{equation*}
for \begin{math} \varepsilon \end{math} sufficiently small, since \begin{math} q = w^{\prime}
> 0 \end{math}.

Set \begin{math} v = \partial_{9} u \end{math}. Differentiating the equation gives
\begin{equation*}
    \left\lparen - \Delta \right\rparen^{s} \left\lparen \partial_{9} u \right\rparen +
        \left\lparen 3 u^{2} - 1 \right\rparen \partial_{9} u = 0 .
\end{equation*}
If \begin{math} \inf v < 0 \end{math} take \begin{math} X_{j} \end{math} such that
\begin{math} v \left\lparen X_{j} \right\rparen \to \inf v \end{math}. We have shown that
\begin{math} \partial_{9} u \end{math} is positive throughout the strip, so for large
\begin{math} j \end{math}
\begin{equation*}
    3 u \left\lparen X_{j} \right\rparen^{2} - 1 \geq c_{0}, \qquad v \left\lparen X_{j}
        \right\rparen < 0 .
\end{equation*}
After passage to a subsequence we have
\begin{equation*}
    u \left\lparen X_{j} + x \right\rparen \longrightarrow u_{\infty} \left\lparen x
        \right\rparen, \qquad v_{j} \left\lparen x \right\rparen = v \left\lparen X_{j} + x
        \right\rparen \longrightarrow v_{\infty} \left\lparen x \right\rparen
\end{equation*}
smoothly on compact sets. In particular
\begin{equation*}
    v_{\infty} \left\lparen 0 \right\rparen = \min v_{\infty} < 0, \qquad 3 u_{\infty}
        \left\lparen 0 \right\rparen^{2} - 1 \geq c_{0} .
\end{equation*}
To pass to the limit in the fractional Laplacian, fix \begin{math} 0 < r < 1 < M \end{math}
and use the symmetric numerator
\begin{equation*}
    2 v_{j} \left\lparen x \right\rparen - v_{j} \left\lparen x + \xi \right\rparen - v_{j}
        \left\lparen x - \xi \right\rparen .
\end{equation*}
The parts of the integral over \begin{math} \left\lvert \xi \right\rvert < r \end{math} and
\begin{math} \left\lvert \xi \right\rvert > M \end{math} are bounded respectively by
\begin{equation*}
    C \left\lVert \nabla^{2} v_{j} \right\rVert_{\infty} r^{2 - 2 s}, \qquad C \left\lVert
        v_{j} \right\rVert_{\infty} M^{-2 s}.
\end{equation*}
On the intervening annulus we can pass to the limit directly. Letting \begin{math} r \to 0
\end{math}, \begin{math} M \to \infty \end{math} we therefore obtain
\begin{equation*}
    0 = \left\lparen - \Delta \right\rparen^{s} v_{\infty} \left\lparen 0 \right\rparen +
        \left\lparen 3 u_{\infty} \left\lparen 0 \right\rparen^{2} - 1 \right\rparen
        v_{\infty} \left\lparen 0 \right\rparen < 0,
\end{equation*}
where we used
\begin{equation*}
    \left\lparen - \Delta \right\rparen^{s} v_{\infty} \left\lparen 0 \right\rparen = c_{9, s}
        \int_{\mathbb{R}^{9}} \frac{v_{\infty} \lparen 0 \rparen - v_{\infty} \lparen y
        \rparen}{\left\lvert y \right\rvert^{9 + 2 s}}\,dy \leq 0 .
\end{equation*}
Here the integral is absolutely convergent at zero because the gradient vanishes there. Thus
\begin{math} v \geq 0 \end{math}. At an actual zero of \begin{math} v \end{math} the same
integral would be strictly negative, since \begin{math} v \end{math} is positive on the strip.
This proves \begin{math} \partial_{9} u > 0 \end{math} in \begin{math} \mathbb{R}^{9}
\end{math}.
\medskip\noindent\emph{The two limits.}
Let \begin{math} X^{\prime} \end{math} range in a compact set, say \begin{math} \left\lvert
X^{\prime} \right\rvert \leq M \end{math}. We claim that for fixed \begin{math} \varepsilon
\end{math} the transition tube meets this cylinder only at bounded heights. Indeed if
\begin{math} X = f \left\lparen p \right\rparen + zn \left\lparen p \right\rparen \end{math}
with \begin{math} \left\lvert z \right\rvert \leq 2 \kappa D \left\lparen X \right\rparen
\end{math},
\begin{equation*}
    \left\lvert p^{\prime} \right\rvert \leq M + \left\lvert h \left\lparen p \right\rparen
        \right\rvert + 2 \kappa D \left\lparen X \right\rparen \leq M + \left\lparen \sup m
        \right\rparen \left\lparen \varepsilon^{-1} + \left\lvert p^{\prime} \right\rvert
        \right\rparen + 2 \kappa \left\lparen \varepsilon^{-1} + M \right\rparen .
\end{equation*}
This bounds \begin{math} \left\lvert p^{\prime} \right\rvert \end{math} and hence \begin{math}
\left\lvert p_{9} \right\rvert = \varepsilon^{-1} \left\lvert F \left\lparen \varepsilon
p^{\prime} \right\rparen \right\rvert \end{math}. Since \begin{math} \left\lvert X_{9} - p_{9}
\right\rvert \leq \left\lvert h \left\lparen p \right\rparen \right\rvert + \left\lvert z
\right\rvert \end{math}, the claim follows. The bound holds also with \begin{math} h
\end{math} replaced by \begin{math} \lambda h \end{math} for \begin{math} 0 \leq \lambda \leq
1 \end{math}. The signs at the two ends are therefore the original signs.

Let \begin{math} \sigma = 1 \end{math} or \begin{math} - 1 \end{math} and let \begin{math} U
\end{math} be any local limit of \begin{math} u \left\lparen \, \cdot + \sigma t_{j} e_{9}
\right\rparen \end{math} as \begin{math} t_{j} \to + \infty \end{math}. The preceding
observation and \eqref{coarse} give
\begin{equation*}
    \left\lvert U - \sigma \right\rvert \leq C B_{*} \varepsilon^{1 + \delta} \qquad\text{in }
        \mathbb{R}^{9}.
\end{equation*}
Subtracting the equation for the constant \begin{math} \sigma \end{math} we find
\begin{equation*}
    \left\lparen - \Delta \right\rparen^{s} \left\lparen U - \sigma \right\rparen +
        \left\lparen U^{2} + \sigma U \right\rparen \left\lparen U - \sigma \right\rparen = 0
        .
\end{equation*}
The coefficient \begin{math} U^{2} + \sigma U \end{math} is bounded below by a positive
constant. Applying the same argument with translates to \begin{math} U - \sigma \end{math} and
\begin{math} \sigma - U \end{math} gives \begin{math} U = \sigma \end{math}. We conclude that
\begin{equation*}
    \lim_{t \to \pm \infty} u \left\lparen x^{\prime}, t \right\rparen = \pm1
\end{equation*}
locally uniformly in \begin{math} x^{\prime} \end{math}.

\medskip\noindent\emph{The zero set.}
Along the normal at \begin{math} f \left\lparen p \right\rparen \end{math} we have, for
\begin{math} \left\lvert z \right\rvert \leq L \end{math},
\begin{equation*}
    \frac{d}{dz} u \left\lparen f \left\lparen p \right\rparen + zn \left\lparen p
        \right\rparen \right\rparen = q \left\lparen z \right\rparen + \nabla \Phi
        \left\lparen f \left\lparen p \right\rparen + zn \left\lparen p \right\rparen
        \right\rparen \cdot n \left\lparen p \right\rparen > 0
\end{equation*}
by \eqref{coarse}. At the endpoints the solution has opposite signs. There is exactly one zero
\begin{math} z = \zeta \left\lparen p \right\rparen \end{math} on this segment. It satisfies
\begin{equation*}
    w \left\lparen \zeta \left\lparen p \right\rparen \right\rparen + \Phi \left\lparen f
        \left\lparen p \right\rparen + \zeta \left\lparen p \right\rparen n \left\lparen p
        \right\rparen \right\rparen = 0 .
\end{equation*}
Fix \begin{math} r > 0 \end{math} small enough that \begin{math} \min_{ \left\lbrack - r, r
\right\rbrack } q > 3 q \left\lparen 0 \right\rparen /4 \end{math}. In this interval the
derivative on the fiber is at least \begin{math} \frac{q \lparen 0 \rparen}{2} \end{math} for
small \begin{math} \varepsilon \end{math}. Outside it \begin{math} \left\lvert B \right\rvert
\geq w \left\lparen r \right\rparen > 0 \end{math} by \eqref{layer}. It follows from
\eqref{coarse} that all zeros have \begin{math} \left\lvert d \right\rvert < r \end{math} and
\begin{equation*}
    \left\lvert \zeta \left\lparen p \right\rparen \right\rvert \leq \frac{2}{q \lparen 0
        \rparen} \left\lvert \Phi \left\lparen f \left\lparen p \right\rparen \right\rparen
        \right\rvert \leq C M_{0} \left\lparen p \right\rparen .
\end{equation*}
Differentiating in a unit tangent direction \begin{math} \tau \end{math} we obtain
\begin{equation*}
    \partial_{\tau} \zeta = - \frac{\nabla \Phi \cdot \left\lparen \partial_{\tau} f +
        \zeta\,\partial_{\tau} n \right\rparen} {q \lparen \zeta \rparen + \nabla \Phi \cdot
        n}.
\end{equation*}
All quantities on the right are evaluated at the zero on the fiber or at its base point
\begin{math} p \end{math}. We conclude that
\begin{equation*}
    \left\lvert \zeta \left\lparen p \right\rparen \right\rvert + \left\lvert \nabla \zeta
        \left\lparen p \right\rparen \right\rvert \leq C M_{0} \left\lparen p \right\rparen .
\end{equation*}
Thus in the original coordinates the zero set is parametrized by
\begin{equation*}
    x \longmapsto x + k_{\varepsilon} \left\lparen x \right\rparen \nu \left\lparen x
        \right\rparen + \varepsilon \zeta \left\lparen x/ \varepsilon \right\rparen n
        \left\lparen x/ \varepsilon \right\rparen, \qquad x \in \Gamma .
\end{equation*}
Upon differentiation of the last term the factor \begin{math} \varepsilon \end{math} cancels.
The bound just proved and \begin{math} \left\lvert \nabla n \right\rvert \leq \frac{C}{D}
\end{math} give convergence of this term to zero in \begin{math} C^{1} \end{math} on compact
subsets.

Finally the symmetry gives \begin{math} u \left\lparen 0 \right\rparen = 0 \end{math}. If
one-dimensional solutions occurred for a sequence \begin{math} \varepsilon_{j} \to 0
\end{math}, strict monotonicity would make their rescaled zero sets hyperplanes through the
origin. Let \begin{math} \nu_{j} \end{math} be unit normals to them and pass to a subsequence
with \begin{math} \nu_{j} \to \nu_{*} \end{math}. For each \begin{math} x \in \Gamma
\end{math} the parametrization above gives a point \begin{math} x_{j} \end{math} in the
corresponding hyperplane with \begin{math} x_{j} \to x \end{math}. Thus
\begin{equation*}
    x \cdot \nu_{*} = \lim_{j \to \infty} x_{j} \cdot \nu_{j} = 0 \qquad\text{for all }x \in
        \Gamma,
\end{equation*}
contrary to the choice of \begin{math} \Gamma \end{math}.
\end{proof}

For \begin{math} m \geq 1 \end{math} put
\begin{equation*}
    u_{m} \left\lparen x^{\prime}, y, t \right\rparen = u \left\lparen x^{\prime}, t
        \right\rparen, \qquad \left\lparen x^{\prime}, y, t \right\rparen \in \mathbb{R}^{8}
        \times \mathbb{R}^{m} \times \mathbb{R} .
\end{equation*}
This preserves strict monotonicity in the last coordinate and the zero set is still nonplanar.
To check the equation we integrate in the additional variables in the symmetric difference
formula, using
\begin{equation*}
    c_{9 + m, s} \int_{\mathbb{R}^{m}} \frac{d \eta} {\left\lparen \left\lvert \xi
        \right\rvert^{2} + \left\lvert \eta \right\rvert^{2} \right\rparen^{\lparen 9 + m + 2
        s \rparen /2}} = c_{9, s} \left\lvert \xi \right\rvert^{-9 - 2 s}.
\end{equation*}
The symmetric difference is bounded by \begin{math} C \min \left\lparen \left\lvert \xi
\right\rvert^{2}, 1 \right\rparen \end{math}, justifying the integration in this order.

\section{The first normal displacement}\label{leading}
For the existence proof we only needed a bound for the contribution of points far from the
layer under consideration. We now compute the term these points give in the equation for
\begin{math} h \end{math}. In this computation the two small quantities which we have to
compare are \begin{math} \varepsilon^{2 s} \end{math}, the size of the error, and \begin{math}
\varepsilon^{2 s - 1} \end{math}, the size of the displacement in the original coordinates.

\subsection{The integral on the minimal graph}
Use macroscopic coordinates on \begin{math} \Gamma \end{math} and let \begin{math}
\sigma_{\Gamma} \end{math} be one above this graph and minus one below. Define
\begin{equation}
    \label{force} \mathcal{F}_{s, \Gamma} \left\lparen x \right\rparen = c_{9, s} \lim_{\eta
        \downarrow 0} \int_{\left\lvert Y - x \right\rvert > \eta} \frac{\operatorname{sign}
        \left\lparen \lparen Y - x \rparen \cdot \nu \lparen x \rparen \right\rparen -
        \sigma_{\Gamma} \lparen Y \rparen} {\left\lvert Y - x \right\rvert^{9 + 2 s}}\,dY .
\end{equation}
We explain why the concentric truncation in \eqref{force} has a limit. Take orthonormal
coordinates \begin{math} \left\lparen v, t \right\rparen \end{math} centered at \begin{math} x
\end{math}, with last direction \begin{math} \nu \left\lparen x \right\rparen \end{math}, and
write \begin{math} \Gamma \end{math} locally as \begin{math} t = g_{x} \left\lparen v
\right\rparen \end{math}. The two sign functions are \begin{math} \operatorname{sign}t
\end{math} and \begin{math} \operatorname{sign} \left\lparen t - g_{x} \left\lparen v
\right\rparen \right\rparen \end{math}. For each fixed \begin{math} v \end{math} and each
continuous test function \begin{math} a \end{math} of compact support one has
\begin{equation*}
    \int_{\mathbb{R}} \bigl\lbrack \operatorname{sign}t - \operatorname{sign} \left\lparen t -
        g_{x} \left\lparen v \right\rparen \right\rparen \bigr\rbrack a \left\lparen t
        \right\rparen \,dt = 2 \int_{0}^{g_{x} \lparen v \rparen} a \left\lparen t
        \right\rparen \,dt .
\end{equation*}
For a smooth radial cutoff \begin{math} \theta \end{math} supported in the chart away from
zero the local contribution, divided by \begin{math} c_{9, s} \end{math}, is thus
\begin{equation}
    \label{forcechart} 2 \int_{\mathbb{R}^{8}} \int_{0}^{g_{x} \lparen v \rparen} \frac{\theta
        \left\lparen \left\lparen \left\lvert v \right\rvert^{2} + t^{2} \right\rparen^{1/2}
        \right\rparen}{\left\lparen \left\lvert v \right\rvert^{2} + t^{2}
        \right\rparen^{\lparen 9 + 2 s \rparen /2}}\,dt\,dv .
\end{equation}
The inner integral is oriented. In particular a positive \begin{math} g_{x} \left\lparen v
\right\rparen \end{math} gives a positive contribution. On a shell of radius \begin{math} l
\ll 1 \end{math} we have
\begin{equation*}
    g_{x} \left\lparen v \right\rparen = \frac{1}{2} v^{\mathrm{t}} A \left\lparen x
        \right\rparen v + O \left\lparen l^{3} \right\rparen, \qquad \left\lvert g_{x}
        \left\lparen v \right\rparen \right\rvert \leq C l^{2}.
\end{equation*}
Write \begin{math} K_{l} \left\lparen v, t \right\rparen \end{math} for the integrand in
\eqref{forcechart} with the cutoff scaled to this shell. In the region of integration
\begin{math} \left\lvert v \right\rvert \asymp l \end{math}. The bounds
\begin{equation*}
    \left\lvert K_{l} \left\lparen v, 0 \right\rparen \right\rvert \leq C l^{-9 - 2 s}, \qquad
        \left\lvert K_{l} \left\lparen v, t \right\rparen - K_{l} \left\lparen v, 0
        \right\rparen \right\rvert \leq C \left\lvert t \right\rvert l^{-10 - 2 s}
\end{equation*}
allow us to replace \begin{math} g_{x} \end{math} by the quadratic polynomial and the kernel
by its value at \begin{math} t = 0 \end{math}. After integration in \begin{math} v \end{math}
the sum of the two errors is bounded by
\begin{equation*}
    C l^{8} l^{3} l^{-9 - 2 s} + C l^{8} l^{4} l^{-10 - 2 s} \leq C l^{2 - 2 s}.
\end{equation*}
At each tangential radius the remaining angular integral vanishes since
\begin{equation*}
    \int_{\mathbb{S}^{7}} \omega^{\mathrm{t}} A \left\lparen x \right\rparen \omega\,d \omega
        = \frac{\left\lvert \mathbb{S}^{7} \right\rvert}{8}\operatorname{tr}A \left\lparen x
        \right\rparen = 0.
\end{equation*}
Here \begin{math} \omega \end{math} denotes a unit tangent vector. For a sharp spherical
cutoff of radius \begin{math} l \end{math}, compare the two lower bounds for the tangential
radius. In the strip \begin{math} \left\lvert t \right\rvert \leq C l^{2} \end{math} we have
\begin{equation*}
    l - \sqrt{l^{2} - t^{2}} = \frac{t^{2}}{l + \sqrt{l^{2} - t^{2}}} \leq C l^{3} .
\end{equation*}
The extra error is at most
\begin{equation*}
    C l^{7} l^{3} l^{2} l^{-9 - 2 s} = C l^{3 - 2 s}.
\end{equation*}
We may therefore sum down to any inner radius and then let it tend to zero. More precisely,
for \begin{math} x \end{math} in a fixed compact subset of \begin{math} \Gamma \end{math} and
\begin{math} 0 < r < \eta \end{math} sufficiently small,
\begin{equation*}
    \left\lvert \int_{r < \left\lvert Y - x \right\rvert < \eta} \frac{\operatorname{sign}
        \left\lparen \lparen Y - x \rparen \cdot \nu \lparen x \rparen \right\rparen -
        \sigma_{\Gamma} \lparen Y \rparen} {\left\lvert Y - x \right\rvert^{9 + 2 s}}\,dY
        \right\rvert \leq C \eta^{2 - 2 s}.
\end{equation*}
This uniform bound and continuity of the integral outside radius \begin{math} \eta \end{math}
give existence and continuity of \eqref{force}. If we took absolute values before angular
integration, a single shell could contribute \begin{math} l^{1 - 2 s} \end{math}.

\subsection{Convergence of the displacements}

\begin{proposition}\label{first}
For the solutions just constructed let \begin{math} k_{\varepsilon} \left\lparen x
\right\rparen = \varepsilon h \left\lparen x/ \varepsilon \right\rparen \end{math}. Then
\begin{equation}
    \label{firstlimit} \varepsilon^{-\gamma} k_{\varepsilon} \longrightarrow k_{1}, \qquad
        A_{s} J_{\Gamma} k_{1} + 2 \mathcal{F}_{s, \Gamma} = 0 .
\end{equation}
The convergence holds locally in \begin{math} C^{1} \end{math} and \begin{math} W^{2, p}
\end{math} for every finite \begin{math} 1 < p < \infty \end{math}. The solution is selected
by oddness, the two rotational symmetries and
\begin{equation*}
    \left\lvert k_{1} \right\rvert \leq C \rho^{1 - \gamma}, \qquad \left\lvert Vk_{1}
        \right\rvert \leq C \rho^{-2 - \gamma}.
\end{equation*}
\end{proposition}
\begin{proof}
Fix \begin{math} B_{*} \end{math} and take \begin{math} \varepsilon_{j} \to 0 \end{math},
\begin{math} x_{j} = \varepsilon_{j} p_{j} \to x \end{math} in \begin{math} \Gamma \end{math}.
At index zero the weight in Lemma~\ref{blowup} satisfies
\begin{equation*}
    N_{0} \left\lparen p_{j} \right\rparen = B_{*} D \left\lparen p_{j} \right\rparen^{-1 -
        \gamma} = B_{*} \varepsilon_{j}^{2 s} \rho \left\lparen x_{j} \right\rparen^{-2 s}.
\end{equation*}
We can thus divide by \begin{math} \varepsilon_{j}^{2 s} \end{math} on the physical scale.
With this normalization \eqref{sharp} still gives bounded limits \begin{math} b, \varphi
\end{math} after removal of the truncation. Subtract the quadratic polynomial at the center as
in Section~\ref{physical} and restore its trace as in the proof of Lemma~\ref{blowup}. This
gives \begin{math} k \end{math} with \begin{math} \Delta k = b \end{math}. We shall show that
\begin{equation}
    \label{next} \varepsilon_{j}^{-2 s} E\ \longrightarrow \ \mathcal{D} k \left\lparen y, z
        \right\rparen + \mathcal{F}_{s, \Gamma} \left\lparen x \right\rparen
\end{equation}
locally uniformly in the physical coordinates about the chosen points. We are keeping
\begin{math} B_{*} \end{math} fixed. From Lemma~\ref{blowup} we use the local Taylor estimate
and compactness, independently of \eqref{contrseq}.

Fix \begin{math} \eta > 0 \end{math} small. In the tangent subtraction \eqref{planedifference}
use a radial cutoff equal to one up to radius \begin{math} \frac{\eta}{\varepsilon_{j}}
\end{math} and zero beyond \begin{math} \frac{2 \eta}{\varepsilon_{j}} \end{math}. Consider
first the part with the complementary cutoff. If \begin{math} X \end{math} is the observation
point and \begin{math} Y \end{math} denotes the macroscopic integration variable, the change
of scale gives
\begin{equation*}
    \varepsilon_{j}^{-2 s} \frac{\varepsilon_{j}^{-9}\,dY}{\left\lvert Y/\varepsilon_{j} - X
        \right\rvert^{9 + 2 s}} = \frac{dY}{\left\lvert Y - \varepsilon_{j} X \right\rvert^{9
        + 2 s}} .
\end{equation*}
For a bounded change of the observation coordinates we still have \begin{math} \varepsilon_{j}
X \to x \end{math}. By \eqref{macro} the moved normal tends to \begin{math} \nu \left\lparen x
\right\rparen \end{math}. Away from \begin{math} \Gamma \end{math} and its tangent plane at
\begin{math} x \end{math} the two terms in the numerator have the limits
\begin{align*}
    w \bigl\lparen \left\lparen Y/\varepsilon_{j} - f \left\lparen p \right\rparen
        \right\rparen \cdot n \left\lparen p \right\rparen \bigr\rparen &
        \longrightarrow\operatorname{sign} \left\lparen \left\lparen Y - x \right\rparen \cdot
        \nu \left\lparen x \right\rparen \right\rparen, \\
    B \left\lparen Y/\varepsilon_{j} \right\rparen & \longrightarrow \sigma_{\Gamma}
        \left\lparen Y \right\rparen,
\end{align*}
where \begin{math} p \end{math} is the footpoint parameter of \begin{math} X \end{math}. Since
the cutoff excludes a fixed neighborhood of \begin{math} x \end{math} in these variables,
dominated convergence gives the outer part of \eqref{force}.

For the inner integral we can still use \eqref{jetlimit} at index zero. Indeed \begin{math}
D_{j} \end{math} is comparable with \begin{math} \varepsilon_{j}^{-1} \end{math} and
\begin{math} B_{*} \end{math} is fixed. In the new normalization the two remainders satisfy
\begin{align*}
    \varepsilon_{j}^{-2 s} D_{j}^{-2} & \leq C \varepsilon_{j}^{2 - 2 s}, \\
    \varepsilon_{j}^{-2 s} m^{2} D_{j}^{-1} & \leq C B_{*}^{2} \varepsilon_{j}^{2 \delta -
        \gamma}.
\end{align*}
Both tend to zero since \begin{math} 2 \delta - \gamma = \gamma - 2 \alpha > 0 \end{math}.
Summing \eqref{dyads} from \begin{math} l_{0} \geq 1 \end{math} to \begin{math} \frac{2
\eta}{\varepsilon_{j}} \end{math} gives
\begin{equation*}
    C \varepsilon_{j}^{-2 s} D_{j}^{-2} \left\lparen \eta/\varepsilon_{j} \right\rparen^{1 -
        \gamma} + C B_{*} l_{0}^{\alpha - \gamma} \leq C \eta^{1 - \gamma} + C B_{*}
        l_{0}^{\alpha - \gamma}.
\end{equation*}
By radial symmetry the quadratic integral only sees the trace. For fixed \begin{math} z
\end{math} this trace, divided by \begin{math} \varepsilon_{j}^{2 s} \end{math}, is bounded by
\eqref{sharp}, \eqref{curv} and \eqref{tay}. In extending the quadratic integral to infinity
we therefore make an additional error bounded by
\begin{equation*}
    C \sum_{k \geq 0} \left\lparen 2^{k} \frac{\eta}{\varepsilon_{j}} \right\rparen^{-\gamma}
        \leq C \left\lparen \frac{\varepsilon_{j}}{\eta} \right\rparen^{\gamma} .
\end{equation*}
For fixed \begin{math} \eta \end{math} and \begin{math} l_{0} \end{math}, let \begin{math} j
\to \infty \end{math} as in \eqref{Elimit}. The error remaining in the expansion, including
the missing part of the integral on \begin{math} \Gamma \end{math}, is bounded in the limit by
\begin{equation*}
    C \bigl\lparen \eta^{1 - \gamma} + B_{*} l_{0}^{\alpha - \gamma} \bigr\rparen,
\end{equation*}
since \begin{math} 2 - 2 s = 1 - \gamma \end{math}. First take \begin{math} l_{0} \to \infty
\end{math} and then \begin{math} \eta \downarrow 0 \end{math}. This gives \eqref{next}. The
system in the limit is now
\begin{equation*}
    \Delta_{y} k = b, \qquad \left\lparen L + \psi P_{0} \right\rparen \varphi = \psi A_{s} b
        - \mathcal{D} k - \mathcal{F}_{s, \Gamma} \left\lparen x \right\rparen, \qquad A_{s} b
        = P_{0} \varphi.
\end{equation*}
Here \begin{math} x \end{math} is fixed. The new term disappears on every annulus of nonzero
tangential frequencies. As in Lemma~\ref{flatlimit}, \eqref{positive} gives constancy of the
moment and of \begin{math} b \end{math}, and \begin{math} \mathcal{D} k = Qb \end{math}. A
tangential translate of \begin{math} \varphi \end{math} solves the same flat problem, so
bounded uniqueness gives \begin{math} \varphi = \varphi \left\lparen z \right\rparen
\end{math}. Cancelling the two terms containing \begin{math} \psi \end{math} we obtain
\begin{equation*}
    \bigl\lparen \left\lparen - \partial_{zz} \right\rparen^{s} + 3 w^{2} - 1 \bigr\rparen
        \varphi = - Q b - \mathcal{F}_{s, \Gamma} \left\lparen x \right\rparen .
\end{equation*}
Pairing with \begin{math} q \end{math} and using \begin{math} \int q = 2 \end{math} gives
\begin{equation*}
    A_{s} b + 2 \mathcal{F}_{s, \Gamma} \left\lparen x \right\rparen = 0, \qquad b = -
        \frac{2}{A_{s}} \mathcal{F}_{s, \Gamma} \left\lparen x \right\rparen .
\end{equation*}
This determines \begin{math} b \end{math} after both the exterior and interior corrections
have been made.

We justify the pairing even though the last forcing is constant on the line. With \begin{math}
W_{0} = 3 \left\lparen 1 - w^{2} \right\rparen \end{math} put \begin{math} f_{0} = - Qb -
\mathcal{F}_{s, \Gamma} \left\lparen x \right\rparen \end{math}. Then
\begin{equation*}
    \varphi = G^{\lparen 1 \rparen}* \left\lparen W_{0} \varphi + f_{0} \right\rparen, \qquad
        q = G^{\lparen 1 \rparen}* \left\lparen W_{0} q \right\rparen .
\end{equation*}
Multiplying the first equation by \begin{math} W_{0} q \end{math} and using symmetry of
\begin{math} G^{\lparen 1 \rparen} \end{math} gives
\begin{equation*}
    \int W_{0} q \varphi = \int q \left\lparen W_{0} \varphi + f_{0} \right\rparen .
\end{equation*}
All the integrals are absolutely convergent since \begin{math} q, G^{\lparen 1 \rparen}
\end{math} are integrable and both \begin{math} \varphi, f_{0} \end{math} are bounded. This
proves \begin{math} \int q f_{0} = 0 \end{math} without a decay condition on the limiting
correction.

The exact change of scale is
\begin{equation*}
    J_{\Gamma} \left\lparen \varepsilon^{-\gamma} k_{\varepsilon} \right\rparen \left\lparen x
        \right\rparen = \varepsilon^{-1 - \gamma} Jh \left\lparen x/ \varepsilon \right\rparen
        = \varepsilon^{-2 s} b_{0} \left\lparen x/ \varepsilon \right\rparen .
\end{equation*}
Since \begin{math} x_{j} \to x \end{math} was arbitrary and \begin{math} \mathcal{F}_{s,
\Gamma} \end{math} is continuous, the convergence
\begin{equation*}
    J_{\Gamma} \left\lparen \varepsilon^{-\gamma} k_{\varepsilon} \right\rparen
        \longrightarrow - \frac{2}{A_{s}} \mathcal{F}_{s, \Gamma}
\end{equation*}
is locally uniform. By \eqref{macro} the displacements in this normalization are precompact in
\begin{math} C^{1} \end{math} on compact subsets. Applying interior estimates to differences
gives convergence along the same subsequences in \begin{math} W^{2, p}_{\mathrm{loc}}
\end{math} for every finite \begin{math} p > 1 \end{math}. Every limit satisfies
\eqref{firstlimit} and the two growth estimates in the statement. Apply Lemma~\ref{slow} with
\begin{math} d = \gamma \end{math} to the constant sequence given by the difference of two
limits. They coincide.

The conclusion identifies the limit even at points where it vanishes. In particular
\begin{math} k_{1} = 0 \end{math} on the diagonal by symmetry. The proof of nonplanarity in
Section~\ref{mono} used only convergence of the rescaled zero sets to \begin{math} \Gamma
\end{math}.
\end{proof}

There is a corresponding assertion about the actual zero set. If \begin{math} x = \varepsilon
p \end{math}, define \begin{math} \mathcal{Z}_{\varepsilon} \left\lparen x \right\rparen =
\varepsilon \left\lparen f \left\lparen p \right\rparen + \zeta \left\lparen p \right\rparen n
\left\lparen p \right\rparen \right\rparen \end{math} as in Section~\ref{mono}. It follows
from \eqref{sharp} and the equation for \begin{math} \zeta \end{math} that on compact subsets
of \begin{math} \Gamma \end{math},
\begin{equation*}
    \left\lvert \zeta \left\lparen p \right\rparen \right\rvert + \left\lvert
        \nabla_{\Gamma_{\varepsilon}} \zeta \left\lparen p \right\rparen \right\rvert \leq C
        \varepsilon^{2 s}.
\end{equation*}
Consequently
\begin{equation}
    \label{actualzero} \frac{\mathcal{Z}_{\varepsilon} \lparen x \rparen -
        x}{\varepsilon^{\gamma}} \longrightarrow k_{1} \left\lparen x \right\rparen \nu
        \left\lparen x \right\rparen \qquad\hbox{in }C^{1}_{\mathrm{loc}} \left\lparen \Gamma
        \right\rparen .
\end{equation}
For the derivative of the last term the factor \begin{math} \varepsilon \end{math} in front of
\begin{math} \zeta \end{math} cancels the inverse factor from the change of variables, leaving
\begin{math} O \left\lparen \varepsilon^{2 s - \gamma} \right\rparen \end{math}. Thus the
coefficient computed using the phase in Section~\ref{scheme} also describes an intrinsically
specified level set.

The estimates up to this point are global on \begin{math} \Gamma \end{math}.
Appendix~\ref{endapp} gives the corresponding limit of \begin{math} \mathcal{F}_{s, \Gamma}
\end{math} along the ends. In particular it justifies the scale \begin{math} \rho^{-2 s}
\end{math} in the equation for \begin{math} k_{1} \end{math} independently of the construction
of the layer.

\subsection{Comparison with the borderline}
It is instructive to compare the two contributions to \eqref{coef} on either side of the
tangential radius \begin{math} D \end{math}. For fixed \begin{math} s > \frac{1}{2} \end{math}
the tail is bounded by
\begin{equation*}
    C \int_{D}^{\infty} l^{-2 s}\,dl = \frac{C}{2 s - 1} D^{1 - 2 s}.
\end{equation*}
Between radii one and \begin{math} D \end{math} the corresponding radial integral is
\begin{equation*}
    \int_{1}^{D} l^{-2 s}\,dl = \frac{1 - D^{-\lparen 2 s - 1 \rparen}}{2 s - 1}.
\end{equation*}
At \begin{math} s = \frac{1}{2} \end{math} it is \begin{math} \log D \end{math}. For example,
cut the tangential radius in \eqref{coef} at \begin{math} D \end{math} and use the
half-Laplacian layer there. The coefficient of \begin{math} \log D \end{math} in the pairing
is
\begin{equation*}
    \frac{c_{9, 1/2}}{2} \frac{\left\lvert \mathbb{S}^{7} \right\rvert}{8} \left\lparen
        \int_{\mathbb{R}} q_{1/2} \right\rparen^{2} = \frac{2}{\pi}.
\end{equation*}
To see this, integrate first in the angular variables. For \begin{math} l \geq 1 \end{math}
the integrand multiplying \begin{math} dl/l \end{math} contains \begin{math} \left\lparen 1 +
t^{2}/l^{2} \right\rparen^{-5} \end{math}. In the two remaining normal integrals the
convolution of the two layer derivatives is bounded by \begin{math} \frac{C}{1 + t^{2}}
\end{math}, by \eqref{qdec} at \begin{math} s = \frac{1}{2} \end{math}. Replacing the factor
by one thus costs at most
\begin{equation*}
    \frac{C}{l^{2}} \int_{0}^{l} \frac{t^{2}}{1 + t^{2}}\,dt + C \int_{l}^{\infty} \frac{dt}{1
        + t^{2}} \leq \frac{C}{l}.
\end{equation*}
This error has bounded integral against \begin{math} dl/l \end{math}. The part below radius
one is finite. Thus the logarithm comes precisely from the constant term in the angular
integration.

There is a second use of \begin{math} s > \frac{1}{2} \end{math}. In \eqref{dyads} the
oscillation of the Hessian leads to the sum
\begin{equation*}
    \sum_{j \geq 0} 2^{j \lparen \alpha - \gamma \rparen} = \frac{1}{1 - 2^{\alpha - \gamma}},
        \qquad \gamma = 2 s - 1, \qquad \alpha = \gamma/4 .
\end{equation*}
Its bound also deteriorates as \begin{math} s \downarrow \frac{1}{2} \end{math}. The smallness
thresholds in our proof may depend on \begin{math} s \end{math}.

\appendix
\section{The coefficient of the Jacobi operator}\label{kernelapp}
We give two computations of the coefficient in the equation for the height. The first uses the
kernel of the fractional Laplacian in the physical variables. The second uses the extension of
Caffarelli and Silvestre \cite{CS}. We also compute the order of the first error when the
tangential frequency tends to zero. This last calculation is useful in explaining why a local
expansion in the tangential variables suffices only at large distances.

\subsection{Integration in the tangent plane}
Put \begin{math} p = \frac{9 + 2 s}{2} \end{math}. For \begin{math} t \neq 0 \end{math},
radial integration and the beta identity give
\begin{align*}
    \int_{\mathbb{R}^{8}} \frac{v_{1}^{2}\,dv}{\left\lparen \left\lvert v \right\rvert^{2} +
        t^{2} \right\rparen^{p}} & = \frac{\left\lvert \mathbb{S}^{7} \right\rvert}{8}
        \left\lvert t \right\rvert^{10 - 2 p} \int_{0}^{\infty} \frac{r^{9}\,dr}{\lparen 1 +
        r^{2} \rparen^{p}} \\
    & = \frac{\pi^{4}}{2} \frac{\Gamma \lparen p - 5 \rparen}{\Gamma \lparen p \rparen}
        \left\lvert t \right\rvert^{10 - 2 p}.
\end{align*}
For convergence at infinity we need \begin{math} p > 5 \end{math}. We find from \eqref{coef}
\begin{align}
    Q \left\lparen z \right\rparen & = \kappa_{s} \int_{\mathbb{R}} \left\lvert t
        \right\rvert^{1 - 2 s} q \left\lparen z + t \right\rparen \,dt, \nonumber\\
    \kappa_{s} & = \frac{s\,4^{s - 1} \Gamma \lparen s - 1/2 \rparen}{\sqrt{\pi}\, \Gamma
        \lparen 1 - s \rparen} .
    \label{explicitQ}
\end{align}
The singularity is integrable since \begin{math} s < 1 \end{math}. To obtain the precise
behavior as \begin{math} \left\lvert z \right\rvert \to \infty \end{math} put \begin{math} r =
z + t \end{math}. On \begin{math} \left\lvert r \right\rvert \leq \frac{\left\lvert z
\right\rvert}{2} \end{math} use dominated convergence after multiplying by \begin{math}
\left\lvert z \right\rvert^{\gamma} \end{math}. On the remaining part with \begin{math}
\left\lvert r - z \right\rvert < \frac{\left\lvert z \right\rvert}{2} \end{math} use
\begin{math} \sup q \left\lparen r \right\rparen \leq C \left\lvert z \right\rvert^{-1 - 2 s}
\end{math} there and
\begin{equation*}
    \int_{\left\lvert r - z \right\rvert < \left\lvert z \right\rvert /2} \left\lvert r - z
        \right\rvert^{-\gamma}\,dr \leq C \left\lvert z \right\rvert^{1 - \gamma}.
\end{equation*}
The rest is bounded after multiplication by a constant times \begin{math} \int_{\left\lvert r
\right\rvert > \left\lvert z \right\rvert /2} q \left\lparen r \right\rparen \,dr \end{math}.
This proves
\begin{equation*}
    \left\lvert z \right\rvert^{\gamma} Q \left\lparen z \right\rparen \longrightarrow 2
        \kappa_{s} .
\end{equation*}
In particular the coefficient in \eqref{normaltail} uses the mass of \begin{math} q \end{math}
and the mass \begin{math} \frac{1}{2} \end{math} of the normal resolvent.

For \begin{math} v \in \mathbb{R}^{8} \setminus \left\lbrace 0 \right\rbrace \end{math} define
\begin{equation*}
    K_{s} \left\lparen v \right\rparen = c_{9, s} \int_{\mathbb{R}} \int_{\mathbb{R}} \frac{q
        \lparen z \rparen q \lparen z + t \rparen}{\left\lparen \left\lvert v \right\rvert^{2}
        + t^{2} \right\rparen^{p}}\,dt\,dz .
\end{equation*}
This is the kernel obtained by integrating the linearized interaction of two translations of
the layer against the normal null function. With \begin{math} C \left\lparen t \right\rparen =
\int q \left\lparen z \right\rparen q \left\lparen z + t \right\rparen \,dz \end{math} we have
\begin{math} \int C = 4 \end{math}, \begin{math} C \left\lparen 0 \right\rparen = \int q^{2}
\end{math}. The change \begin{math} t = \left\lvert v \right\rvert u \end{math} at zero and
dominated convergence at infinity give
\begin{align}
    \lim_{\left\lvert v \right\rvert \to 0} \left\lvert v \right\rvert^{8 + 2 s} K_{s}
        \left\lparen v \right\rparen & = c_{8, s} \int q^{2}, \nonumber\\
    \lim_{\left\lvert v \right\rvert \to \infty} \left\lvert v \right\rvert^{9 + 2 s} K_{s}
        \left\lparen v \right\rparen & = 4 c_{9, s}.
    \label{tangkernel}
\end{align}
For the first limit use the continuity and boundedness of \begin{math} C \end{math} and the
integral of \begin{math} \left\lparen 1 + u^{2} \right\rparen^{-p} \end{math}. For the second,
the majorant after multiplication is \begin{math} c_{9, s} C \left\lparen t \right\rparen
\end{math}. In particular
\begin{equation*}
    A_{s} = \frac{1}{2} \int_{\mathbb{R}^{8}} v_{1}^{2} K_{s} \left\lparen v \right\rparen
        \,dv .
\end{equation*}
Near zero the radial power for this integral is \begin{math} r^{1 - 2 s} \end{math}, and at
infinity it is \begin{math} r^{-2 s} \end{math}. The restrictions at the two ends of the
interval of exponents enter at different places.

\subsection{The tangential symbol}
Define for \begin{math} r > 0 \end{math}
\begin{equation*}
    M \left\lparen r \right\rparen = \int_{\mathbb{R}^{8}} \left\lparen 1 - \cos \left\lparen
        rv_{1} \right\rparen \right\rparen K_{s} \left\lparen v \right\rparen \,dv .
\end{equation*}
This is the quantity \begin{math} \langle q, \left\lparen L_{r e_{1}} - L_{\mathrm{n}}
\right\rparen q \rangle \end{math} of Section~\ref{moment}. We claim that
\begin{equation}
    \label{symbolexp} M \left\lparen r \right\rparen = A_{s} r^{2} - C_{s}^{*} r^{1 + 2 s} + o
        \left\lparen r^{1 + 2 s} \right\rparen \quad\hbox{as }r \to 0,
\end{equation}
where
\begin{equation*}
    C_{s}^{*} = 4 c_{9, s} \int_{\mathbb{R}^{8}} \frac{\tfrac{1}{2} v_{1}^{2} - 1 + \cos
        v_{1}}{\left\lvert v \right\rvert^{9 + 2 s}}\,dv > 0.
\end{equation*}
Indeed in \begin{math} A_{s} r^{2} - M \left\lparen r \right\rparen \end{math} change
variables to \begin{math} u = rv \end{math}. The factor of the kernel after division by
\begin{math} r^{1 + 2 s} \end{math} is \begin{math} r^{-9 - 2 s} K_{s} \left\lparen u/r
\right\rparen \end{math}. This is bounded by \begin{math} 4 c_{9, s} \left\lvert u
\right\rvert^{-9 - 2 s} \end{math} for all \begin{math} u \neq 0 \end{math}, by the integral
defining \begin{math} K_{s} \end{math}. It tends to this bound as \begin{math} r \to 0
\end{math}. The remaining factor is nonnegative and is bounded by \begin{math} C \min
\left\lparen \left\lvert u \right\rvert^{4}, \left\lvert u \right\rvert^{2} \right\rparen
\end{math}. The resulting powers in the radial integral are \begin{math} 2 - 2 s \end{math} at
zero and \begin{math} - 2 s \end{math} at infinity, so dominated convergence proves
\eqref{symbolexp}.

At the other end the same change of variables, now using the first limit in
\eqref{tangkernel}, gives
\begin{equation*}
    \lim_{r \to \infty} r^{-2 s} M \left\lparen r \right\rparen = \int q^{2} .
\end{equation*}
Indeed \begin{math} C \left\lparen t \right\rparen \leq C \left\lparen 0 \right\rparen
\end{math} and the normalization of the fractional Laplacian give
\begin{equation*}
    K_{s} \left\lparen v \right\rparen \leq c_{8, s} C \left\lparen 0 \right\rparen
        \left\lvert v \right\rvert^{-8 - 2 s}, \qquad c_{8, s} \int_{\mathbb{R}^{8}} \frac{1 -
        \cos u_{1}}{\left\lvert u \right\rvert^{8 + 2 s}}\,du = 1 .
\end{equation*}
Thus for small frequencies the relative error in the quadratic approximation has order
\begin{math} r^{2 s - 1} \end{math}. On frequencies of order one the full equation, including
the correction to the layer, was used in Lemma~\ref{flatlimit}. The function \begin{math} M
\end{math} by itself describes only the projection of the undisplaced planar linearization.

\subsection{Computation by extension}
Let \begin{math} \mathcal{W} \left\lparen z, y \right\rparen \end{math}, \begin{math} y > 0
\end{math}, denote the extension of \begin{math} w \end{math},
\begin{equation*}
    \mathcal{W} \left\lparen z, y \right\rparen = \frac{\Gamma \lparen s + 1/2
        \rparen}{\sqrt{\pi}\, \Gamma \lparen s \rparen} \int_{\mathbb{R}} \frac{y^{2 s} w
        \lparen z - t \rparen}{\lparen y^{2} + t^{2} \rparen^{s + 1/2}}\,dt, \qquad d_{s} =
        2^{2 s - 1} \frac{\Gamma \lparen s \rparen}{\Gamma \lparen 1 - s \rparen}.
\end{equation*}
With this convention the Dirichlet to Neumann operator is \begin{math} - d_{s} \lim_{y
\downarrow 0} y^{1 - 2 s} \partial_{y} \end{math}. We verify that the coefficient obtained by
projecting the curvature term against \begin{math} \partial_{z} \mathcal{W} \end{math} is
\begin{equation}
    \label{extcoef} d_{s} \int_{0}^{\infty} \int_{\mathbb{R}} y^{1 - 2 s} \left\lvert
        \partial_{z} \mathcal{W} \left\lparen z, y \right\rparen \right\rvert^{2}\,dz\,dy =
        A_{s} .
\end{equation}
In contrast, an integral of the square of the boundary derivative alone would give
\begin{math} \int q^{2} \end{math}.

Write \begin{math} a = 1 - 2 s \end{math} in this calculation. The Fourier transform of
\begin{math} \partial_{z} \mathcal{W} \end{math} in \begin{math} z \end{math} is \begin{math}
\widehat{q} \left\lparen \tau \right\rparen \vartheta \left\lparen \left\lvert \tau
\right\rvert y \right\rparen \end{math}, where
\begin{equation*}
    \vartheta \left\lparen t \right\rparen = \frac{1}{\Gamma \lparen s \rparen}
        \int_{0}^{\infty} e^{-u - t^{2}/ \lparen 4 u \rparen} u^{s - 1}\,du .
\end{equation*}
This follows by representing the power in the Poisson kernel by the gamma integral and taking
the Fourier transform of a Gaussian. Differentiation for \begin{math} t > 0 \end{math} and
integration by parts in \begin{math} u \end{math} give
\begin{equation*}
    \left\lparen t^{a} \vartheta^{\prime} \right\rparen ' = t^{a} \vartheta, \qquad \vartheta
        \left\lparen 0 \right\rparen = 1.
\end{equation*}
The functions \begin{math} \vartheta, \vartheta^{\prime} \end{math} decrease exponentially in
absolute value at infinity, as follows by splitting the exponential into two equal factors and
using \begin{math} u + \frac{t^{2}}{4 u} \geq t \end{math}. In the derivative make the change
\begin{math} v = \frac{t^{2}}{4 u} \end{math} to get
\begin{equation*}
    - t^{a} \vartheta^{\prime} \left\lparen t \right\rparen = \frac{2^{1 - 2 s}}{\Gamma
        \lparen s \rparen} \int_{0}^{\infty} e^{-v - t^{2}/ \lparen 4 v \rparen} v^{-s}\,dv\
        \longrightarrow\ d_{s}^{-1}.
\end{equation*}

Put \begin{math} I_{0} = \int_{0}^{\infty} t^{a} \vartheta^{2} \end{math} and \begin{math}
I_{1} = \int_{0}^{\infty} t^{a} \left\lparen \vartheta^{\prime} \right\rparen^{2} \end{math}.
Multiplying the equation first by \begin{math} \vartheta \end{math} and then by \begin{math} t
\vartheta^{\prime} \end{math} gives
\begin{equation*}
    I_{0} + I_{1} = d_{s}^{-1}, \qquad \left\lparen 1 - a \right\rparen I_{1} = \left\lparen 1
        + a \right\rparen I_{0} .
\end{equation*}
In the second integration the boundary terms are multiples of \begin{math} t^{1 + a}
\vartheta^{2} \end{math} and \begin{math} t^{1 + a} \left\lparen \vartheta^{\prime}
\right\rparen^{2} \end{math}. Both tend to zero also at \begin{math} t = 0 \end{math} by the
flux limit. Hence \begin{math} d_{s} I_{0} = s \end{math}. Plancherel's formula and the change
\begin{math} t = \left\lvert \tau \right\rvert y \end{math} show that the left side of
\eqref{extcoef} is
\begin{equation*}
    \frac{d_{s} I_{0}}{2 \pi} \int_{\mathbb{R}} \left\lvert \tau \right\rvert^{2 s - 2}
        \left\lvert \widehat{q} \left\lparen \tau \right\rparen \right\rvert^{2}\,d \tau .
\end{equation*}
This is finite since \begin{math} 2 s - 2 > - 1 \end{math} and \begin{math} q \in L^{1} \cap
L^{2} \end{math}. It equals the expression in Section~\ref{moment}, which proves
\eqref{extcoef}. In particular the coefficient computed using the extension and the
coefficient in the equation obtained after solving the outer problem agree, although the
moment fixing the location of the layer was taken over a bounded interval in \begin{math} z
\end{math}.

\section{The forcing on the ends of the graph}\label{endapp}
We describe the behavior at infinity of the integral \eqref{force}. This gives a geometric
interpretation of the decay appearing in the estimates for \begin{math} Jh \end{math}. We use
the notation of Section~\ref{geometry}. On the negative sector \begin{math} F_{0} \end{math}
is extended by oddness. For any regular point \begin{math} y^{\prime} \end{math} of
\begin{math} M_{c} = \left\lbrace F_{0} = c \right\rbrace \end{math} let \begin{math} \nu_{c}
= - \frac{\nabla F_{0}}{\left\lvert \nabla F_{0} \right\rvert} \end{math}, with \begin{math}
\nu_{c} \end{math} evaluated at \begin{math} y^{\prime} \end{math}. Put
\begin{equation}
    \label{cylinderforce} \mathcal{F}_{s, M_{c}} \left\lparen y^{\prime} \right\rparen = c_{8,
        s} \lim_{\eta \downarrow 0} \int_{\left\lvert v \right\rvert > \eta}
        \frac{\operatorname{sign} \lparen v \cdot \nu_{c} \rparen - \operatorname{sign}
        \left\lparen c - F_{0} \lparen y^{\prime} + v \rparen \right\rparen} {\left\lvert v
        \right\rvert^{8 + 2 s}}\,dv .
\end{equation}
The sign convention corresponds to the side above the original graph. For \begin{math} c = 0
\end{math} we take \begin{math} y^{\prime} \neq 0 \end{math}. At such a point the existence of
the limit follows from the same argument as for \eqref{forcechart} in one dimension less.

\begin{proposition}\label{endforce}
We have
\begin{equation*}
    \left\lvert \mathcal{F}_{s, \Gamma} \left\lparen x \right\rparen \right\rvert \leq C_{s}
        \rho \left\lparen x \right\rparen^{-2 s}.
\end{equation*}
Let \begin{math} x_{j} = \left\lparen x^{\prime}_{j}, t_{j} \right\rparen \in \Gamma
\end{math}, \begin{math} r_{j} = \left\lvert x^{\prime}_{j} \right\rvert \to \infty \end{math}
with \begin{math} x^{\prime}_{j}/r_{j} \to y^{\prime} \end{math} and \begin{math}
\frac{t_{j}}{r_{j}^{3}} \to c \end{math}. Then \begin{math} F_{0} \left\lparen y^{\prime}
\right\rparen = c \end{math} and
\begin{equation}
    \label{forceend} r_{j}^{2 s} \mathcal{F}_{s, \Gamma} \left\lparen x_{j} \right\rparen
        \longrightarrow \mathcal{F}_{s, M_{c}} \left\lparen y^{\prime} \right\rparen .
\end{equation}
In particular this limit is zero if \begin{math} c = 0 \end{math}.
\end{proposition}

\begin{proof}
In \eqref{force} set \begin{math} Y = x + \rho \left\lparen x \right\rparen \xi \end{math}.
The change of scale gives
\begin{equation*}
    \frac{dY}{\left\lvert Y - x \right\rvert^{9 + 2 s}} = \rho \left\lparen x
        \right\rparen^{-2 s} \frac{d \xi}{\left\lvert \xi \right\rvert^{9 + 2 s}}.
\end{equation*}
The scaled surface has uniformly bounded derivatives through order three on a ball of fixed
radius. On smaller concentric shells we may use the cancellation in \eqref{forcechart}.
Outside the ball we use only the bound for the signs. For a fixed small radius \begin{math}
r_{*} \end{math} this gives
\begin{equation*}
    \rho \left\lparen x \right\rparen^{2 s} \left\lvert \mathcal{F}_{s, \Gamma} \left\lparen x
        \right\rparen \right\rvert \leq C \sum_{k \geq 0} \left\lparen 2^{-k} r_{*}
        \right\rparen^{2 - 2 s} + C r_{*}^{-2 s} \leq C_{s} .
\end{equation*}

For the limit use the coordinates of \eqref{scaledend}, translating vertically by \begin{math}
t_{j} \end{math} and dividing lengths by \begin{math} r_{j} \end{math}. For \begin{math}
Y^{\prime} \neq 0 \end{math} we have
\begin{equation*}
    \frac{t_{j} + r_{j} Y_{9} - F \lparen r_{j} Y^{\prime} \rparen}{r_{j}^{3}} =
        \frac{t_{j}}{r_{j}^{3}} + \frac{Y_{9}}{r_{j}^{2}} - F_{0} \left\lparen Y^{\prime}
        \right\rparen + O_{Y^{\prime}} \left\lparen r_{j}^{-3 - \sigma} \right\rparen .
\end{equation*}
Since \begin{math} M_{c} \end{math} has measure zero this implies
\begin{equation*}
    \operatorname{sign} \bigl\lparen t_{j} + r_{j} Y_{9} - F \left\lparen r_{j} Y^{\prime}
        \right\rparen \bigr\rparen \longrightarrow \operatorname{sign} \bigl\lparen c - F_{0}
        \left\lparen Y^{\prime} \right\rparen \bigr\rparen
\end{equation*}
almost everywhere. At the centers themselves \eqref{scaledend} gives \begin{math} F_{0}
\left\lparen y^{\prime} \right\rparen = c \end{math} and the convergence of normals in
Section~\ref{geometry} gives \begin{math} \nu \left\lparen x_{j} \right\rparen \to
\left\lparen \nu_{c}, 0 \right\rparen \end{math}. On a fixed annulus with radii \begin{math}
\eta, L \end{math} about \begin{math} \left\lparen \frac{x^{\prime}_{j}}{r_{j}}, 0
\right\rparen \end{math} we pass to the limit by dominated convergence in the increment
variables. By the same estimates as above, the total error from the two complementary regions
is bounded by
\begin{equation*}
    C \bigl\lparen \eta^{2 - 2 s} + L^{-2 s} \bigr\rparen
\end{equation*}
uniformly in \begin{math} j \end{math}. Letting \begin{math} \eta \downarrow 0 \end{math} and
\begin{math} L \to \infty \end{math} we obtain the nine-dimensional integral on \begin{math}
M_{c} \times \mathbb{R} \end{math}.

We have to justify the integration in the free coordinate, since the integral at zero is
defined by cancellation. Write the increment as \begin{math} \left\lparen v, u \right\rparen
\in \mathbb{R}^{8} \times \mathbb{R} \end{math}. With the horizontal truncation \begin{math}
\left\lvert v \right\rvert > \eta \end{math} the integral is absolutely convergent and we can
use
\begin{equation*}
    c_{9, s} \int_{\mathbb{R}} \left\lparen \left\lvert v \right\rvert^{2} + u^{2}
        \right\rparen^{-\lparen 9 + 2 s \rparen /2}\,du = c_{8, s} \left\lvert v
        \right\rvert^{-8 - 2 s}.
\end{equation*}
The difference from the spherical truncation is an integral over \begin{math} \left\lvert v
\right\rvert < \eta \end{math} with radial weight
\begin{equation*}
    J_{\eta} \left\lparen \left\lvert v \right\rvert \right\rparen = \int_{\left\lvert v
        \right\rvert^{2} + u^{2} > \eta^{2}} \left\lparen \left\lvert v \right\rvert^{2} +
        u^{2} \right\rparen^{-\lparen 9 + 2 s \rparen /2}\,du \leq C \left\lvert v
        \right\rvert^{-8 - 2 s}.
\end{equation*}
For small \begin{math} r \end{math} the signed spherical integral in the eight horizontal
variables obeys
\begin{equation*}
    \left\lvert \int_{\mathbb{S}^{7}} \left\lbrack \operatorname{sign} \left\lparen \theta
        \cdot \nu_{c} \right\rparen - \operatorname{sign} \left\lparen c - F_{0} \left\lparen
        y^{\prime} + r \theta \right\rparen \right\rparen \right\rbrack \,d \theta
        \right\rvert \leq C r^{2} .
\end{equation*}
Indeed choose coordinates tangent and normal to \begin{math} M_{c} \end{math} at \begin{math}
y^{\prime} \end{math} and write
\begin{equation*}
    \theta = \left\lparen \sqrt{1 - b^{2}}\, \sigma, b \right\rparen, \qquad \sigma \in
        \mathbb{S}^{6}, \qquad d \theta = \left\lparen 1 - b^{2} \right\rparen^{5/2}\,db\,d
        \sigma.
\end{equation*}
The intersection with the local graph occurs at \begin{math} b = \tfrac{1}{2} r A_{M_{c}}
\left\lbrack \sigma, \sigma \right\rbrack + O \left\lparen r^{2} \right\rparen \end{math}
uniformly in \begin{math} \sigma \end{math}. The term linear in \begin{math} r \end{math} in
the signed integral is proportional to the mean curvature, hence zero. Using the radial bound
for \begin{math} J_{\eta} \end{math}, the difference between the two truncations is at most
\begin{equation*}
    C \int_{0}^{\eta} r^{7} r^{-8 - 2 s} r^{2}\,dr = \frac{C}{2 - 2 s} \eta^{2 - 2 s}
        \longrightarrow 0 .
\end{equation*}
This proves \eqref{forceend}.

For \begin{math} c = 0 \end{math} the two blocks of \begin{math} y^{\prime} \end{math} have
the same length. Interchange them and rotate each block to return to \begin{math} y^{\prime}
\end{math}. This orthogonal map preserves the truncation and changes the sign of each term in
the numerator of \eqref{cylinderforce}. Hence every truncated integral vanishes.
\end{proof}

We finally relate this calculation to the two estimates for the height. For \begin{math} c
\neq 0 \end{math} consider the graphs in the variables used in \eqref{scaledend} and the
functions on them
\begin{equation*}
    u_{j} \left\lparen y^{\prime}, y_{9} \right\rparen = r_{j}^{\gamma - 1} k_{1} \left\lparen
        r_{j} y^{\prime}, t_{j} + r_{j} y_{9} \right\rparen .
\end{equation*}
Under this scaling the right hand side of the Jacobi equation becomes
\begin{equation*}
    - \frac{2}{A_{s}} r_{j}^{1 + \gamma} \mathcal{F}_{s, \Gamma} \left\lparen r_{j}
        y^{\prime}, t_{j} + r_{j} y_{9} \right\rparen .
\end{equation*}
Since \begin{math} 1 + \gamma = 2 s \end{math}, Proposition~\ref{endforce} bounds it on
compact subsets of the scaled charts. The proof of \eqref{forceend} applies also when the
centers approach any regular point of the limiting product in these coordinates. By the
sequential criterion the right hand sides thus converge locally uniformly to \begin{math} - 2
\mathcal{F}_{s, M_{c}}/A_{s} \end{math}. The growth bound on \begin{math} k_{1} \end{math}
gives a local supremum bound for \begin{math} u_{j} \end{math}. Interior estimates give
locally uniform \begin{math} W^{2, p} \end{math} bounds for each finite \begin{math} p > 1
\end{math}. For the vertical tangential derivative we have
\begin{equation*}
    \left\lvert V_{j} u_{j} \right\rvert = r_{j}^{\gamma} \left\lvert Vk_{1} \right\rvert \leq
        C r_{j}^{-2}
\end{equation*}
on each such compact set, where \begin{math} V_{j} \end{math} is the tangential projection of
the unit vertical vector. Since \begin{math} V_{j} \to e_{9} \end{math}, a subsequential limit
\begin{math} u_{*} \end{math} depends only on \begin{math} y^{\prime} \end{math}. By
\eqref{angular} applied using the two bounds of Proposition~\ref{first}, and then passage to
the limit on each compact set,
\begin{equation*}
    A_{s} J_{M_{c}} u_{*} = - 2 \mathcal{F}_{s, M_{c}}, \qquad \left\lvert u_{*} \left\lparen
        y^{\prime} \right\rparen \right\rvert \leq C \left\lvert c \right\rvert \, \left\lvert
        y^{\prime} \right\rvert^{-2 - \gamma}.
\end{equation*}
This solution is unique in the indicated decay class. Divide the difference by \begin{math}
\left\lvert \nabla F_{0} \right\rvert^{-1} \end{math} and use \eqref{quotient} on \begin{math}
M_{c} \end{math}. The quotient tends to zero at infinity and the radius stays away from zero.
The maximum principle gives zero. At level zero the angular bound itself gives convergence to
zero on compact sets away from the vertex. Thus the growth allowed for \begin{math} k_{1}
\end{math} on the graph is consistent with decay on each nonzero limiting leaf.

\section*{Acknowledgements}
 This project originated in 2013 with the initiation of the inner–outer gluing method for the fractional Allen–Cahn equation by Manuel del Pino, Juan Dávila, and Juncheng Wei. In 2016, Hardy Chan joined the collaboration and completed a rough first draft. Much of the core construction and many of the key estimates—including the analysis of the linearized operator and the first approximation of the Bombieri–De Giorgi–Giusti (BDG) graph—had already been developed jointly by the authors prior to the use of any AI tools. The main result of this paper was previously announced in the survey by the first and last authors (Science China Mathematics 61 (2018), no. 11, 1925–1946).

During the final preparation of the manuscript, ChatGPT (OpenAI) was used to assist with editing and polishing the exposition, locating literature references, and filling in certain routine technical estimates. All AI-assisted arguments, computations, and references were thoroughly verified by the authors, who take full responsibility for the mathematical rigor, originality, and final content of the manuscript.
 
The research of H. Chan is supported by the Swiss National Science Foundation (SNSF) under grant
PZ00P2\_202012. He is grateful for the hospitality received during a visit to the Department of Mathematical Sciences, University of Bath. The research of M.~del Pino is supported by the Royal Society Research
Professorship grant RP-R1-180114 and by the ERC/UKRI Horizon Europe
grant ASYMEVOL, EP/Z000394/1. The research of J.~Wei is partially
supported by the General Research Fund of the Research Grants Council
of Hong Kong through the project ``On critical and supercritical
Fujita equation''. We thank Juan Davila for useful discussions.


\clearpage
\begin{thebibliography}{99}
\bibitem{AC}
L. Ambrosio and X. Cabr\'e, \textit{Entire solutions of semilinear elliptic equations in
\begin{math} \mathbb{R}^{3} \end{math} and a conjecture of De Giorgi}, J. Amer. Math. Soc.
\textbf{13} (2000), 725--739.
\href{https://doi.org/10.1090/S0894-0347-00-00345-3}{doi:10.1090/S0894-0347-00-00345-3}.

\bibitem{BDG}
E. Bombieri, E. De Giorgi and E. Giusti, \textit{Minimal cones and the Bernstein problem},
Invent. Math. \textbf{7} (1969), 243--268.
\href{https://doi.org/10.1007/BF01404309}{doi:10.1007/BF01404309}.

\bibitem{CC1}
X. Cabr\'e and E. Cinti, \textit{Energy estimates and 1-D symmetry for nonlinear equations
involving the half-Laplacian}, Discrete Contin. Dyn. Syst. 28 (2010), 1179--1206.
\href{https://arxiv.org/abs/1004.2866}{arXiv:1004.2866}.

\bibitem{CC2}
X. Cabr\'e and E. Cinti, \textit{Sharp energy estimates for nonlinear fractional diffusion
equations}, Calc. Var. Partial Differential Equations 49 (2014), 233--269.
\href{https://arxiv.org/abs/1207.6194}{arXiv:1207.6194}.

\bibitem{CCS}
X. Cabr\'e, E. Cinti and J. Serra, \textit{Stable solutions to the fractional Allen--Cahn
equation in the nonlocal perimeter regime}, Amer. J. Math. 147 (2025), 957--1024.
\href{https://arxiv.org/abs/2111.06285}{arXiv:2111.06285}.

\bibitem{CSer}
X. Cabré and J. Serra, \textit{An extension problem for sums of fractional Laplacians and 1-D
symmetry of phase transitions},
\href{https://arxiv.org/abs/1510.01596}{arXiv:1510.01596} (2015).

\bibitem{CaS1}
X. Cabré and Y. Sire, \textit{Nonlinear equations for fractional Laplacians I: Regularity,
maximum principles, and Hamiltonian estimates}, Ann. Inst. H. Poincaré Anal. Non Linéaire
\textbf{31} (2014), 23--53.
\href{https://arxiv.org/abs/1012.0867}{arXiv:1012.0867}.

\bibitem{CaS2}
X. Cabré and Y. Sire, \textit{Nonlinear equations for fractional Laplacians II: Existence,
uniqueness, and qualitative properties of solutions}, Trans. Amer. Math. Soc. \textbf{367}
(2015), 911--941.
\href{https://arxiv.org/abs/1111.0796}{arXiv:1111.0796}.

\bibitem{CSM}
X. Cabr\'e and J. Sol\`a-Morales, \textit{Layer solutions in a half-space for boundary
reactions}, Comm. Pure Appl. Math. \textbf{58} (2005), 1678--1732.
\href{https://doi.org/10.1002/cpa.20093}{doi:10.1002/cpa.20093}.

\bibitem{CRS}
L. Caffarelli, J. M. Roquejoffre and O. Savin, \textit{Nonlocal minimal surfaces}, Comm. Pure
Appl. Math. \textbf{63} (2010), 1111--1144.
\href{https://arxiv.org/abs/0905.1183}{arXiv:0905.1183}.

\bibitem{CS}
L. Caffarelli and L. Silvestre, \textit{An extension problem related to the fractional
Laplacian}, Comm. Partial Differential Equations \textbf{32} (2007), 1245--1260.
\href{https://arxiv.org/abs/math/0608640}{arXiv:math/0608640}.

\bibitem{CV}
L. Caffarelli and E. Valdinoci, \textit{Regularity properties of nonlocal minimal surfaces via
limiting arguments},
\href{https://arxiv.org/abs/1105.1158}{arXiv:1105.1158} (2011).

\bibitem{CDSV}
H. Chan, S. Dipierro, J. Serra and E. Valdinoci, \textit{Nonlocal approximation of minimal
surfaces: optimal estimates from stability},
\href{https://arxiv.org/abs/2308.06328}{arXiv:2308.06328} (2023).

\bibitem{StableC}
H. Chan, X. Fernández-Real, A. Figalli, E. Florit-Simon and J. Serra, \textit{Stable solutions
of the Allen--Cahn equation in dimension three are one-dimensional},
\href{https://arxiv.org/abs/2609.30194}{arXiv:2609.30194} (2026).

\bibitem{CLW}
H. Chan, Y. Liu and J. Wei, \textit{A gluing construction for fractional elliptic equations.
Part I: a model problem on the catenoid},
\href{https://arxiv.org/abs/1711.03215v1}{arXiv:1711.03215v1} (2017).
Revised version, \textit{Existence and instability of deformed catenoidal solutions for
fractional Allen--Cahn equation},
\href{https://arxiv.org/abs/1711.03215}{arXiv:1711.03215}.

\bibitem{Euler}
J. D\'avila, M. del Pino, M. Musso and J. Wei, \textit{Gluing methods for vortex dynamics in
Euler flows}, Arch. Ration. Mech. Anal. \textbf{235} (2020), 1467--1530.
\href{https://arxiv.org/abs/1803.00066}{arXiv:1803.00066}.

\bibitem{HMF}
J. D\'avila, M. del Pino and J. Wei, \textit{Singularity formation for the two-dimensional
harmonic map flow into \begin{math} S^{2} \end{math}}, Invent. Math. \textbf{219} (2020),
345--466.
\href{https://arxiv.org/abs/1702.05801}{arXiv:1702.05801}.

\bibitem{DDPW}
J. D\'avila, M. del Pino and J. Wei, \textit{Nonlocal \begin{math} s \end{math}-minimal
surfaces and Lawson cones},
\href{https://arxiv.org/abs/1402.4173}{arXiv:1402.4173} (2014).

\bibitem{DG}
E. De Giorgi, \textit{Convergence problems for functionals and operators}, Recent Methods in
Nonlinear Analysis (Rome, 1978), Pitagora, Bologna, 1979, 131--188.

\bibitem{DPKW}
M. del Pino, M. Kowalczyk and J. Wei, \textit{On De Giorgi's conjecture in dimension
\begin{math} N \geq 9 \end{math}}, Ann. of Math. (2) \textbf{174} (2011), 1485--1569.
\href{https://doi.org/10.4007/annals.2011.174.3.3}{doi:10.4007/annals.2011.174.3.3}.
Preprint \href{https://arxiv.org/abs/0806.3141}{arXiv:0806.3141}.

\bibitem{DPW}
M. del Pino, F. Pacard and J. Wei, \textit{Serrin's overdetermined problem and constant mean
curvature surfaces}, Duke Math. J. \textbf{164} (2015), 2643--2722.
\href{https://arxiv.org/abs/1310.4528}{arXiv:1310.4528}.

\bibitem{DPWfrac}
M. del Pino and J. Wei, \textit{Minimality of the Simons cone and entire minimal graphs for
the fractional perimeter},
\href{https://arxiv.org/abs/2612.00928}{arXiv:2612.00928} (2026).

\bibitem{DNPV}
E. Di Nezza, G. Palatucci and E. Valdinoci, \textit{Hitchhiker's guide to the fractional
Sobolev spaces}, Bull. Sci. Math. \textbf{136} (2012), 521--573.
\href{https://arxiv.org/abs/1104.4345}{arXiv:1104.4345}.

\bibitem{DFV}
S. Dipierro, A. Farina and E. Valdinoci, \textit{A three-dimensional symmetry result for a
phase transition equation in the genuinely nonlocal regime},
\href{https://arxiv.org/abs/1705.00320}{arXiv:1705.00320} (2017).

\bibitem{DGPV}
S. Dipierro, J. Gonçalves da Silva, G. Poggesi and E. Valdinoci, \textit{Fractional De Giorgi
conjecture in dimension 2 via complex-plane methods}, J. Differential Equations \textbf{453}
(2026), 113816.
\href{https://arxiv.org/abs/2503.06082}{arXiv:2503.06082}.

\bibitem{DSTV}
S. Dipierro, J. Serra, R. Tsiamis and E. Valdinoci, \textit{Stable \begin{math} s
\end{math}-minimal hypersurfaces in dimensions seven and eight},
\href{https://arxiv.org/abs/2611.17249}{arXiv:2611.17249} (2026).

\bibitem{DSV}
S. Dipierro, J. Serra and E. Valdinoci, \textit{Improvement of flatness for nonlocal phase
transitions}, Amer. J. Math. 142 (2020), 1083--1160.
\href{https://arxiv.org/abs/1611.10105}{arXiv:1611.10105}.

\bibitem{FN}
J. C. Felipe-Navarro and T. Sanz-Perela, \textit{Uniqueness and stability of the saddle-shaped
solution to the fractional Allen--Cahn equation},
\href{https://arxiv.org/abs/1810.08483}{arXiv:1810.08483} (2018).

\bibitem{FS}
A. Figalli and J. Serra, \textit{On stable solutions for boundary reactions: a De Giorgi-type
result in dimension 4+1}, Invent. Math. \textbf{219} (2020), 153--177.
\href{https://arxiv.org/abs/1705.02781}{arXiv:1705.02781}.

\bibitem{GG}
N. Ghoussoub and C. Gui, \textit{On a conjecture of De Giorgi and some related problems},
Math. Ann. \textbf{311} (1998), 481--491.
\href{https://doi.org/10.1007/s002080050196}{doi:10.1007/s002080050196}.

\bibitem{Giusti}
E. Giusti, \textit{Minimal Surfaces and Functions of Bounded Variation}, Monographs in
Mathematics \textbf{80}, Birkh\"auser, 1984.

\bibitem{GuiLi}
C. Gui and Q. Li, \textit{Some energy estimates for stable solutions to fractional Allen--Cahn
equations},
\href{https://arxiv.org/abs/1904.07443}{arXiv:1904.07443} (2019).

\bibitem{GuiSix}
C. Gui, J. Jin, Q. Li, W. Xie, W. Yang and M. Zhao, \textit{Sharp energy estimates for finite
Morse index solutions of the fractional Allen--Cahn equation},
\href{https://arxiv.org/abs/2612.28746}{arXiv:2612.28746} (2026).

\bibitem{JM}
D. Jerison and R. Monneau, \textit{Towards a counter-example to a conjecture of De Giorgi in
high dimensions}, Ann. Mat. Pura Appl. (4) \textbf{183} (2004), 439--467.

\bibitem{StableL}
Y. Liu, T. Luo, K. Wang, J. Wei, Y. Wei and K. Wu, \textit{Stable De Giorgi conjecture of the
Allen--Cahn equation in \begin{math} \mathbb{R}^{3} \end{math}},
\href{https://arxiv.org/abs/2609.21680}{arXiv:2609.21680} (2026).

\bibitem{LWW}
Y. Liu, K. Wang and J. Wei, \textit{Global minimizers of the Allen--Cahn equation in dimension
\begin{math} n \geq 8 \end{math}}, J. Math. Pures Appl. \textbf{108} (2017), 818--840.
\href{https://arxiv.org/abs/1606.05315}{arXiv:1606.05315}.

\bibitem{DG8}
OpenAI, \textit{A positive resolution of De Giorgi's conjecture in dimension eight},
\href{https://github.com/openai/math/tree/main/preprints/De-Giorgis-conjecture-in-dimension-eight-September-26-2026}{preprint, September 26, 2026}.

\bibitem{PR}
F. Pacard and M. Ritoré, \textit{From constant mean curvature hypersurfaces to the gradient
theory of phase transitions}, J. Differential Geom. \textbf{64} (2003), 359--423.
\href{https://arxiv.org/abs/math/0302160}{arXiv:math/0302160}.

\bibitem{PSV}
G. Palatucci, O. Savin and E. Valdinoci, \textit{Local and global minimizers for a variational
energy involving a fractional norm},
\href{https://arxiv.org/abs/1104.1725}{arXiv:1104.1725} (2011).

\bibitem{ROS}
X. Ros-Oton and J. Serra, \textit{The Dirichlet problem for the fractional Laplacian:
Regularity up to the boundary}, J. Math. Pures Appl. \textbf{101} (2014), 275--302.
\href{https://arxiv.org/abs/1207.5985}{arXiv:1207.5985}.

\bibitem{Savin09}
O. Savin, \textit{Regularity of flat level sets in phase transitions}, Ann. of Math. (2)
\textbf{169} (2009), 41--78.
\href{https://doi.org/10.4007/annals.2009.169.41}{doi:10.4007/annals.2009.169.41}.

\bibitem{SavinFrac}
O. Savin, \textit{Rigidity of minimizers in nonlocal phase transitions}, Anal. PDE 11 (2018),
1881--1900.
\href{https://arxiv.org/abs/1610.09295}{arXiv:1610.09295}.

\bibitem{SavinCritical}
O. Savin, \textit{Rigidity of minimizers in nonlocal phase transitions II}, Anal. Theory Appl.
35 (2019), 1--27.
\href{https://arxiv.org/abs/1802.01710}{arXiv:1802.01710}.

\bibitem{SV}
O. Savin and E. Valdinoci, \textit{\begin{math} \Gamma \end{math}-convergence for nonlocal
phase transitions}, Ann. Inst. H. Poincaré Anal. Non Linéaire \textbf{29} (2012), 479--500.
\href{https://arxiv.org/abs/1007.1725}{arXiv:1007.1725}.

\bibitem{Simons}
J. Simons, \textit{Minimal varieties in Riemannian manifolds}, Ann. of Math. (2) \textbf{88}
(1968), 62--105.
\href{https://doi.org/10.2307/1970556}{doi:10.2307/1970556}.

\end{thebibliography}
\end{document}